\documentclass[11pt]{article}
\usepackage[margin=1in]{geometry}
\usepackage[T1]{fontenc}
\usepackage{stix2}
\usepackage{mathtools}
\usepackage{microtype}
\usepackage{amsthm}
\usepackage{graphicx}
\usepackage{xcolor}
\usepackage{enumitem}
\setlist[enumerate]{leftmargin=.5in}
\setlist[itemize]{leftmargin=.5in}
\usepackage[colorlinks=true,linkcolor=blue!60!black,citecolor=green!40!black,urlcolor=blue!60!black]{hyperref}
\usepackage[capitalize,nameinlink]{cleveref}

\theoremstyle{plain}
\newtheorem{theorem}{Theorem}[section]
\newtheorem{lemma}[theorem]{Lemma}
\newtheorem{proposition}[theorem]{Proposition}
\newtheorem{corollary}[theorem]{Corollary}
\theoremstyle{definition}
\newtheorem{definition}[theorem]{Definition}
\newtheorem{assumption}[theorem]{Assumption}
\theoremstyle{remark}
\newtheorem{remark}[theorem]{Remark}
\newtheorem{example}[theorem]{Example}
\crefname{assumption}{Assumption}{Assumptions}
\crefname{example}{Example}{Examples}
\crefname{remark}{Remark}{Remarks}
\crefname{section}{Section}{Sections}
\crefname{subsection}{Section}{Sections}
\Crefname{subsection}{Section}{Sections}
\Crefname{figure}{Figure}{Figures}
\crefformat{equation}{\textup{#2(#1)#3}}
\crefrangeformat{equation}{\textup{#3(#1)#4--#5(#2)#6}}
\crefmultiformat{equation}{\textup{#2(#1)#3}}{ and \textup{#2(#1)#3}}
{, \textup{#2(#1)#3}}{, and \textup{#2(#1)#3}}
\crefrangemultiformat{equation}{\textup{#3(#1)#4--#5(#2)#6}}%
{ and \textup{#3(#1)#4--#5(#2)#6}}{, \textup{#3(#1)#4--#5(#2)#6}}{, and \textup{#3(#1)#4--#5(#2)#6}}

\Crefformat{equation}{#2Equation~\textup{(#1)}#3}
\Crefrangeformat{equation}{Equations~\textup{#3(#1)#4--#5(#2)#6}}
\Crefmultiformat{equation}{Equations~\textup{#2(#1)#3}}{ and \textup{#2(#1)#3}}
{, \textup{#2(#1)#3}}{, and \textup{#2(#1)#3}}
\Crefrangemultiformat{equation}{Equations~\textup{#3(#1)#4--#5(#2)#6}}%
{ and \textup{#3(#1)#4--#5(#2)#6}}{, \textup{#3(#1)#4--#5(#2)#6}}{, and \textup{#3(#1)#4--#5(#2)#6}}

\numberwithin{equation}{section}
\numberwithin{figure}{section}

\usepackage[bb=stix,cal=rsfso,scr=rsfso]{mathalpha}
\usepackage{accents}
\newcommand{\bW}{\accentset{\raisebox{-0.2ex}{\scalebox{0.6}{$\bullet$}}}{W}}
\newcommand{\mE}{\mathbb{E}}
\newcommand{\tn}[1]{|\!|\!|#1|\!|\!|}
\newcommand{\mR}{\mathbb{R}}
\newcommand{\mC}{\mathbb{C}}
\newcommand{\mX}{\mathbb{X}}
\newcommand{\mbb}[1]{\mathbb{#1}}
\newcommand{\mD}{\mathrm{D}}            % derivative / Jacobian
\newcommand{\cH}{\mathcal{H}}           % Hilbert spaces
\newcommand{\cB}{\mathcal{B}}           % Banach spaces
\newcommand{\cF}{\mathcal{F}}
\newcommand{\cV}{\mathcal{V}}
\newcommand{\cN}{\mathcal{N}}

\newcommand{\cG}{\mathcal{G}}
\newcommand{\mr}[1]{\mathrm{#1}}
\newcommand{\rg}[1]{\mathring{#1}}
\newcommand{\norm}[1]{\|#1\|}
\DeclareMathOperator{\tr}{tr}
\DeclareMathOperator{\diag}{diag}
\newcommand{\ress}{r_{\mathrm{ess}}}

\usepackage{tikz}
\usetikzlibrary{decorations.markings,arrows.meta}
\definecolor{figA}{HTML}{257DE0}
\definecolor{figB}{HTML}{F47230}
\tikzset{traj/.style={figA,semithick,postaction={decorate},decoration={markings,mark=at position 0.45 with {\arrow{Stealth[length=4pt]}}}}}
\newcommand{\blob}{(1.7,0.05) (1.3,0.85) (0.3,1.1) (-0.8,0.95) (-1.6,0.25) (-1.3,-0.7) (-0.2,-1.0) (1.0,-0.85)}

\title{Koopman Operator, Koopman Spectrum, and Their Learning on Reproducing Kernel Banach Spaces}
\author{Wentao Tang\thanks{Department of Chemical and Biomolecular Engineering, North Carolina State University, Raleigh, NC 27695, USA (\texttt{wtang23@ncsu.edu}). This work was supported by the American Chemical Society Petroleum Research Fund (ACS PRF \#66911-DNI9) and the U.S.\ National Science Foundation (NSF CBET \#2414369).}}
\date{}

\begin{document}
\maketitle

\begin{center}
\fbox{\parbox{0.92\linewidth}{\small
The current version of the preprint is produced by Claude (Anthropic) Opus 5.5. The author instructed the AI agent to generate the text with the provided key ideas and coworked with the AI agent to revise the paper. To the knowledge of the author, the content provided here is correct. While the paper will be manually rewritten, the author believes that there is value to present this work in a timely manner.}}
\end{center}

\begin{abstract}
The Koopman operator represents a nonlinear dynamical system by a linear operator on a space of observables, and its learning from data and its spectrum underlie many methods for nonlinear analysis and control. For dissipative systems, Lebesgue spaces are ill-suited, and learning requires spaces with continuous point evaluations. We study the Koopman operator of a system with an attracting equilibrium on equilibrium-preserving reproducing kernel spaces of Sobolev type, which consist of functions that vanish linearly at the equilibrium. These spaces are reproducing kernel Banach spaces; in the Hilbert case, their kernel is the product of a linear and a Sobolev kernel. The Koopman operator is bounded on them and generates a strongly continuous semigroup under a factorized smoothness condition on the vector field. Koopman learning is formulated as regularized regression. This yields kernel extended dynamic mode decomposition on the Hilbert space and an optimal-recovery estimator on the Banach space, both with uniform prediction errors that decay with the fill distance of the data, and a finite-time Yosida approximation extends them to the generator. A Lasota--Yorke inequality bounds the essential spectral radius. Under an anisotropy condition that weakens as the integrability index grows, the spectral radius equals the decay rate of the linearization, so that the spectrum characterizes exponential stability. A Markov compactification yields a data-driven estimator whose eigenvalues converge to the Koopman eigenvalues outside an explicit disk, without spurious eigenvalues there. Numerical examples illustrate the results, including a comparison with kernel extended dynamic mode decomposition.
\end{abstract}



% ---------------------------------------------------------------- body (outline)
\section{Introduction}\label{sec:intro}
The Koopman operator of a dynamical system $\dot x=f(x)$ acts on observables $h$ by composition with the flow, $K_th:=h\circ\phi_t$ \cite{koopman1931}. It is linear even when $f$ is nonlinear, and it trades the finite-dimensional nonlinear dynamics for an infinite-dimensional linear one. Since the work of Mezi\'c and coauthors \cite{mezic2005,budisic2012,mezic2013}, this viewpoint has become a standard tool for the analysis, prediction, and model reduction of nonlinear systems \cite{brunton2022}. In systems and control theory, Koopman eigenfunctions characterize global stability and isostables \cite{mauroy2013isostables,mauroy2016}, and lifting the dynamics to a space of observables turns nonlinear control problems into linear or bilinear ones. Examples include model predictive control \cite{korda2018mpc}, control with inputs \cite{proctor2018}, system identification \cite{mauroy2020lifting}, and observer and feedback design; see the surveys \cite{otto2021,bevanda2021} and the monograph \cite{mauroy2020book}. Throughout, the Koopman operator is learned from data by extended dynamic mode decomposition (EDMD) \cite{williams2015edmd}, a Galerkin approximation on a finite dictionary of observables, or by its kernel version \cite{williams2015kernel}.

All of these uses rest on the choice of a function space on which $K_t$ acts, and the operator-theoretic properties of $K_t$ depend on this choice. The classical setting is a Lebesgue space. For a measure-preserving system, $K_t$ is an isometry of $L^2(\mu)$, and its spectral theory is that of a unitary group. On $L^p$ spaces, a composition operator is bounded if and only if the pullback of the measure is controlled by the measure itself, i.e., the Radon--Nikodym derivative is bounded \cite{singh1993}. For dissipative systems, however, Lebesgue spaces are ill-suited. The only invariant measure of a system with a globally attracting equilibrium is the Dirac measure, so $L^2(\mu)$ is one-dimensional. On $L^p$ with respect to the Lebesgue measure, the contraction of volume makes $\norm{K_t}$ grow exponentially, and the spectrum fills a disk of radius larger than one, whatever the stability of the equilibrium (\cref{ex:scalar_linear}). Spaces of analytic functions, such as Hardy and Bergman spaces, avoid this problem. There, composition operators have a rich theory \cite{cowen1995}, and for analytic systems with a stable equilibrium the Koopman spectrum is the lattice generated by the eigenvalues of the linearization \cite{mezic2020,mauroy2013isostables}. However, these spaces require analyticity of both the dynamics and the observables.

A second requirement comes from computation. Data consist of point values of observables along trajectories, so learning the Koopman operator requires point evaluations to be continuous. This is precisely the defining property of a reproducing kernel Hilbert space (RKHS) \cite{aronszajn1950}, or, more generally, of a reproducing kernel Banach space (RKBS) \cite{zhang2009rkbs}. On such spaces, regularized regression has a representer theorem that reduces the learning problem to finitely many coefficients \cite{kimeldorf1971,scholkopf2001,micchelli2004}. Scattered-data approximation theory then provides error bounds in terms of the fill distance of the samples \cite{wendland2005scattered,narcowich2005}. Kernel EDMD is the resulting estimator of the Koopman operator in an RKHS \cite{williams2015kernel,klus2020,kostic2022}. The choice of kernel, however, is not innocent. On the RKHS of the Gaussian kernel, and more generally of analytic positive definite functions, only affine maps induce bounded composition operators \cite{ikeda2022}. Sobolev-type spaces, generated by Mat\'ern or Wendland kernels, are therefore the natural candidates for learning Koopman operators of nonlinear systems.

Spectral properties are central to these uses of the Koopman operator. The spectrum of $K_t$ encodes stability, decay rates, and coherent structures \cite{mezic2005,mauroy2016}, and data-driven methods are routinely judged by the eigenvalues they return. Two questions remain largely open for dissipative systems on kernel spaces. The first is the relation between the spectrum of the Koopman operator and the stability of the equilibrium. Point spectra are not sufficient, since a bounded operator on an infinite-dimensional space can have spectrum without eigenvalues. Indeed, the spectrum--stability relation stated in our earlier work \cite{tang2025l4dc} requires a correction, which is given in \Cref{sec:spectrum}. The second question is whether the eigenvalues of learned finite-rank operators approximate the true ones. EDMD converges only in the strong operator topology \cite{korda2018convergence}. Finite-rank approximations of non-compact operators generally produce spurious eigenvalues, and no algorithm can compute Koopman spectra in general in a single limit \cite{colbrook2024,colbrook2024limits}. Results that guarantee spectral convergence exist for measure-preserving systems on $L^2(\mu)$ \cite{colbrook2024,giannakis2024}, but not, to our knowledge, for dissipative systems on Sobolev-type kernel spaces.

\subsection{Contributions of this paper}\label{sec:contrib}
This paper addresses both questions on equilibrium-preserving reproducing kernel spaces of Sobolev type, and it extends the setting from Hilbert to Banach spaces. Our main contributions are the following.
\begin{enumerate}[label=(\roman*)]
\item We define the equilibrium-preserving spaces $\rg W^{s,p}(\mX)=\Pi(W^{s,p}(\mX)^d)$, $\Pi g=x^\top g$, with the quotient norm, for $1<p<\infty$ and $s>d/p$. We show that they are uniformly convex RKBSs, and that $\rg H^s(\mX)$ is the RKHS of the kernel $x^\top x'\kappa(x,x')$ (\Cref{sec:spaces}). This puts the linear--radial construction of \cite{tang2025l4dc} on a rigorous footing. The Koopman operator is bounded on $\rg W^{s,p}(\mX)$, and it generates a $C_0$-semigroup, under a factorized smoothness condition $f=F(x)x$ with $F\in C^s$. This condition is weaker than $f\in C^{s+1}$, and the Banach scale accommodates systems for which the Hilbert case fails (\cref{ex:sqrt}).
\item We formulate Koopman learning as regularized regression (\Cref{sec:learning}). On $\rg H^s(\mX)$, the Hilbert--Schmidt-regularized problem yields kernel EDMD, with a uniform prediction bound of order $\eta_n^{s-d/2}$ in the fill distance $\eta_n$. On $\rg W^{s,p}(\mX)$, observable-wise regression is nonlinear. We therefore construct a linear estimator by optimal recovery from the dual relation $K_t'\delta_x=\delta_{\phi_t(x)}$, with prediction error of order $\eta_n^{s-d/p}$ and a noise amplification bounded by a constant. A finite-time Yosida approximation extends both estimators to the generator.
\item We characterize the spectrum of $K_t$ on $\rg W^{s,p}(\mX)$ (\Cref{sec:spectrum}). The eigenvalues lie in the disk of radius $\mr e^{-\mu_{\min}t}$ and include $\mr e^{\lambda_i t}$ for the eigenvalues $\lambda_i$ of the linearization. A Lasota--Yorke inequality bounds the essential spectral radius by $\exp[(\frac1p\sum_i\mu_i-(s+1)\mu_{\min})t]$, and this bound is sharp in the isotropic case. Consequently, under an anisotropy condition $\sum_i\mu_i\le ps\,\mu_{\min}$, the spectral radius equals the decay rate of the linearization, and the Koopman semigroup decays at exactly this rate. The condition becomes weaker as $p$ grows, which is a concrete advantage of the Banach setting. For a repelling equilibrium, the instability appears in the spectrum without eigenvalues, through the residual spectrum and an essential spectral radius larger than the linear growth rate (\cref{ex:repel}).
\item We prove consistent spectral approximation from data (\Cref{sec:spec_approx}). A Markov compactification turns $K_t$ into the Koopman operator of a randomly perturbed system. Its positivity yields a Lasota--Yorke inequality that is uniform in the perturbation, and the Keller--Liverani perturbation theory then gives convergence of the eigenvalues of a quadrature-based estimator to those of $K_t$ on $\rg W^{s,p}(\mX)$ outside an explicit disk. In particular, no spurious eigenvalues appear there. Numerical comparisons with kernel EDMD show the robustness of the estimator to noise and to a mismatch between the smoothness of the kernel and that of the dynamics.
\end{enumerate}

\subsection{Relevant works}\label{sec:relevant}
The theory of Koopman operators on RKHSs has advanced considerably. Das and Giannakis \cite{das2020} constructed Koopman spectra in RKHSs for measure-preserving systems, and Giannakis and Valva \cite{giannakis2024} obtained consistent spectral approximation by compactifying the generator. Kostic et al.\ developed operator regression in RKHSs with statistical learning guarantees \cite{kostic2022} and spectral rates \cite{kostic2023}. Ikeda, Ishikawa, and Schlosser \cite{ikeda2024rkbs} gave a general framework for Koopman and Perron--Frobenius operators on RKBSs. For deterministic systems, Philipp, Schaller, Worthmann, and coauthors derived error bounds for kernel EDMD \cite{philipp2024,philipp2025}. Köhne et al.\ \cite{koehne2024} showed that Wendland native spaces are invariant under the Koopman operator and obtained uniform error bounds by interpolation estimates, and Bold et al.\ \cite{bold2024} proved bounds proportional to the distance to the equilibrium, which they used for controller design. Boullé, Colbrook, and Conradie \cite{boulle2025} developed convergent algorithms for spectral properties of Koopman operators on RKHSs. While the present paper was in preparation, Colbrook, Moldenhauer, Philipp, Schaller, and Worthmann \cite{colbrook2026function} released a systematic study of the well-definedness, invariance, boundedness, compactness, and self-adjointness of Koopman operators on spaces of bounded continuous functions, on $L^p$ spaces, and on RKHSs, for deterministic maps and Markov kernels. They found that compactness and self-adjointness are rather restrictive for deterministic dynamics, whereas stochastic smoothing can yield compactness. Our own work introduced Koopman operators on RKHSs adapted to stability analysis. In \cite{tang2025l4dc}, the Koopman operator was defined on the RKHS of a linear--radial product kernel, whose elements vanish at the equilibrium, and its spectrum was related to the stability of the equilibrium. This construction was then used for the data-driven estimation of Lyapunov functions \cite{tang2026lyapunov,tang2024weighted} and of domains of attraction \cite{tang2026doa}, for Koopman--Luenberger observers \cite{tang2026observer}, and for controller synthesis through the Koopman--Nemytskii operator \cite{tang2025nemytskii} and Koopman--Lyapunov and Koopman--Riccati equations \cite{tang2026riccati}.

The results relate to existing work as follows. Mezi\'c \cite{mezic2020}, Mauroy, Mezi\'c, and Moehlis \cite{mauroy2013isostables}, and Lan and Mezi\'c \cite{lan2013} described the Koopman spectrum of systems with a stable equilibrium as the lattice generated by the eigenvalues of $J=\mD f(0)$, on spaces of analytic functions or for analytic conjugacies. On a Sobolev-type space of finite smoothness, the spectrum is larger: it contains a disk of essential spectrum whose radius is given by \cref{thm:ess}, and only the lattice points outside this disk are isolated eigenvalues. The analytic picture is recovered in the limit $s\to\infty$. Mauroy and Mezi\'c \cite{mauroy2016} characterized global stability by the existence of Koopman eigenfunctions with prescribed properties. We characterize it instead by the spectral radius of the operator on a fixed function space, which requires no eigenfunction to be computed. Colbrook and coauthors \cite{colbrook2024,colbrook2024limits} established rigorous spectral computations and their limits for measure-preserving systems on $L^2(\mu)$, and \cite{boulle2025} for RKHSs. Our spectral approximation result concerns dissipative systems, where $L^2(\mu)$ degenerates. It exploits the a priori information that the Lasota--Yorke inequality provides, and it does not conflict with the impossibility results of \cite{colbrook2024limits} (\cref{rem:sci}). Philipp, Schaller, Worthmann, and coauthors \cite{philipp2024,philipp2025,koehne2024,bold2024} obtained error bounds for kernel EDMD on Sobolev-type RKHSs, including the invariance of Wendland native spaces and bounds proportional to the distance to the equilibrium. In the equilibrium-preserving spaces, this proportionality is a property of the function space itself, $|u(x)|\le c|x|\norm u$. Our prediction bounds extend to RKBSs, and we add the spectral analysis and spectral approximation, which these works do not address. Finally, unlike the unitary setting of \cite{giannakis2024}, our compactification serves to preserve a Lasota--Yorke contraction rather than skew-adjointness, and it is applied directly to $K_t$ rather than to the resolvent of the generator. This is consistent with the observation of \cite{colbrook2026function} that the Koopman operator of a deterministic system is rarely compact, while Markov smoothing restores compactness. Here, the essential spectral radius quantifies how far $K_t$ is from compact on $\rg W^{s,p}(\mX)$, and the vanishing smoothing recovers its isolated eigenvalues.

\subsection{Organization and notation}\label{sec:org}
The paper is organized as follows. \Cref{sec:prelim} recalls Koopman operators and regression on RKHSs and RKBSs, with explicit kernels for Sobolev RKBSs through Bessel potentials. \Cref{sec:spaces} defines the equilibrium-preserving spaces and proves the boundedness and strong continuity of the Koopman semigroup. \Cref{sec:learning} formulates and analyzes Koopman learning in discrete and continuous time and illustrates the bounds numerically. \Cref{sec:spectrum} studies the spectrum of the Koopman operator and its relation to stability. \Cref{sec:spec_approx} develops the compactified estimator and its spectral convergence and compares it with kernel EDMD. \Cref{sec:conclusions} concludes. The code reproducing all figures is provided as a Jupyter notebook in the supplementary materials.

Lower-case letters denote scalars, vectors, and vector-valued functions, upper-case letters denote matrices and operators, blackboard bold letters denote sets, and calligraphic letters denote Hilbert and Banach spaces. We write $\mR$ and $\mC$ for the real and complex numbers, $\mbb B_r(x)$ for the open ball of radius $r$ centered at $x$, $\mbb B=\mbb B_1(0)$, $|x|$ for the Euclidean norm and $|x|_q$ for the $\ell^q$-norm of $x\in\mR^d$, and $[x]_k$ for the $k$-th component of $x$. The derivative of a map is $\mD$, and $\mD^k$ denotes the $k$-th derivative tensor. For an open set $\mX\subseteq\mR^d$, $C^s(\overline\mX)$, $L^p(\mX)$, $W^{s,p}(\mX)$, and $H^s(\mX)=W^{s,2}(\mX)$ are the usual spaces of continuously differentiable, $p$-integrable, and Sobolev functions. For a Banach space $\cB$, $\cB^*$ is its dual, $\langle\cdot,\cdot\rangle$ the duality pairing, and $T'$ the dual of an operator $T$; $\sigma(T)$, $\sigma_p(T)$, $r(T)$, and $\ress(T)$ denote the spectrum, point spectrum, spectral radius, and essential spectral radius. A reproducing kernel is denoted by $\kappa$, and the evaluation functional at $x$ by $\delta_x$. Generic constants $c$ may change from line to line.

\section{Koopman operators and kernel regression}\label{sec:prelim}
This section introduces the Koopman operator and the regression problem through which it is learned, first on a reproducing kernel Hilbert space and then on a reproducing kernel Banach space. Throughout, $|\cdot|$ is the Euclidean norm on $\mR^d$, $\norm{\cdot}$ the induced matrix norm, and $\mD$ the derivative (Jacobian) of a map. For a domain $\mX\subseteq\mR^d$, an integer $s\ge0$, and $1<p<\infty$, $W^{s,p}(\mX)$ is the Sobolev space of functions whose weak derivatives up to order $s$ lie in $L^p(\mX)$, with
\begin{equation}\label{eq:Wsp_norm}
\norm{u}_{W^{s,p}(\mX)}:=\Big(\sum_{|\alpha|\le s}\norm{\partial^\alpha u}_{L^p(\mX)}^p\Big)^{1/p},
\qquad
|u|_{W^{s,p}(\mX)}:=\Big(\sum_{|\alpha|= s}\norm{\partial^\alpha u}_{L^p(\mX)}^p\Big)^{1/p},
\end{equation}
and $H^s(\mX):=W^{s,2}(\mX)$ \cite{adams2003}. All function spaces are real.

\subsection{The Koopman operator}\label{sec:koopman}
We consider the autonomous system
\begin{equation}\label{eq:sys}
\dot x(t)=f(x(t)),\qquad x(0)=x_0,
\end{equation}
under the following standing assumption.

\begin{assumption}\label{ass:sys} The system \eqref{eq:sys} satisfies the following conditions.
\begin{enumerate}[label=(\roman*)]
\item The vector field $f:\mbb O\to\mR^d$ is continuously differentiable on an open set $\mbb O\subseteq\mR^d$. (Additional smoothness is imposed in \Cref{sec:spaces} when needed.)
\item $\mX$ is a bounded Lipschitz domain with $\overline{\mX}\subseteq\mbb O$, and it is forward invariant: the solution of \cref{eq:sys} starting from any $x_0\in\mX$ exists for all $t\ge0$ and remains in $\mX$.
\item The origin is an equilibrium in $\mX$: $0\in\mX$ and $f(0)=0$. We write $J:=\mD f(0)$.
\end{enumerate}
\end{assumption}

Under \cref{ass:sys}, the flow $\phi_t:\mX\to\mX$, $\phi_t(x_0):=x(t)$, is well defined for $t\ge0$, satisfies $\phi_0=\mathrm{id}$ and $\phi_{t+\tau}=\phi_t\circ\phi_\tau$, and each $\phi_t$ is a $C^1$ diffeomorphism of $\mX$ onto its image, with $\det\mD\phi_t(x)=\exp\big(\int_0^t\operatorname{div}f(\phi_\tau(x))\,\mr d\tau\big)>0$. Moreover, $\phi_t(0)=0$ and $\mD\phi_t(0)=\mr e^{Jt}$.

\begin{definition}[Koopman operator]\label{def:koopman}
For $t\ge0$, the \emph{Koopman operator} $K_t$ acts on functions $h:\mX\to\mR$ by composition with the flow:
\[
(K_th)(x):=h(\phi_t(x)),\qquad x\in\mX.
\]
\end{definition}

Each $K_t$ is linear, even though $f$ is nonlinear, and $\{K_t\}_{t\ge0}$ is a semigroup: $K_0=I$ and $K_{t+\tau}=K_tK_\tau$ \cite{koopman1931,budisic2012}. On $C^1$ functions, $\frac{\mr d}{\mr dt}K_th|_{t=0}=\nabla h\cdot f$, which is the infinitesimal generator. Data are usually collected at a fixed sampling time $\Delta t>0$, and we then write $K:=K_{\Delta t}$, which is the Koopman operator of the discrete-time system $x^+=\phi_{\Delta t}(x)$.

\Cref{def:koopman} is purely algebraic. To speak of the spectrum of $K_t$, or to learn it from data, we must fix a Banach space $\cF$ of functions on $\mX$ and know that $K_t\cF\subseteq\cF$. Invariance is the hard part, and it is the subject of \Cref{sec:spaces,sec:spectrum}. Once it holds, boundedness is automatic whenever point evaluations are continuous, which is the defining property of the reproducing kernel spaces used below.

\begin{lemma}\label{lem:closedgraph}
Let $\cF$ be a Banach space of functions on $\mX$ on which every point evaluation $\delta_x:h\mapsto h(x)$ is continuous. If $K_t\cF\subseteq\cF$, then $K_t:\cF\to\cF$ is bounded.
\end{lemma}
\begin{proof}
By the closed graph theorem, it suffices to show that $h_k\to h$ and $K_th_k\to g$ in $\cF$ imply $g=K_th$. For every $x\in\mX$, continuity of $\delta_x$ and $\delta_{\phi_t(x)}$ gives $g(x)=\lim_k(K_th_k)(x)=\lim_kh_k(\phi_t(x))=h(\phi_t(x))=(K_th)(x)$.
\end{proof}

\subsection{Learning as regression from scattered samples}\label{sec:regression}
Suppose we observe $n$ snapshot pairs $(x_i,y_i)$ with $y_i=\phi_{\Delta t}(x_i)$, $i=1,\dots,n$, and let $\mX_n:=\{x_1,\dots,x_n\}\subseteq\overline{\mX}$. For an observable $h$, the function $Kh$ is unknown, but its values at the sample points are available, since $(Kh)(x_i)=h(y_i)$. Learning the action of $K$ on $h$ is therefore a regression problem: an unknown function is to be recovered from (possibly noisy) samples of it on $\mX_n$. In the remainder of this section, we study this problem for a generic unknown function, again denoted by $h$, under the data model
\begin{equation}\label{eq:data}
z_i=h(x_i)+\varepsilon_i,\qquad |\varepsilon_i|\le\delta,\qquad i=1,\dots,n,
\end{equation}
where $\delta\ge0$ bounds the noise (or the inexactness of the snapshot data). We write $S_n:u\mapsto(u(x_1),\dots,u(x_n))^\top$ for the sampling operator and $z:=(z_1,\dots,z_n)^\top$. On any function space $\cF$ with continuous point evaluations (an RKHS or an RKBS), $S_n=(\delta_{x_1},\dots,\delta_{x_n})^\top$ is a bounded linear map $\cF\to\mR^n$, and its adjoint is $S_n^*:\mR^n\to\cF^*$, $a\mapsto\sum_ia_i\delta_{x_i}$; in an RKHS, $\cF^*$ is identified with $\cF$ and $S_n^*a=\sum_ia_i\kappa_{x_i}$. When several sample sets occur, as in \Cref{sec:learning}, we write $S_n^X$ and $S_n^{\tilde Y}$ for the sampling operators at the points $x_i$ and $\tilde y_i$. The Koopman operator re-enters in \cref{rem:koopman_bound}, where the unknown function is $Kh$.

In both the Hilbert and the Banach setting, the analysis follows the same four steps: a regularized regression problem is posed on the function space; a representer theorem shows that its solution is determined by $n$ coefficients; these coefficients are computed from a finite-dimensional problem; and the error of the resulting regressor is bounded. The last step relies on the geometry of the sample set, which is measured by its \emph{fill distance}
\[
\eta_n:=\sup_{x\in\mX}\min_{1\le i\le n}|x-x_i|,
\]
i.e., the radius of the largest ball centred in $\mX$ that contains no sample point, and on \emph{sampling inequalities}, which bound a Sobolev function by its smoothness and its values on $\mX_n$. The following form is due to Wendland and Rieger \cite{wendland2005approximate}; see also \cite{narcowich2005,arcangeli2007} for fractional orders.

\begin{lemma}[Sampling inequality]\label{lem:sampling}
Let $\mX\subseteq\mR^d$ be a bounded Lipschitz domain, $1<p<\infty$, $1\le q\le\infty$, and let $s,m$ be integers with $0\le m<s-d/p$. There exist constants $c,\eta_0>0$, depending only on $\mX,s,p,q,m$, such that for every finite $\mX_n\subseteq\overline\mX$ with $\eta_n\le\eta_0$ and every $u\in W^{s,p}(\mX)$,
\begin{equation}\label{eq:sampling}
\norm u_{W^{m,q}(\mX)}\le c\Big(\eta_n^{\,s-m-d(1/p-1/q)_+}\,|u|_{W^{s,p}(\mX)}+\eta_n^{-m}\max_{1\le i\le n}|u(x_i)|\Big).
\end{equation}
\end{lemma}

The first term in \cref{eq:sampling} is the price of smoothness between the samples, and the second is controlled by how well $u$ is fitted at the samples. Applied to $u=h-\hat h$ for a regressor $\hat h$, \cref{eq:sampling} reduces the error analysis to two quantities, a bound on $\hat h$ in the strong norm and a bound on the residuals $|\hat h(x_i)-h(x_i)|$, both of which follow from the optimality of $\hat h$ (\cref{prop:rkhs_bound,thm:rkbs_bound}). The fill distance itself is easily controlled for random samples.

\begin{remark}[Random samples]\label{rem:random}
If $x_1,\dots,x_n$ are i.i.d.\ with a density bounded below by $\rho_0>0$ on $\mX$, then $\eta_n=O\big((\log n/n)^{1/d}\big)$ with high probability. Indeed, a Lipschitz domain satisfies $|\mbb B_r(\xi)\cap\mX|\ge c_2r^d$, where $\mbb B_r(\xi):=\{x:|x-\xi|<r\}$, for all $\xi\in\overline\mX$ and $r\le r_0$. Take an $r$-net $\{\xi_j\}_{j=1}^{m_r}$ of $\overline\mX$ with $m_r\le c_1r^{-d}$. If every $\mbb B_r(\xi_j)\cap\mX$ contains a sample, then $\eta_n\le2r$, and the probability that some of them is empty is at most $m_r(1-\rho_0c_2r^d)^n\le c_1r^{-d}\exp(-\rho_0c_2nr^d)$. Choosing $r^d=c_3\log n/n$ makes this probability $O(n^{-1})$, and the deterministic bounds below then hold with this probability.
\end{remark}

\subsection{Regression on a reproducing kernel Hilbert space}\label{sec:rkhs}
A Hilbert space $\cH$ of functions on $\mX$ is a \emph{reproducing kernel Hilbert space} (RKHS) if every point evaluation $\delta_x$ is continuous on $\cH$. By the Riesz representation theorem, there is then a unique $\kappa_x\in\cH$ with
\begin{equation}\label{eq:reproducing}
h(x)=\langle h,\kappa_x\rangle_{\cH}\qquad\forall h\in\cH,
\end{equation}
and $\kappa(x,x'):=\langle \kappa_{x'},\kappa_x\rangle_{\cH}=\kappa_{x'}(x)$ is a symmetric positive semidefinite kernel. Conversely, by the Moore--Aronszajn theorem \cite{aronszajn1950}, every symmetric positive semidefinite kernel $\kappa$ on $\mX\times\mX$ is the reproducing kernel of a unique RKHS $\cH_\kappa$, the completion of $\operatorname{span}\{\kappa_x:x\in\mX\}$ under $\langle \kappa_{x'},\kappa_x\rangle=\kappa(x,x')$.

The RKHS relevant to this paper is the Sobolev space, and its reproducing property rests on the Sobolev embedding theorem. For real $\tau\ge0$, we define $H^\tau(\mX)$ as the space of restrictions to $\mX$ of functions in $H^\tau(\mR^d)=\{u\in L^2(\mR^d):(1+|\omega|^2)^{\tau/2}\hat u\in L^2\}$, with the quotient norm; for integer $\tau$ and a bounded Lipschitz domain, this norm is equivalent to \cref{eq:Wsp_norm} because such a domain admits a bounded extension operator $H^\tau(\mX)\to H^\tau(\mR^d)$ \cite{adams2003,stein1970}.

\begin{proposition}[Sobolev RKHS]\label{prop:sobolev_rkhs}
Let $\mX\subseteq\mR^d$ be a bounded Lipschitz domain and let $s>d/2$ be an integer.
\begin{enumerate}[label=(\alph*)]
\item\label{it:Hs_rkhs} $H^s(\mX)$ is an RKHS whose point evaluations are uniformly bounded in $H^s(\mX)^*$.
\item\label{it:Hs_kernel} Let $\kappa(x,x')=\varphi(|x-x'|)$, where $\kappa_0:=\varphi(|\cdot|)\in L^1(\mR^d)\cap C(\mR^d)$ and, for some $\tau>d/2$ and constants $0<c_1\le c_2$, its Fourier transform satisfies
\begin{equation}\label{eq:sobolev_kernel}
c_1\big(1+|\omega|^2\big)^{-\tau}\le\hat\kappa_0(\omega)\le c_2\big(1+|\omega|^2\big)^{-\tau}\qquad\forall\omega\in\mR^d.
\end{equation}
Then $\kappa$ is positive definite, and the RKHS $\cH_\kappa$ of $\kappa$ restricted to $\mX\times\mX$ coincides with $H^\tau(\mX)$, with equivalent norms.
\end{enumerate}
\end{proposition}
\begin{proof}
\ref{it:Hs_rkhs} Since $2s>d$ and $\mX$ is a bounded Lipschitz domain, the Sobolev embedding theorem \cite{adams2003} gives a constant $c_{\mr{emb}}$ such that every $u\in H^s(\mX)$ has a continuous representative, which extends continuously to $\overline\mX$, with $\sup_{x\in\mX}|u(x)|\le c_{\mr{emb}}\norm u_{H^s(\mX)}$. Identifying $u$ with this representative, $|\delta_xu|\le c_{\mr{emb}}\norm u_{H^s(\mX)}$ for all $x\in\mX$, so every point evaluation is continuous, with norm at most $c_{\mr{emb}}$.

\ref{it:Hs_kernel} Since $\hat\kappa_0>0$ and $\kappa_0\in L^1\cap C$, $\kappa_0$ is positive definite by Bochner's theorem, and the native space (the RKHS) of $\kappa$ on $\mR^d$ consists of those $u\in L^2(\mR^d)\cap C(\mR^d)$ with $\norm{u}^2=(2\pi)^{-d/2}\int|\hat u(\omega)|^2/\hat\kappa_0(\omega)\,\mr d\omega<\infty$ \cite{wendland2005scattered}. By \cref{eq:sobolev_kernel}, this norm is equivalent to $\big(\int|\hat u(\omega)|^2(1+|\omega|^2)^\tau\mr d\omega\big)^{1/2}$, which is the norm of $H^\tau(\mR^d)$; continuity of the elements is automatic since $\tau>d/2$. By Aronszajn's restriction theorem \cite{aronszajn1950}, the RKHS of the restricted kernel consists of the restrictions $u|_{\mX}$ of the functions $u$ in the native space, normed by the infimum of the native norm over all such extensions. Since the norm of $H^\tau(\mX)$ is, by definition, the infimum of $\norm{u}_{H^\tau(\mR^d)}$ over the same extensions, the norm equivalence on $\mR^d$ passes to $\mX$ with the same constants.
\end{proof}

The reproducing kernel of $H^s(\mX)$ for the norm \cref{eq:Wsp_norm} is not explicit, but by \cref{prop:sobolev_rkhs}\ref{it:Hs_kernel} any radial kernel whose Fourier transform decays like $(1+|\omega|^2)^{-\tau}$ gives an equivalent norm on $H^\tau(\mX)$; this is how Sobolev RKHSs are used in computations. Two families are standard \cite{wendland2005scattered}. The Mat\'ern (Sobolev spline) kernel $\kappa_0(x)=c_\tau|x|^{\tau-d/2}\mr K_{\tau-d/2}(|x|)$, where $\mr K_{\tau-d/2}$ is the modified Bessel function of the second kind and $c_\tau>0$ a normalizing constant, satisfies \cref{eq:sobolev_kernel} with $\hat\kappa_0(\omega)=(1+|\omega|^2)^{-\tau}$ for every $\tau>d/2$. The compactly supported Wendland function $\varphi_{d,\ell}$ with $\ell\in\mathbb N$ satisfies \cref{eq:sobolev_kernel} with $\tau=(d+1)/2+\ell$ when $d\ge3$ or $\ell\ge1$; its compact support makes the Gram matrices sparse. In what follows, \emph{Sobolev kernel} refers to any kernel satisfying the hypotheses of \cref{prop:sobolev_rkhs}\ref{it:Hs_kernel}. We write $c_{\cH}$ for a constant with $\norm u_{H^s(\mX)}\le c_{\cH}\norm u_{\cH}$.

Given data \cref{eq:data}, the kernel ridge regressor of $h$ is
\begin{equation}\label{eq:krr}
\hat h:=\operatorname*{arg\,min}_{u\in\cH}\ \frac1n\sum_{i=1}^n\big(u(x_i)-z_i\big)^2+\gamma\norm u_{\cH}^2,
\end{equation}
with regularization parameter $\gamma>0$. The objective is continuous, strictly convex, and coercive on $\cH$, so $\hat h$ exists and is unique. Although \cref{eq:krr} is posed on an infinite-dimensional space, its solution lies in an $n$-dimensional subspace determined by the samples.

\begin{theorem}[Representer theorem \cite{kimeldorf1971,scholkopf2001}]\label{thm:rep_rkhs}
The minimizer of \cref{eq:krr} lies in the span of $\kappa_{x_1},\dots,\kappa_{x_n}$.
\end{theorem}
\begin{proof}
Let $\Pi_n$ be the orthogonal projection onto $\cV_n:=\operatorname{span}\{\kappa_{x_i}\}_{i=1}^n$. For any $u\in\cH$, $u-\Pi_nu\perp \kappa_{x_i}$, so $(\Pi_nu)(x_i)=u(x_i)$ by \cref{eq:reproducing}, while $\norm{\Pi_nu}_{\cH}\le\norm u_{\cH}$ with equality only if $u\in\cV_n$. Hence replacing $u$ by $\Pi_nu$ never increases the objective, and strictly decreases it unless $u\in\cV_n$.
\end{proof}

Writing $\hat h=\sum_{j=1}^na_jk_{x_j}$ and letting $G:=[\kappa(x_i,x_j)]_{i,j=1}^n$ be the Gram matrix, we have $S_n\hat h=Ga$ and $\norm{\hat h}_{\cH}^2=a^\top Ga$. Thus \cref{eq:krr} reduces to the quadratic program $\min_{a\in\mR^n}\frac1n|Ga-z|^2+\gamma a^\top Ga$, whose solution is
\begin{equation}\label{eq:krr_solution}
a=(G+n\gamma I)^{-1}z,\qquad \hat h(x)=\sum_{j=1}^na_j\kappa(x,x_j).
\end{equation}
In particular, the map $z\mapsto\hat h$ is \emph{linear}. If $\kappa$ is strictly positive definite and the $x_i$ are distinct, then $G\succ0$, and $\gamma\to0$ recovers the kernel interpolant $a=G^{-1}z$. The accuracy of $\hat h$ is quantified by the following deterministic bound. It is the Hilbert-space case of \cref{thm:rkbs_bound} below, and we state it separately because it is the classical result of \cite{wendland2005approximate}.

\begin{proposition}\label{prop:rkhs_bound}
Let $\cH$ be an RKHS with $\norm\cdot_{H^s(\mX)}\le c_{\cH}\norm\cdot_{\cH}$ for some integer $s>d/2$, let $h\in\cH$, and let $\hat h$ solve \cref{eq:krr} with data \cref{eq:data}. Then
\[
\norm{\hat h}_{\cH}\le\Big(\norm h_{\cH}^2+\frac{\delta^2}{\gamma}\Big)^{1/2},
\qquad
\max_i|\hat h(x_i)-h(x_i)|\le\delta+\big(n\delta^2+n\gamma\norm h_{\cH}^2\big)^{1/2}.
\]
Consequently, if $\eta_n\le\eta_0$, then with $c$ from \cref{lem:sampling} ($p=2$, $q=\infty$, $m=0$),
\[
\norm{h-\hat h}_{L^\infty(\mX)}\le c\Big[c_{\cH}\,\eta_n^{\,s-d/2}\big(\norm h_{\cH}+\norm{\hat h}_{\cH}\big)+\max_i|\hat h(x_i)-h(x_i)|\Big].
\]
In the noise-free case $\delta=0$ with $n\gamma=\eta_n^{2s-d}$, this gives\[\norm{h-\hat h}_{L^\infty(\mX)}\le c(2c_{\cH}+1)\,\eta_n^{\,s-d/2}\norm h_{\cH}.\]
\end{proposition}
\begin{proof}
This is \cref{thm:rkbs_bound} with $\cB=\cH$, $p=r=2$, $\cV=\cH$, and $g=h$.
\end{proof}

Combined with \cref{rem:random}, the rate $\eta_n^{s-d/2}$ becomes $(\log n/n)^{(s-d/2)/d}$ with high probability for random samples. The bound requires $h\in\cH$, so the smoothness index $s>d/2$ is a hypothesis on the \emph{unknown function}. For Koopman learning, where the unknown function is $Kh$, it becomes a hypothesis on the dynamics through the invariance $K\cH\subseteq\cH$.

\subsection{Sobolev reproducing kernel Banach spaces}\label{sec:rkbs_geom}
The requirement $s>d/2$ is restrictive when $d\ge2$. For example, a Lipschitz function on $\mX\subseteq\mR^2$ lies in $W^{1,p}(\mX)$ for every $p<\infty$, but in general not in any $H^s(\mX)$ with $s>1$. Hence no Sobolev RKHS contains it, whereas $W^{1,p}(\mX)$ with $p>2$ is a space of continuous functions that does. Replacing $L^2$ by $L^p$ thus trades integrability for smoothness, at the price of losing the Hilbert structure. The appropriate replacement for an RKHS is the following.

\begin{definition}[RKBS]\label{def:rkbs}
A Banach space $\cB$ of functions on $\mX$ is a \emph{reproducing kernel Banach space} (RKBS) if every point evaluation $\delta_x$ is continuous on $\cB$, i.e., $\delta_x\in\cB^*$ for all $x\in\mX$.
\end{definition}

This is the weakest of the definitions in the literature \cite{zhang2009rkbs}. What makes regression on an RKBS tractable is not the definition itself but the geometry of the norm, which the Sobolev spaces with $1<p<\infty$ possess.

\begin{proposition}[Sobolev RKBS]\label{prop:sobolev_rkbs}
Let $\mX\subseteq\mR^d$ be a bounded Lipschitz domain, let $1<p<\infty$, and let $s>d/p$ be an integer. Then $\cB:=W^{s,p}(\mX)$, with the norm \cref{eq:Wsp_norm}, has the following properties.
\begin{enumerate}[label=(\alph*)]
\item\label{it:Wsp_rkbs} $\cB$ is an RKBS, and $\sup_{x\in\mX}\norm{\delta_x}_{\cB^*}<\infty$.
\item\label{it:Wsp_geom} $\cB$ is uniformly convex and uniformly smooth. In particular, $\cB$ is reflexive and strictly convex, and its norm is Fr\'echet differentiable on $\cB\setminus\{0\}$.
\end{enumerate}
\end{proposition}
\begin{proof}
\ref{it:Wsp_rkbs} Since $sp>d$ and $\mX$ is a bounded Lipschitz domain, the Sobolev embedding theorem \cite{adams2003} gives a constant $c_{\mr{emb}}$ such that every $u\in W^{s,p}(\mX)$ has a continuous representative, extending continuously to $\overline\mX$, with $\sup_{x\in\mX}|u(x)|\le c_{\mr{emb}}\norm u_{W^{s,p}(\mX)}$. As in \cref{prop:sobolev_rkhs}, every point evaluation is then continuous with norm at most $c_{\mr{emb}}$.

\ref{it:Wsp_geom} Let $m_s$ be the number of multi-indices $\alpha$ with $|\alpha|\le s$, and let $L^p(\mX)^{m_s}_p$ be the $\ell^p$-sum of $m_s$ copies of $L^p(\mX)$, which is isometric to $L^p$ on the disjoint union of $m_s$ copies of $\mX$. By Clarkson's inequalities, it is uniformly convex, and since its dual is the corresponding $L^{p'}$-space, which is also uniformly convex, it is uniformly smooth \cite{brezis2011,cioranescu1990}. By \cref{eq:Wsp_norm}, $u\mapsto(\partial^\alpha u)_{|\alpha|\le s}$ is a linear isometry of $\cB$ into $L^p(\mX)^{m_s}_p$, and its range is closed because $\cB$ is complete. Uniform convexity and uniform smoothness are defined through the norm on two-dimensional subspaces, so they pass to closed subspaces. Finally, uniformly convex spaces are reflexive (Milman--Pettis) and strictly convex, and uniformly smooth spaces have norms that are Fr\'echet differentiable away from the origin \cite{cioranescu1990}.
\end{proof}

Taking $p=2$ in \cref{prop:sobolev_rkbs} recovers \cref{prop:sobolev_rkhs}\ref{it:Hs_rkhs}. When $\cB$ carries an equivalent norm, we write $c_{\cB}$ for a constant with $\norm u_{W^{s,p}(\mX)}\le c_{\cB}\norm u_{\cB}$.

Differentiability of the norm provides a substitute for the inner product. The \emph{duality map} $\Gamma:\cB\to\cB^*$ assigns to $u$ the unique functional with $\langle\Gamma(u),u\rangle=\norm u_{\cB}^2$ and $\norm{\Gamma(u)}_{\cB^*}=\norm u_{\cB}$; equivalently, $\Gamma$ is the gradient of $\frac12\norm\cdot_{\cB}^2$ \cite{cioranescu1990}. For the norm \cref{eq:Wsp_norm},
\begin{equation}\label{eq:duality_map}
\langle\Gamma(u),v\rangle=\norm u_{W^{s,p}(\mX)}^{2-p}\sum_{|\alpha|\le s}\int_{\mX}|\partial^\alpha u|^{p-2}\,\partial^\alpha u\;\partial^\alpha v\,\mr dx,
\end{equation}
as one checks by Hölder's inequality. Since $\cB$ is reflexive, strictly convex, and smooth, $\Gamma$ is a bijection of $\cB$ onto $\cB^*$, positively homogeneous, and nonlinear unless $p=2$. Its inverse is the duality map $\Gamma_*$ of $\cB^*$, i.e., the gradient of $\frac12\norm\cdot_{\cB^*}^2$. The bracket $[v,u]:=\langle\Gamma(u),v\rangle$ is a \emph{semi-inner product} in the sense of Lumer and Giles \cite{lumer1961,giles1967}: it is linear in $v$ and satisfies $[u,u]=\norm u^2$ and $|[v,u]|\le\norm v\norm u$, but it is neither symmetric nor additive in $u$.

The semi-inner product yields a reproducing kernel. Since $\delta_x\in\cB^*$, we may define $\kappa_x:=\Gamma^{-1}(\delta_x)\in\cB$, which is consistent with the notation of \Cref{sec:rkhs} because $\Gamma^{-1}(\delta_x)$ is the Riesz representer of $\delta_x$ when $p=2$. Then
\begin{equation}\label{eq:sip_reproducing}
h(x)=\langle\delta_x,h\rangle=[h,\kappa_x]\qquad\forall h\in\cB.
\end{equation}
This is the analogue of \cref{eq:reproducing}, and $\kappa(y,x):=\kappa_x(y)$ is the semi-inner-product reproducing kernel of \cite{zhang2009rkbs}. For the norm \cref{eq:Wsp_norm}, $\kappa_x$ is characterized only implicitly: by \cref{eq:duality_map}, it is the minimizer of $\frac12\norm u_{\cB}^2-u(x)$, i.e., the solution of a quasilinear elliptic equation of order $2s$ of $p$-Laplacian type with a point source at $x$. The reason is that \cref{eq:Wsp_norm} embeds $\cB$ isometrically as a \emph{subspace} of an $L^p$-space, so that $\cB^*$ is a \emph{quotient} of an $L^{p'}$-space and $\delta_x$ has many $L^{p'}$-representers, among which the one of minimal norm must be found.

The situation is reversed if $W^{s,p}(\mX)$ is normed through the Bessel potential, which presents $\cB$ as a quotient of $L^p(\mR^d)$. Let $b_s$ be the Bessel kernel of order $s>0$, defined by $\hat b_s(\omega)=(1+|\omega|^2)^{-s/2}$ with the Fourier convention of \cref{prop:sobolev_rkhs}. It is radial, positive, and integrable; explicitly, $b_s(z)=c_{s,d}|z|^{(s-d)/2}\mr K_{(d-s)/2}(|z|)$, so it decays exponentially as $|z|\to\infty$ and behaves like $|z|^{s-d}$ as $z\to0$ when $s<d$ (logarithmically when $s=d$, and boundedly when $s>d$) \cite{stein1970}. In particular,
\begin{equation}\label{eq:bessel_Lp}
b_s\in L^{p'}(\mR^d)\iff s>d/p,
\end{equation}
which is exactly the condition under which $W^{s,p}(\mX)$ is an RKBS. For real $s>0$, the Bessel potential space on $\mX$ is
\begin{equation}\label{eq:bessel_norm}
H^{s,p}(\mX):=\big\{(b_s*w)|_{\mX}:w\in L^p(\mR^d)\big\},\qquad
\norm u_{H^{s,p}(\mX)}:=\inf\big\{\norm w_{L^p(\mR^d)}:(b_s*w)|_{\mX}=u\big\}.
\end{equation}
For integer $s$ and a bounded Lipschitz domain, $H^{s,p}(\mX)=W^{s,p}(\mX)$ with equivalent norms, by Calder\'on's theorem $H^{s,p}(\mR^d)=W^{s,p}(\mR^d)$ and the bounded extension operator $W^{s,p}(\mX)\to W^{s,p}(\mR^d)$ \cite{stein1970}. For $p=2$, $H^{s,2}(\mX)=H^s(\mX)$ with the norm of \cref{prop:sobolev_rkhs}, up to a constant factor.

\begin{proposition}[Bessel potential kernel]\label{prop:bessel_kernel}
Let $1<p<\infty$ and $s>d/p$, and let $\cB:=H^{s,p}(\mX)$ with the norm \cref{eq:bessel_norm}. Then $\cB$ is a uniformly convex and uniformly smooth RKBS, $\norm{\delta_x}_{\cB^*}=\norm{b_s}_{L^{p'}(\mR^d)}$ for every $x\in\mX$, and
\begin{equation}\label{eq:bessel_kernel}
\begin{aligned}
\kappa_x(y)&=\norm{b_s}_{L^{p'}(\mR^d)}^{2-p'}\int_{\mR^d}b_s(y-z)\,b_s(x-z)^{p'-1}\,\mr dz\\
&=\norm{b_s}_{L^{p'}(\mR^d)}^{2-p'}\big(b_s*b_s^{\,p'-1}\big)(y-x),\qquad x,y\in\mX.
\end{aligned}
\end{equation}
In particular, $\kappa(y,x)=\kappa_x(y)$ is a radial function of $y-x$, hence symmetric, and it does not depend on $\mX$. For $p=2$, it reduces to $b_s*b_s$, a constant multiple of $b_{2s}$, which is the Mat\'ern kernel of order $\tau=s$ in \cref{prop:sobolev_rkhs}.
\end{proposition}
\begin{proof}
Let $Q:L^p(\mR^d)\to\cB$, $Qw:=(b_s*w)|_{\mX}$. By Hölder's inequality and \cref{eq:bessel_Lp}, $|(b_s*w)(x)|\le\norm{b_s}_{L^{p'}}\norm w_{L^p}$, so $Q$ maps into bounded functions, $\ker Q$ is closed, and, by \cref{eq:bessel_norm}, $Q$ induces an isometric isomorphism $L^p(\mR^d)/\ker Q\cong\cB$. Hence $\cB$ is uniformly convex and uniformly smooth, as a quotient of $L^p(\mR^d)$ (cf.\ the proof of \cref{prop:ep_basic}\ref{it:ep_convex}). Its dual is isometric to the annihilator $(\ker Q)^\perp\subseteq L^{p'}(\mR^d)$: each $\mu\in\cB^*$ corresponds to the unique $m\in(\ker Q)^\perp$ with $\langle\mu,Qw\rangle=\int mw$ for all $w\in L^p$, and $\norm\mu_{\cB^*}=\norm m_{L^{p'}}$. For $\mu=\delta_x$, $\langle\delta_x,Qw\rangle=\int b_s(x-z)w(z)\,\mr dz$, so $m_x:=b_s(x-\cdot)$; this gives $\norm{\delta_x}_{\cB^*}=\norm{b_s}_{L^{p'}}$, and in particular $\cB$ is an RKBS.

Let $w_x:=\norm{m_x}_{L^{p'}}^{2-p'}|m_x|^{p'-2}m_x=\norm{b_s}_{L^{p'}}^{2-p'}b_s(x-\cdot)^{p'-1}\in L^p(\mR^d)$, which is the duality map of $L^{p'}$ applied to $m_x$, and let $u:=Qw_x$. Then $\langle\delta_x,u\rangle=\int m_xw_x=\norm{m_x}_{L^{p'}}^2=\norm{\delta_x}_{\cB^*}^2$ and $\norm u_{\cB}\le\norm{w_x}_{L^p}=\norm{m_x}_{L^{p'}}=\norm{\delta_x}_{\cB^*}$. Since also $\norm{\delta_x}_{\cB^*}^2=\langle\delta_x,u\rangle\le\norm{\delta_x}_{\cB^*}\norm u_{\cB}$, we get $\norm u_{\cB}=\norm{\delta_x}_{\cB^*}$, so $u$ is the element of $\cB$ that the duality map sends to $\delta_x$, i.e., $u=\Gamma^{-1}(\delta_x)=\kappa_x$. Writing out $Qw_x$ gives \cref{eq:bessel_kernel}. For $p=2$, the prefactor is $1$, and $b_s*b_s$ is a constant multiple of $b_{2s}$ by the convolution theorem, since $\hat b_s^2=\hat b_{2s}$.
\end{proof}

\Cref{prop:bessel_kernel} is the Banach-space counterpart of the Mat\'ern kernel: the kernel is an explicit convolution of the Bessel kernel with a power of itself, computable by a one-dimensional radial quadrature or by the fast Fourier transform. It also shows where the nonlinearity of the Banach setting lies. The kernel itself is symmetric and translation invariant, but the semi-inner product is not additive in its second argument, so $\Gamma^{-1}(\sum_ia_i\delta_{x_i})\neq\sum_ia_i\kappa_{x_i}$ for $p\neq2$. By the same argument as in the proof, for any $\mu=\sum_ia_i\delta_{x_i}$ and $m_a:=\sum_ia_i\,b_s(x_i-\cdot)\in L^{p'}(\mR^d)$,
\begin{equation}\label{eq:bessel_dualmap}
\norm\mu_{\cB^*}=\norm{m_a}_{L^{p'}(\mR^d)},\qquad
\Gamma^{-1}(\mu)=\norm{m_a}_{L^{p'}}^{2-p'}\Big(b_s*\big(|m_a|^{p'-2}m_a\big)\Big)\Big|_{\mX},
\end{equation}
which is used in \Cref{sec:rkbs}. In the rest of the paper, $W^{s,p}(\mX)$ may carry either the norm \cref{eq:Wsp_norm} or the equivalent norm \cref{eq:bessel_norm}; all results hold for both, with different constants $c_{\cB}$.

\subsection{Regression on a reproducing kernel Banach space}\label{sec:rkbs}
Given data \cref{eq:data}, we define the regressor
\begin{equation}\label{eq:rkbs_reg}
\hat h:=\operatorname*{arg\,min}_{u\in\cV}\ \frac1n\sum_{i=1}^n\big(u(x_i)-z_i\big)^2+\gamma\norm u_{\cB}^r,
\end{equation}
where $\gamma>0$, $r>1$, and $\cV\subseteq\cB$ is a closed subspace: $\cV=\cB$ for the exact regressor, or a finite-dimensional subspace for its computable approximation. Here and below, $\cB$ may be any reflexive, strictly convex RKBS with differentiable norm, of which $W^{s,p}(\mX)$ is the main example. The squared loss can be replaced by any convex, continuous loss (e.g., $|u(x_i)-z_i|^q$) without changing \cref{prop:rkbs_exist,thm:rep_rkbs}.

\begin{proposition}[Existence and uniqueness]\label{prop:rkbs_exist}
Problem \cref{eq:rkbs_reg} has a unique minimizer.
\end{proposition}
\begin{proof}
$\cV$ is a closed subspace of a reflexive space, hence reflexive. The objective is convex and continuous, hence weakly lower semicontinuous (each $u\mapsto u(x_i)$ is a continuous linear functional), and coercive because of the term $\gamma\norm u^r$. A minimizing sequence is therefore bounded, has a weakly convergent subsequence, and its weak limit is a minimizer. For uniqueness, $u\mapsto\norm u^r$ is strictly convex when $r>1$ and $\cB$ is strictly convex: if $u\neq v$ are not positively collinear, then $\norm{(u+v)/2}<(\norm u+\norm v)/2$; if $v=\lambda u$ with $\lambda\ge0$, $\lambda\neq1$, strict convexity of $t\mapsto t^r$ applies. The loss term is convex, so the objective is strictly convex.
\end{proof}

As in the Hilbert case, the exact regressor is determined by $n$ coefficients, but now through the duality map.

\begin{theorem}[Representer theorem \cite{zhang2009rkbs,micchelli2004}]\label{thm:rep_rkbs}
Let $\cV=\cB$. The minimizer of \cref{eq:rkbs_reg} satisfies
\[
\Gamma(\hat h)\in\operatorname{span}\{\delta_{x_1},\dots,\delta_{x_n}\},\qquad\text{i.e.,}\qquad \hat h=\Gamma^{-1}\Big(\sum_{i=1}^na_i\delta_{x_i}\Big)\ \text{ for some }a\in\mR^n.
\]
\end{theorem}
\begin{proof}
Let $\cN:=\bigcap_i\ker\delta_{x_i}$. Every $u\in\hat h+\cN$ has the same samples as $\hat h$, so $\hat h$ minimizes $\norm\cdot_{\cB}$ over $\hat h+\cN$, since otherwise the objective could be decreased. For every $v\in\cN$, the convex function $\tau\mapsto\frac12\norm{\hat h+\tau v}^2$ is therefore minimized at $\tau=0$, and since the norm is differentiable, its derivative $\langle\Gamma(\hat h),v\rangle$ vanishes there. Thus $\Gamma(\hat h)$ annihilates $\cN$, the intersection of the kernels of finitely many functionals, and is therefore a linear combination of them.
\end{proof}

When $p=2$, $\Gamma$ is the Riesz isomorphism, $\Gamma^{-1}(\delta_x)=\kappa_x$, and \cref{thm:rep_rkbs} reduces to \cref{thm:rep_rkhs}. When $p\neq2$, $\hat h$ is a \emph{nonlinear} combination of the point evaluations: $\hat h=\Gamma^{-1}(\sum_ia_i\delta_{x_i})\neq\sum_ia_i\kappa_{x_i}$ in general. The coefficients are still obtained from a finite-dimensional problem. For $r=2$ and $\cV=\cB$, the optimality condition of \cref{eq:rkbs_reg} reads $2\gamma\Gamma(\hat h)=-\frac2n S_n^*(S_n\hat h-z)$, i.e., $\Gamma(\hat h)=\mu_a:=\sum_ia_i\delta_{x_i}$ with $a=(z-S_n\hat h)/(n\gamma)$. Writing the Fenchel--Rockafellar dual of \cref{eq:rkbs_reg} in these variables (strong duality holds because the regularizer is continuous on $\cB$) gives the strictly concave program
\begin{equation}\label{eq:rkbs_dual}
a=\operatorname*{arg\,max}_{a\in\mR^n}\ \Big\{2a^\top z-n\gamma|a|^2-\norm{\mu_a}_{\cB^*}^2\Big\},
\qquad
\hat h=\Gamma_*(\mu_a).
\end{equation}
For $p=2$, $\norm{\mu_a}_{\cB^*}^2=a^\top Ga$, and \cref{eq:rkbs_dual} returns \cref{eq:krr_solution}. For $p\neq2$ and the norm \cref{eq:Wsp_norm}, the reduction is exact but not explicit, because evaluating $\norm{\mu_a}_{\cB^*}=\sup_{\norm u_{\cB}\le1}\sum_ia_iu(x_i)$ and $\Gamma_*(\mu_a)$ both require solving the nonlinear variational problem $\min_u\frac12\norm u_{\cB}^2-\sum_ia_iu(x_i)$, in line with the implicit nature of $\kappa_x$. For the Bessel potential norm \cref{eq:bessel_norm}, both are explicit by \cref{eq:bessel_dualmap}: with $m_a=\sum_ia_ib_s(x_i-\cdot)$, the coefficients solve
\begin{equation}\label{eq:bessel_dual}
a=\operatorname*{arg\,max}_{a\in\mR^n}\ \Big\{2a^\top z-n\gamma|a|^2-\norm{m_a}_{L^{p'}(\mR^d)}^2\Big\},
\qquad
\hat h=\norm{m_a}_{L^{p'}}^{2-p'}\Big(b_s*\big(|m_a|^{p'-2}m_a\big)\Big)\Big|_{\mX},
\end{equation}
which is a strictly concave program in $n$ variables with a continuously differentiable objective whose objective involves a single integral over $\mR^d$. For $p=2$, $\norm{m_a}_{L^2}^2=a^\top Ga$ with the Mat\'ern Gram matrix, and \cref{eq:bessel_dual} again returns \cref{eq:krr_solution}.

For the norm \cref{eq:Wsp_norm}, or when integrals over $\mR^d$ are too costly in high dimension, \cref{eq:rkbs_reg} can instead be solved on a finite-dimensional subspace $\cV_\nu\subseteq\cB$, e.g., spanned by tensor-product B-splines or compactly supported wavelets. For a basis that characterizes the Besov space $B^s_{p,p}(\mX)$, the norm is equivalent to a weighted $\ell^p$-norm of the coefficients \cite{cohen2003}, and \cref{eq:rkbs_reg} becomes an $\ell^p$-regularized least-squares problem. The following bound covers both $\cV=\cB$ and $\cV=\cV_\nu$; the latter enters only through the best approximation error of $h$ in $\cV$.

\begin{theorem}\label{thm:rkbs_bound}
Let $1<p<\infty$, let $s>d/p$ be an integer, let $\cB$ be a reflexive, strictly convex RKBS with $\cB\subseteq W^{s,p}(\mX)$ and $\norm\cdot_{W^{s,p}(\mX)}\le c_{\cB}\norm\cdot_{\cB}$ (e.g., $W^{s,p}(\mX)$ itself), let $h\in\cB$, and let $\hat h$ solve \cref{eq:rkbs_reg} with data \cref{eq:data}. For any $g\in\cV$, put $e_g:=\norm{h-g}_{L^\infty(\mX)}$ and $\varrho_g:=(\delta+e_g)^2+\gamma\norm g_{\cB}^r$. Then
\begin{equation}\label{eq:rkbs_apriori}
\norm{\hat h}_{\cB}\le\big(\varrho_g/\gamma\big)^{1/r},
\qquad
\max_i|\hat h(x_i)-h(x_i)|\le\delta+\sqrt{n\varrho_g}.
\end{equation}
Consequently, for $q\in[1,\infty]$ and integers $0\le m<s-d/p$, if $\eta_n\le\eta_0$, then
\begin{equation}\label{eq:rkbs_error}
\norm{h-\hat h}_{W^{m,q}(\mX)}\le c\Big[c_{\cB}\,\eta_n^{\,s-m-d(1/p-1/q)_+}\Big(\norm h_{\cB}+\big(\varrho_g/\gamma\big)^{1/r}\Big)+\eta_n^{-m}\big(\delta+\sqrt{n\varrho_g}\big)\Big],
\end{equation}
with $c,\eta_0$ from \cref{lem:sampling}. In particular, if $\cV=\cB$, $r=2$, and $n\gamma=\eta_n^{2(s-d/p)}$, then
\begin{equation}\label{eq:rkbs_rate}
\norm{h-\hat h}_{L^\infty(\mX)}\le c\Big[(2c_{\cB}+1)\,\eta_n^{\,s-d/p}\norm h_{\cB}+\big(1+(c_{\cB}+1)\sqrt n\big)\,\delta\Big].
\end{equation}
\end{theorem}
\begin{proof}
Since $g\in\cV$ is feasible and $|g(x_i)-z_i|\le|g(x_i)-h(x_i)|+|\varepsilon_i|\le e_g+\delta$, the optimal value of \cref{eq:rkbs_reg} is at most $\frac1n\sum_i(g(x_i)-z_i)^2+\gamma\norm g^r\le \varrho_g$. Each of the two nonnegative terms of the objective at $\hat h$ is therefore at most $\varrho_g$. The regularization term gives the first bound in \cref{eq:rkbs_apriori}. The loss term gives $(\hat h(x_i)-z_i)^2\le n\varrho_g$ for every $i$, and $|\hat h(x_i)-h(x_i)|\le|\hat h(x_i)-z_i|+\delta$ gives the second. Applying \cref{lem:sampling} to $u=h-\hat h\in W^{s,p}(\mX)$, with $|u|_{W^{s,p}}\le\norm u_{W^{s,p}}\le c_{\cB}(\norm h_{\cB}+\norm{\hat h}_{\cB})$, gives \cref{eq:rkbs_error}. For \cref{eq:rkbs_rate}, take $g=h$, so that $e_g=0$ and $\varrho_g=\delta^2+\gamma\norm h_{\cB}^2$. Then $\norm{\hat h}_{\cB}\le\norm h_{\cB}+\delta/\sqrt\gamma$ and $\delta+\sqrt{n\varrho_g}\le(1+\sqrt n)\delta+\sqrt{n\gamma}\norm h_{\cB}$. Substituting into \cref{eq:rkbs_error} with $m=0$, $q=\infty$, and using $\sqrt{n\gamma}=\eta_n^{s-d/p}$, hence $c_{\cB}\eta_n^{s-d/p}\delta/\sqrt\gamma=c_{\cB}\sqrt n\,\delta$, gives \cref{eq:rkbs_rate}.
\end{proof}

The choice $r=2$ in \cref{eq:rkbs_rate} makes the bound homogeneous in $h$, so that $\gamma$ need not depend on $\norm h_{\cB}$. For $\cV=\cV_\nu$, taking $g$ as a quasi-interpolant of $h$ shows that the discretization preserves the rate if the $L^\infty$ approximation error of $\cV_\nu$ is of order $\eta_n^{s-d/p}/\sqrt n$. The factor $\sqrt n$, which also multiplies $\delta$, comes from the crude conversion of the mean-square residual into a maximum and can be reduced by sampling inequalities with discrete $\ell^2$ data terms. We close the section with two remarks on Koopman learning.

\begin{remark}[Linearity of the learned map]\label{rem:nonlinear}
In \Cref{sec:rkhs}, the map $z\mapsto\hat h$ is linear by \cref{eq:krr_solution}. For Koopman learning, where $z_i=h(y_i)$, this means that $h\mapsto\hat h$ defines a finite-rank linear operator, the kernel EDMD estimator of $K$ \cite{williams2015kernel}. In the RKBS setting with $p\neq2$, the map $z\mapsto\hat h$ defined by \cref{eq:rkbs_reg} is nonlinear: in the exact case because $\Gamma^{-1}$ is nonlinear, and on $\cV_\nu$ with an $\ell^p$ penalty because the penalty is not quadratic. The bound of \cref{thm:rkbs_bound} holds for each $h$ separately and does not need linearity. A linear estimator, which is needed for the spectral analysis in \Cref{sec:spectrum}, is constructed in \Cref{sec:learn_rkbs}.
\end{remark}

\begin{remark}[Implication for Koopman learning]\label{rem:koopman_bound}
Let $\cB=W^{s,p}(\mX)$ with $s>d/p$, assume $K\cB\subseteq\cB$ (so that $K$ is bounded on $\cB$ by \cref{lem:closedgraph}), and for $h\in\cB$ let $\widehat{Kh}$ be the regressor \cref{eq:rkbs_reg} built from $z_i=h(y_i)=(Kh)(x_i)$. Applying \cref{eq:rkbs_rate} with $\delta=0$ to the unknown function $Kh$ gives
\[
\sup_{\norm h_{\cB}\le1}\norm{Kh-\widehat{Kh}}_{L^\infty(\mX)}\le c(2c_{\cB}+1)\,\norm K_{\cB\to\cB}\,\eta_n^{\,s-d/p},
\]
a uniform bound for the action of the learned operator on any new function in the unit ball of $\cB$. When $K\cB\subseteq\cB$ holds, and what can be said about the spectrum of $K$ on $\cB$, is the subject of \Cref{sec:spaces,sec:spectrum}.
\end{remark}

\section{Equilibrium-preserving reproducing kernel spaces}\label{sec:spaces}
On any space that contains the constant functions, the Koopman operator has the eigenvalue $1$, whatever the stability of the equilibrium, because $K_t\mathbf{1}=\mathbf{1}$. More generally, functions that do not vanish at the origin carry no information on the behavior of trajectories near it. To make the spectrum of $K_t$ reflect the stability of the equilibrium, we work on spaces whose elements vanish at the origin at a linear rate. Such spaces are obtained by multiplying a reproducing kernel space with the linear functions, and this section defines them (\Cref{sec:ep_def}), identifies their Sobolev versions (\Cref{sec:ep_sobolev}), and shows that the Koopman operator is bounded on them for every sampling time (\Cref{sec:bounded}) and generates a strongly continuous semigroup (\Cref{sec:c0}). Throughout this section, in addition to \cref{ass:sys}, we assume the following.

\begin{assumption}\label{ass:star}
The domain $\mX$ is star-shaped with respect to the origin: $\tau x\in\mX$ for all $x\in\mX$ and $\tau\in[0,1]$.
\end{assumption}

For instance, a sublevel set $\{x:x^\top Px<1\}$ of a quadratic Lyapunov function is convex and hence satisfies \cref{ass:star}. This assumption is used in \cref{prop:ep_sobolev} and \cref{rem:Cring} and for the generator domain in \cref{thm:c0}; the boundedness and strong continuity results themselves do not need it. For $x\in\mR^d$, we write $[x]_k$ for its $\kappa$-th component and $|x|_{q}$ for its $\ell^q$-norm.

\subsection{Definition and basic properties}\label{sec:ep_def}
Let $1<p<\infty$ and let $\cF$ be an RKBS on $\mX$ with uniformly bounded point evaluations, $c_\infty:=\sup_{x\in\mX}\norm{\delta_x}_{\cF^*}<\infty$; by \cref{prop:sobolev_rkhs,prop:sobolev_rkbs}, this holds for $H^s(\mX)$ with $s>d/2$ and for $W^{s,p}(\mX)$ with $s>d/p$. We write $\cF^d_p$ for the space of $g=(g_1,\dots,g_d)$ with $g_k\in\cF$, normed by $\norm g_{\cF^d_p}:=(\sum_{k=1}^d\norm{g_k}_{\cF}^p)^{1/p}$, and define the multiplication map
\[
\Pi:\cF^d_p\to\{\text{functions on }\mX\},\qquad (\Pi g)(x):=x^\top g(x)=\sum_{k=1}^d[x]_k\,g_k(x).
\]

\begin{definition}[Equilibrium-preserving space]\label{def:ep}
The \emph{equilibrium-preserving space} associated with $\cF$ is $\rg\cF:=\Pi(\cF^d_p)$, equipped with the quotient norm
\begin{equation}\label{eq:quotient_norm}
\norm u_{\rg\cF}:=\inf\big\{\norm g_{\cF^d_p}:\ g\in\cF^d_p,\ \Pi g=u\big\}.
\end{equation}
When $\cF=\cH$ is an RKHS, we take $p=2$ and call $\rg\cH$ an \emph{equilibrium-preserving RKHS}; when $\cF=\cB$ is an RKBS, we call $\rg\cB$ an \emph{equilibrium-preserving RKBS}.
\end{definition}

The infimum in \cref{eq:quotient_norm} is essential: the representation $u=\Pi g$ is not unique when $d\ge2$, because $\ker\Pi$ contains, e.g., $g=([x]_2\psi,-[x]_1\psi,0,\dots,0)$ for any $\psi\in\cF$ such that $[x]_2\psi, [x]_1\psi\in\cF$. The norm of $u$ is therefore not the norm of an arbitrary representation $g$. In \cite{tang2025l4dc}, the equilibrium-preserving RKHS was introduced through the linear--radial product kernel; \cref{prop:ep_basic}\ref{it:ep_rkhs} below shows that the quotient description \cref{eq:quotient_norm} defines the same space and makes its norm explicit. The quotient description is what the spectral analysis of \Cref{sec:spectrum} relies on.

\begin{proposition}\label{prop:ep_basic}
\begin{enumerate}[label=(\alph*)]
\item\label{it:ep_banach} $\ker\Pi$ is closed, and $\rg\cF$ is a Banach space isometrically isomorphic to $\cF^d_p/\ker\Pi$.
\item\label{it:ep_sect} For all $u\in\rg\cF$ and $x\in\mX$, $|u(x)|\le c_\infty\,|x|_{p'}\,\norm u_{\rg\cF}$, where $1/p+1/p'=1$. In particular, $\rg\cF$ is an RKBS, every $u\in\rg\cF$ vanishes at the origin, and $\sup_{x\neq0}|u(x)|/|x|\le c_\infty d^{(1/p'-1/2)_+}\norm u_{\rg\cF}$.
\item\label{it:ep_convex} If $\cF$ is uniformly convex and uniformly smooth, so is $\rg\cF$. In particular, $\rg\cF$ is reflexive and strictly convex with a differentiable norm, so that \Cref{sec:rkbs_geom,sec:rkbs} apply to $\cB=\rg\cF$.
\item\label{it:ep_rkhs} If $\cF=\cH$ is an RKHS with kernel $\kappa$, then $\rg\cH$ is the RKHS with kernel
\begin{equation}\label{eq:lin_kernel}
\rg \kappa(x,x'):=x^\top x'\,\kappa(x,x').
\end{equation}
\end{enumerate}
\end{proposition}
\begin{proof}
\ref{it:ep_sect} For $g\in\cF^d_p$ with $\Pi g=u$, Hölder's inequality gives $|u(x)|\le\sum_k|[x]_k||g_k(x)|\le|x|_{p'}(\sum_k|g_k(x)|^p)^{1/p}\le c_\infty|x|_{p'}\norm g_{\cF^d_p}$. Taking the infimum over $g$ gives the bound, and $|x|_{p'}\le d^{(1/p'-1/2)_+}|x|$.

\ref{it:ep_banach} The same estimate shows that $\Pi$ is continuous from $\cF^d_p$ into the bounded functions on $\mX$ with the supremum norm. Hence $\ker\Pi$ is closed, $\cF^d_p/\ker\Pi$ is a Banach space, and $\Pi$ induces a bijection of $\cF^d_p/\ker\Pi$ onto $\rg\cF$ that is isometric by the definition \cref{eq:quotient_norm}.

\ref{it:ep_convex} A finite $\ell^p$-sum of uniformly convex (respectively uniformly smooth) spaces with $1<p<\infty$ is uniformly convex (respectively uniformly smooth) \cite{day1941}. Uniform smoothness passes to closed subspaces and uniform convexity passes to quotients by closed subspaces; by the duality between the two properties, $(\cF^d_p/\ker\Pi)^*\cong(\ker\Pi)^\perp\subseteq(\cF^d_p)^*$ inherits both, and so does $\cF^d_p/\ker\Pi$ \cite{cioranescu1990}. Uniformly convex spaces are reflexive and strictly convex, and uniformly smooth spaces have Fr\'echet differentiable norms away from $0$.

\ref{it:ep_rkhs} For $g\in\cH^d_2$, the reproducing property gives $(\Pi g)(x)=\sum_k[x]_k\langle g_k,\kappa_x\rangle_{\cH}=\langle g,\varphi_x\rangle_{\cH^d_2}$ with $\varphi_x:=([x]_1\kappa_x,\dots,[x]_dk_x)\in\cH^d_2$. Then $\ker\Pi=\{\varphi_x:x\in\mX\}^\perp$, so the orthogonal projection $P$ onto $(\ker\Pi)^\perp=\overline{\operatorname{span}}\{\varphi_x\}$ satisfies $\Pi g=\Pi Pg$ and $\norm{\Pi g}_{\rg\cH}=\norm{Pg}_{\cH^d_2}$. Thus $\Pi$ is an isometry of $(\ker\Pi)^\perp$ onto $\rg\cH$, and $\rg\cH$ is a Hilbert space. Since $\varphi_{x'}\in(\ker\Pi)^\perp$, the function $\Pi\varphi_{x'}=\langle\varphi_{x'},\varphi_{(\cdot)}\rangle=\rg \kappa(\cdot,x')$ lies in $\rg\cH$, and for $u=\Pi g$ with $g\in(\ker\Pi)^\perp$, $\langle u,\rg \kappa(\cdot,x)\rangle_{\rg\cH}=\langle g,\varphi_x\rangle_{\cH^d_2}=u(x)$. Finally, $\langle\varphi_{x'},\varphi_x\rangle_{\cH^d_2}=\sum_k[x]_k[x']_kk(x,x')=x^\top x'\kappa(x,x')$.
\end{proof}

Part \ref{it:ep_rkhs} is Aronszajn's theorem on products of kernels \cite{aronszajn1950}: the RKHS of the product of the linear kernel $x^\top x'$, whose RKHS is the space of linear functions, and the kernel $\kappa$ is the restriction to the diagonal of the tensor product of the two RKHSs, which is exactly $\Pi(\cH^d_2)$ with the quotient norm. Part \ref{it:ep_sect} expresses the equilibrium-preserving property quantitatively: every element of $\rg\cF$ is bounded by a multiple of $|x|$, which is the property that relates the spectrum of the Koopman operator on $\rg\cF$ to the linearization at the origin in \Cref{sec:spectrum}.

\subsection{Sobolev equilibrium-preserving spaces}\label{sec:ep_sobolev}
The main examples come from Sobolev spaces. For $1<p<\infty$ and an integer $s>d/p$, let
\[
\rg W^{s,p}(\mX):=\Pi\big(W^{s,p}(\mX)^d_p\big),\qquad \rg H^s(\mX):=\rg W^{s,2}(\mX)\quad(s>d/2),
\]
with the quotient norm \cref{eq:quotient_norm}. By \cref{prop:sobolev_rkbs,prop:ep_basic}, $\rg W^{s,p}(\mX)$ is an equilibrium-preserving RKBS that is reflexive, uniformly convex, and uniformly smooth, and $\rg H^s(\mX)$ is an equilibrium-preserving RKHS. If the norm of $H^s(\mX)$ is replaced by the equivalent norm of a Sobolev kernel $\kappa$ (\cref{prop:sobolev_rkhs}\ref{it:Hs_kernel} with $\tau=s$), the same set $\rg H^s(\mX)$ is obtained with an equivalent norm, whose reproducing kernel is $\rg\kappa(x,x')=x^\top x'\,\kappa(x,x')$ by \cref{prop:ep_basic}\ref{it:ep_rkhs}. For a Wendland kernel, this is the linear--radial kernel of \cite{tang2025l4dc}.

\begin{proposition}\label{prop:ep_sobolev}
Let $1<p<\infty$ and let $s>d/p$ be an integer. Then
\[
\{u\in C^{s+1}(\overline\mX):u(0)=0\}\ \subseteq\ \rg W^{s,p}(\mX)\ \subseteq\ \{u\in W^{s,p}(\mX):u(0)=0\},
\]
and there is a constant $c_\Pi$ with $\norm u_{W^{s,p}(\mX)}\le c_\Pi\norm u_{\rg W^{s,p}(\mX)}$ for all $u\in\rg W^{s,p}(\mX)$.
\end{proposition}
\begin{proof}
The coordinate functions $[x]_k$ are smooth on $\overline\mX$. By the Leibniz rule, $\norm{[x]_kg_k}_{W^{s,p}}\le c_s\norm{g_k}_{W^{s,p}}$, where $c_s$ depends only on $s$ and $\sup_{\mX}|x|$. Hence $\norm{\Pi g}_{W^{s,p}}\le c_sd^{1/p'}\norm g_{W^{s,p}(\mX)^d_p}$, and taking the infimum over representations $g$ of $u$ gives the second inclusion with $c_\Pi=c_sd^{1/p'}$. Elements of $\rg W^{s,p}(\mX)$ vanish at $0$ by \cref{prop:ep_basic}\ref{it:ep_sect}. For the first inclusion, let $u\in C^{s+1}(\overline\mX)$ with $u(0)=0$. By \cref{ass:star}, $u(x)=\int_0^1\frac{\mr d}{\mr d\tau}u(\tau x)\,\mr d\tau=\sum_k[x]_kg_k(x)$ with $g_k(x):=\int_0^1\partial_ku(\tau x)\,\mr d\tau$, and $\partial^\alpha g_k(x)=\int_0^1\tau^{|\alpha|}(\partial^\alpha\partial_ku)(\tau x)\,\mr d\tau$ is continuous on $\overline\mX$ for $|\alpha|\le s$. Thus $g_k\in C^s(\overline\mX)\subseteq W^{s,p}(\mX)$ and $u=\Pi g\in\rg W^{s,p}(\mX)$.
\end{proof}

Both inclusions are strict in general. For $d=1$ and $\mX=(-1,1)$, $\ker\Pi=\{0\}$, and for non-integer $a>0$ the function $|x|^a=x\cdot\operatorname{sgn}(x)|x|^{a-1}$ lies in $\rg W^{s,p}(\mX)$ if and only if $a>s+1-1/p$, whereas it lies in $W^{s,p}(\mX)$ if and only if $a>s-1/p$. Thus $\rg W^{s,p}(\mX)$ requires, near the origin, one more order of vanishing than membership in $W^{s,p}(\mX)$ and vanishing at $0$. This extra order is the source of the factor $(s+1)$ instead of $s$ in the essential spectral radius estimates of \Cref{sec:spectrum}.

\subsection{Boundedness of the Koopman operator}\label{sec:bounded}
We now show that the Koopman operator $K_t$ maps the Sobolev spaces and their equilibrium-preserving versions into themselves for every $t\ge0$, and hence for every sampling time $\Delta t>0$, under smoothness assumptions on $f$. For the equilibrium-preserving spaces, the natural class of vector fields is itself equilibrium-preserving. For an integer $s\ge0$, let
\[
\rg C^s(\overline\mX):=\Pi\big(C^s(\overline\mX)^d\big),\qquad
\norm u_{\rg C^s(\overline\mX)}:=\inf\Big\{\max_k\norm{g_k}_{C^s(\overline\mX)}:\ \Pi g=u\Big\},
\]
where $\norm g_{C^s(\overline\mX)}:=\max_{|\alpha|\le s}\sup_{\mX}|\partial^\alpha g|$. As in \cref{prop:ep_basic}\ref{it:ep_banach}, $\rg C^s(\overline\mX)$ is a Banach space. A vector field satisfies $f|_{\overline\mX}\in\rg C^s(\overline\mX)^d$ if and only if
\begin{equation}\label{eq:f_factor}
f(x)=F(x)\,x\quad(x\in\overline\mX)\qquad\text{for some }F\in C^s(\overline\mX;\mR^{d\times d}),
\end{equation}
the $j$-th row of $F$ being a representation of the $j$-th component of $f$.

\begin{remark}\label{rem:Cring}
The class $\rg C^s(\overline\mX)$ lies between $C^{s+1}$ and $C^s$. On the one hand, $\rg C^s(\overline\mX)\subseteq\{u\in C^s(\overline\mX):u(0)=0\}$. On the other hand, $\{u\in C^{s+1}(\overline\mX):u(0)=0\}\subseteq\rg C^s(\overline\mX)$ under \cref{ass:star}, by the argument in the proof of \cref{prop:ep_sobolev}; for a vector field, $F(x)=\int_0^1\mD f(\tau x)\,\mr d\tau$. Moreover, membership in $\rg C^s(\overline\mX)$ is a condition at the origin only: if $u\in C^s(\overline\mX)$ vanishes near $0$, then $u=\Pi g$ with $g(x)=x\,u(x)/|x|^2\in C^s(\overline\mX)^d$, so with a cutoff $\chi\in C^\infty_c$ equal to $1$ near $0$, $u\in\rg C^s(\overline\mX)$ if and only if $\chi u\in\rg C^s(\overline\mX)$. Thus $f|_{\overline\mX}\in\rg C^s(\overline\mX)^d$ requires $C^s$ regularity on $\overline\mX$ and one more order only in the factorized sense \cref{eq:f_factor} at the equilibrium. For example, for $d=1$ and $0\neq a\in\mX$, $f(x)=-x\big(1+|x-a|^{s+1/2}\big)$ satisfies \cref{eq:f_factor} with $F\in C^s$, but $f\notin C^{s+1}$.
\end{remark}

The factorization \cref{eq:f_factor} of the vector field propagates to the flow.

\begin{lemma}\label{lem:flow_factor}
Let $s\ge1$, let $f\in C^s(\mbb O;\mR^d)$, and let \cref{eq:f_factor} hold. For $x\in\overline\mX$, let $\Phi_t(x)\in\mR^{d\times d}$ solve the linear matrix differential equation
\begin{equation}\label{eq:flow_factor_ode}
\partial_t\Phi_t(x)=F(\phi_t(x))\,\Phi_t(x),\qquad\Phi_0(x)=I.
\end{equation}
Then $\phi_t(x)=\Phi_t(x)\,x$ for all $t\ge0$ and $x\in\overline\mX$. Moreover, $\Phi_t\in C^s(\overline\mX;\mR^{d\times d})$, the derivatives $\partial^\alpha\Phi_t(x)$, $|\alpha|\le s$, are continuous in $(t,x)\in[0,\infty)\times\overline\mX$, and $\norm{\Phi_t(x)}\le\exp(t\max_{\overline\mX}\norm F)$.
\end{lemma}
\begin{proof}
Fix $x\in\overline\mX$. Since $\phi_t(x)\in\overline\mX$, \cref{eq:f_factor} gives $\partial_t\phi_t(x)=f(\phi_t(x))=F(\phi_t(x))\,\phi_t(x)$, so $y(t):=\phi_t(x)$ solves the linear equation $\dot y=F(\phi_t(x))y$ with $y(0)=x$. By \cref{eq:flow_factor_ode}, so does $\Phi_t(x)x$. The coefficient $t\mapsto F(\phi_t(x))$ is continuous, so solutions of this linear equation are unique, and $\phi_t(x)=\Phi_t(x)x$. Since $f\in C^s$, the flow $\phi_t$ is $C^s$ in $x$ with derivatives continuous in $(t,x)$ \cite{hartman2002}; hence the coefficient $F(\phi_t(x))$ of \cref{eq:flow_factor_ode} is $C^s$ in the parameter $x$ with derivatives continuous in $(t,x)$, and by differentiable dependence on parameters, so is the solution $\Phi_t(x)$ \cite{hartman2002}. The bound follows from Gr\"onwall's inequality.
\end{proof}

Under \cref{eq:f_factor}, for $u=\Pi g$, \cref{lem:flow_factor} gives $(K_tu)(x)=\phi_t(x)^\top g(\phi_t(x))=x^\top\Phi_t(x)^\top g(\phi_t(x))$, i.e.,
\begin{equation}\label{eq:lift}
K_t\Pi=\Pi L_t,\qquad L_tg:=\Phi_t^\top\,(g\circ\phi_t).
\end{equation}
For the linear system $f(x)=Jx$, $F\equiv J$, $\Phi_t\equiv\mr e^{Jt}$, and $L_t$ reduces to the lifted operator used in the linear analysis of \Cref{sec:spectrum}. In general, $\Phi_t$ depends on the choice of $F$ in \cref{eq:f_factor}, but $\Phi_t(x)x=\phi_t(x)$ does not.

\begin{theorem}\label{thm:bounded}
Let $1<p<\infty$, let $s\ge1$ be an integer, and let $\bar t>0$.
\begin{enumerate}[label=(\alph*)]
\item\label{it:bdd_W} If $f\in C^s(\mbb O;\mR^d)$, then $K_t$ is bounded on $W^{s,p}(\mX)$ for all $t\ge0$ and $\sup_{0\le t\le\bar t}\norm{K_t}_{W^{s,p}}<\infty$, where $\norm{\cdot}_{W^{s,p}}$ also denotes the induced operator norm.
\item\label{it:bdd_ring} If $f\in C^s(\mbb O;\mR^d)$, $f|_{\overline\mX}\in\rg C^s(\overline\mX)^d$, and $s>d/p$, then $L_t$ in \cref{eq:lift} is bounded on $W^{s,p}(\mX)^d_p$, $K_t$ is bounded on $\rg W^{s,p}(\mX)$ with $\norm{K_t}_{\rg W^{s,p}}\le\norm{L_t}_{W^{s,p}(\mX)^d_p}$ for every $t\ge0$, and $\sup_{0\le t\le\bar t}\norm{K_t}_{\rg W^{s,p}}<\infty$.
\end{enumerate}
\end{theorem}
\begin{proof}
\ref{it:bdd_W} If $f\in C^s$, then $\phi_t\in C^s(\overline\mX;\mR^d)$, and the derivatives $\partial^\beta\phi_t(x)$, $|\beta|\le s$, are continuous in $(t,x)$ \cite{hartman2002}. On the compact set $[0,\bar t]\times\overline\mX$, they are therefore bounded by some $c_{\bar t}$. Moreover, by Liouville's formula, $\det\mD\phi_t(x)\ge j_{\bar t}:=\exp(-\bar t\max_{\overline\mX}|\operatorname{div}f|)>0$. Let $g\in C^\infty(\overline\mX)$ and $1\le|\alpha|\le s$. By Fa\`a di Bruno's formula,
\[
\partial^\alpha(g\circ\phi_t)=\sum_{1\le|\beta|\le|\alpha|}\big((\partial^\beta g)\circ\phi_t\big)\,\varpi_{\alpha,\beta}(\phi_t),
\]
where $\varpi_{\alpha,\beta}(\phi_t)$ is a polynomial in the derivatives of $\phi_t$ of orders $1$ to $|\alpha|-|\beta|+1$, so $|\varpi_{\alpha,\beta}(\phi_t)|\le c(c_{\bar t})$ on $\overline\mX$. Since $\phi_t$ is injective with $\phi_t(\mX)\subseteq\mX$, the substitution $y=\phi_t(x)$ gives
\[
\norm{(\partial^\beta g)\circ\phi_t}_{L^p(\mX)}^p=\int_{\phi_t(\mX)}|\partial^\beta g(y)|^p\,\big|\det\mD\phi_t(\phi_t^{-1}(y))\big|^{-1}\mr dy\le j_{\bar t}^{-1}\norm{\partial^\beta g}_{L^p(\mX)}^p .
\]
Together, $\norm{K_tg}_{W^{s,p}}\le c(c_{\bar t},s,d)\,j_{\bar t}^{-1/p}\norm g_{W^{s,p}}$ for $t\in[0,\bar t]$. Since $C^\infty(\overline\mX)$ is dense in $W^{s,p}(\mX)$ on a Lipschitz domain \cite{adams2003}, for $g\in W^{s,p}(\mX)$ we may take $g_k\in C^\infty(\overline\mX)$ with $g_k\to g$ in $W^{s,p}$. Then $K_tg_k$ is Cauchy in $W^{s,p}$, and its limit coincides with $K_tg$ because $K_tg_k\to K_tg$ in $L^p$ by the case $s=0$ of the same estimate. Hence the bound extends to $W^{s,p}(\mX)$.

\ref{it:bdd_ring} By \cref{lem:flow_factor}, $\partial^\alpha\Phi_t$ is bounded on $[0,\bar t]\times\overline\mX$ for $|\alpha|\le s$. By the Leibniz rule, multiplication by the matrix function $\Phi_t^\top$ is bounded on $W^{s,p}(\mX)^d_p$, uniformly in $t\in[0,\bar t]$, and by part \ref{it:bdd_W}, so is $g\mapsto g\circ\phi_t$. Hence $L_t$ is bounded on $W^{s,p}(\mX)^d_p$, uniformly in $t\in[0,\bar t]$. For $u\in\rg W^{s,p}(\mX)$ and any $g$ with $\Pi g=u$, \cref{eq:lift} gives $K_tu=\Pi L_tg\in\rg W^{s,p}(\mX)$ and $\norm{K_tu}_{\rg W^{s,p}}\le\norm{L_tg}_{W^{s,p}(\mX)^d_p}\le\norm{L_t}\norm g_{W^{s,p}(\mX)^d_p}$. Taking the infimum over $g$ proves the claim. (The bound may further be optimized over the choice of $F$ in \cref{eq:f_factor}.)
\end{proof}

Since equivalent norms define the same bounded operators, \cref{thm:bounded} also holds for $H^s(\mX)$ and $\rg H^s(\mX)$ normed by a Sobolev kernel. For non-integer $s$, as for Wendland kernels in even dimensions or Mat\'ern kernels of general order, part \ref{it:bdd_W} with $f\in C^{\lceil s\rceil}$ extends by complex interpolation between $W^{\lfloor s\rfloor,p}$ and $W^{\lceil s\rceil,p}$, and part \ref{it:bdd_ring} with $f\in C^{\lceil s\rceil}$ and $f|_{\overline\mX}\in\rg C^{\lceil s\rceil}(\overline\mX)^d$ extends by interpolating the lifted operator $L_t$, since the bound on $K_t$ only uses the bound on $L_t$.

\Cref{thm:bounded} also shows how the Banach setting relaxes smoothness requirements. On the equilibrium-preserving RKHS $\rg H^s(\mX)$, the condition $s>d/2$ forces $s\ge\lfloor d/2\rfloor+1$, so boundedness requires $f|_{\overline\mX}\in\rg C^{\lfloor d/2\rfloor+1}(\overline\mX)^d$, which grows with the dimension. On $\rg W^{1,p}(\mX)$ with $p>d$, the condition $s>d/p$ holds with $s=1$, and in every dimension it suffices that $f\in C^1$ with a $C^1$ factor $F$ in \cref{eq:f_factor}, which by \cref{rem:Cring} is a condition only near the equilibrium (implied, e.g., by $f\in C^2$ near $0$).

The following two examples illustrate \cref{thm:bounded}. The first shows why the equilibrium-preserving spaces are needed, and the second shows that the smoothness at the equilibrium cannot be dispensed with, and that the Banach scale can succeed where the Hilbert space fails. In both, $d=1$ and $\mX=(-1,1)$. Every $u\in\rg W^{s,p}(\mX)$ has the unique representation $u=xg$ with $g=u/x$, so that $\norm u_{\rg W^{s,p}}=\norm g_{W^{s,p}}$, and $W^{s,p}(\mX)$ is normed by $(\sum_{k=0}^s\norm{g^{(k)}}_{L^p(\mX)}^p)^{1/p}$.

\begin{example}[Scalar linear system]\label{ex:scalar_linear}
Let $f(x)=-\mu x$ with $\mu>0$, so that $\phi_t(x)=\mr e^{-\mu t}x$. The substitution $y=\mr e^{-\mu t}x$ gives, for every $k\ge0$,
\begin{equation}\label{eq:scalar_seminorm}
\norm{(u\circ\phi_t)^{(k)}}_{L^p(\mX)}=\mr e^{-(k-1/p)\mu t}\,\norm{u^{(k)}}_{L^p(\mr e^{-\mu t}\mX)} .
\end{equation}
We compare three spaces.
\begin{itemize}
\item \emph{On $L^p(\mX)$}, \cref{eq:scalar_seminorm} with $k=0$ gives $\norm{K_t}=\mr e^{\mu t/p}$, with equality for any $u$ supported in $\mr e^{-\mu t}\mX$. Moreover, for every $a\in\mC$ with $\operatorname{Re}a>-1/p$, the function $|x|^a$ lies in $L^p(\mX)$ and satisfies $K_t|x|^a=\mr e^{-a\mu t}|x|^a$. Hence $\sigma(K_t)$ contains the punctured disk of radius $\mr e^{\mu t/p}$, and $r(K_t)=\mr e^{\mu t/p}>1$. Although the equilibrium is exponentially stable, the Koopman semigroup grows exponentially, and its spectrum does not reveal the stability.
\item \emph{On $W^{s,p}(\mX)$}, $K_t\mathbf 1=\mathbf 1$, so $1\in\sigma(K_t)$ and $\norm{K_t}\ge1$ for every $\mu$.
\item \emph{On $\rg W^{s,p}(\mX)$}, the lifted operator of \cref{eq:lift} is $L_tg=\mr e^{-\mu t}g(\mr e^{-\mu t}\,\cdot)$. By \cref{eq:scalar_seminorm} applied to $g$, $\norm{(L_tg)^{(k)}}_{L^p}\le\mr e^{-(k+1-1/p)\mu t}\norm{g^{(k)}}_{L^p}$, and therefore $\norm{K_t}_{\rg W^{s,p}}\le\mr e^{-(1-1/p)\mu t}<1$.
\end{itemize}
Thus $\{K_t\}$ is an exponentially decaying contraction semigroup on $\rg W^{s,p}(\mX)$. The monomials $x^k$, $k\ge1$, are eigenfunctions with eigenvalues $\mr e^{-k\mu t}$. The factor $\mr e^{-(s+1-1/p)\mu t}$ for the top derivative anticipates the essential spectral radius found in \Cref{sec:ess}.
\end{example}

\begin{example}[Smoothness at the equilibrium]\label{ex:sqrt}
Let $f(x)=-x\big(1-\tfrac12|x|^{1/2}\big)$. Then $f\in C^1(\mR)$ and $f(x)x<0$ for $0<|x|<1$, so $\mX$ is forward invariant, and $K_t$ is bounded on $W^{1,p}(\mX)$ for every $p$ by \cref{thm:bounded}\ref{it:bdd_W}. However, the factor $F(x)=f(x)/x=-1+\frac12|x|^{1/2}$ is not $C^1$ at the origin, so $f|_{\overline\mX}\notin\rg C^1(\overline\mX)$.

Let $\Phi_t(x):=\phi_t(x)/x=\exp\big(\int_0^tF(\phi_\tau(x))\,\mr d\tau\big)$. Differentiating gives
\[
\Phi_t'(x)=\Phi_t(x)\int_0^tF'(\phi_\tau(x))\,\phi_\tau'(x)\,\mr d\tau,\qquad F'(y)=\tfrac14\operatorname{sgn}(y)|y|^{-1/2}.
\]
For $0<x<1$, the bounds $\mr e^{-\tau}x\le\phi_\tau(x)\le x$, $\mr e^{-\tau}\le\phi_\tau'(x)\le1$, and $\Phi_t\ge\mr e^{-t}$ (all because $-1\le f'\le-\frac14$ on $\mX$) yield
\[
c_t^{-1}|x|^{-1/2}\le|\Phi_t'(x)|\le c_t|x|^{-1/2}\qquad(0<|x|<1,\ t>0),
\]
and the same holds for $-1<x<0$ by symmetry. Hence $\Phi_t\in W^{1,p}(\mX)$ if and only if $p<2$, and we obtain two cases.
\begin{itemize}
\item \emph{If $p\ge2$}, $u(x)=x$ belongs to $\rg W^{1,p}(\mX)$, but $K_tu=x\,\Phi_t$ does not, since $g=\Phi_t$ is its only representation. Thus $K_t$ does not map $\rg W^{1,p}(\mX)$, and in particular the RKHS $\rg H^1(\mX)$, into itself.
\item \emph{If $1<p<2$}, $L_tg=\Phi_t\,(g\circ\phi_t)$ satisfies $\norm{\Phi_t'\,(g\circ\phi_t)}_{L^p}\le\norm{\Phi_t'}_{L^p}\norm g_{L^\infty}$. Since $W^{1,p}(\mX)\hookrightarrow C(\overline\mX)$, $K_t$ is bounded on $\rg W^{1,p}(\mX)$, although \cref{thm:bounded}\ref{it:bdd_ring} does not apply.
\end{itemize}
The singularity of $F'$ at the equilibrium is thus visible in $\rg W^{1,p}$ exactly when $p\ge2$. A Banach space with $p<2$ accommodates this system, whereas no equilibrium-preserving Sobolev RKHS of order $s\ge1$ does. The same mechanism underlies the failure of kernel EDMD in Example~2 of \Cref{sec:spec_numerics}.
\end{example}

\subsection{Strong continuity of the Koopman semigroup}\label{sec:c0}
Boundedness for each fixed $t$ is enough for learning at a fixed sampling time. Relating the spectra of $K_{\Delta t}$ for different $\Delta t$ to each other and to the generator requires, in addition, that $\{K_t\}_{t\ge0}$ be a strongly continuous ($C_0$) semigroup, i.e., that $t\mapsto K_tu$ be continuous for every $u$.

\begin{theorem}\label{thm:c0}
Let $1<p<\infty$ and let $s\ge1$ be an integer.
\begin{enumerate}[label=(\alph*)]
\item\label{it:c0_W} If $f\in C^s(\mbb O;\mR^d)$, then $\{K_t\}_{t\ge0}$ is a $C_0$-semigroup on $W^{s,p}(\mX)$. Its generator $A$ satisfies $C^{s+1}(\overline\mX)\subseteq\mathcal D(A)$ and $Au=f\cdot\nabla u$ for $u\in C^{s+1}(\overline\mX)$.
\item\label{it:c0_ring} If $f\in C^s(\mbb O;\mR^d)$, $f|_{\overline\mX}\in\rg C^s(\overline\mX)^d$, and $s>d/p$, then $\{K_t\}_{t\ge0}$ is a $C_0$-semigroup on $\rg W^{s,p}(\mX)$. Its generator $\rg A$ satisfies $\{u\in C^{s+1}(\overline\mX):u(0)=0\}\subseteq\mathcal D(\rg A)$ and $\rg Au=f\cdot\nabla u$ there.
\end{enumerate}
In both cases, there are $c_0\ge1$ and $\omega\in\mR$ with $\norm{K_t}\le c_0\mr e^{\omega t}$ for all $t\ge0$.
\end{theorem}
\begin{proof}
\ref{it:c0_W} For a semigroup that is uniformly bounded on $[0,1]$, strong continuity on $[0,\infty)$ follows from $\lim_{t\to0^+}K_tu=u$ for all $u$ \cite{engel2000}, and by uniform boundedness it suffices to verify this limit on a dense set. Let $u\in C^\infty(\overline\mX)$. As $t\to0^+$, $\partial^\beta\phi_t\to\partial^\beta\mathrm{id}$ uniformly on $\overline\mX$ for $|\beta|\le s$, by uniform continuity of $(t,x)\mapsto\partial^\beta\phi_t(x)$ on $[0,1]\times\overline\mX$, and $(\partial^\beta u)\circ\phi_t\to\partial^\beta u$ uniformly, by uniform continuity of $\partial^\beta u$. By Fa\`a di Bruno's formula, $\partial^\alpha(K_tu)\to\partial^\alpha u$ uniformly on $\overline\mX$ for $|\alpha|\le s$, hence $K_tu\to u$ in $W^{s,p}(\mX)$. Combined with \cref{thm:bounded}\ref{it:bdd_W} and density of $C^\infty(\overline\mX)$, this proves strong continuity. For $u\in C^{s+1}(\overline\mX)$, $f\cdot\nabla u\in C^s(\overline\mX)\subseteq W^{s,p}(\mX)$, and
\[
\frac{K_tu-u}{t}=\frac1t\int_0^t\frac{\mr d}{\mr d\tau}u(\phi_\tau(\cdot))\,\mr d\tau=\frac1t\int_0^tK_\tau(f\cdot\nabla u)\,\mr d\tau\ \longrightarrow\ f\cdot\nabla u
\]
in $W^{s,p}(\mX)$ as $t\to0^+$, by strong continuity; the integral is a Bochner integral of a continuous $W^{s,p}$-valued function and agrees pointwise with the classical one.

\ref{it:c0_ring} Uniform boundedness on $[0,1]$ is \cref{thm:bounded}\ref{it:bdd_ring}. The set $\Pi(C^\infty(\overline\mX)^d)$ is dense in $\rg W^{s,p}(\mX)$, since $\norm{\Pi(g-g')}_{\rg W^{s,p}}\le\norm{g-g'}_{W^{s,p}(\mX)^d_p}$. For $g\in C^\infty(\overline\mX)^d$, $\Phi_t\to I$ in $C^s(\overline\mX;\mR^{d\times d})$ as $t\to0^+$ because the derivatives of $\Phi_t$ up to order $s$ are uniformly continuous in $(t,x)\in[0,1]\times\overline\mX$ by \cref{lem:flow_factor}, and $g\circ\phi_t\to g$ in $C^s$ as in part \ref{it:c0_W}. Hence $L_tg\to g$ in $W^{s,p}(\mX)^d_p$, and $\norm{K_t\Pi g-\Pi g}_{\rg W^{s,p}}=\norm{\Pi(L_tg-g)}_{\rg W^{s,p}}\le\norm{L_tg-g}_{W^{s,p}(\mX)^d_p}\to0$. For the generator, let $u\in C^{s+1}(\overline\mX)$ with $u(0)=0$. Then $u\in\rg W^{s,p}(\mX)$ by \cref{prop:ep_sobolev}. With $F$ from \cref{eq:f_factor}, we get $f\cdot\nabla u=\Pi(F^\top\nabla u)\in\rg W^{s,p}(\mX)$, and the argument of part \ref{it:c0_W} applies in $\rg W^{s,p}(\mX)$.

The exponential bound holds for every $C_0$-semigroup \cite{engel2000}.
\end{proof}

By the same interpolation argument as after \cref{thm:bounded}, \cref{thm:c0} extends to non-integer $s$: strong continuity holds on a dense subspace by the interpolation inequality and extends by uniform boundedness. In particular, the Koopman semigroup is strongly continuous on the equilibrium-preserving RKHS of the kernel \cref{eq:lin_kernel} when $\kappa$ is a Sobolev kernel and $f$ is sufficiently smooth. The generator will be used in \Cref{sec:spectrum} to relate the spectra of $K_{\Delta t}$ for different sampling times.

\section{Learning the Koopman operator}\label{sec:learning}
We now formulate the problem of learning the Koopman operator from data on the equilibrium-preserving spaces of \Cref{sec:spaces}. Let $\rg\cF$ be either the equilibrium-preserving RKHS $\rg\cH:=\rg H^s(\mX)$, $s>d/2$, normed through a Sobolev kernel $\kappa$ of order $\tau=s$, so that its reproducing kernel is $\rg\kappa(x,x')=x^\top x'\kappa(x,x')$ by \cref{prop:ep_basic}\ref{it:ep_rkhs}, or the equilibrium-preserving RKBS $\rg\cB:=\rg W^{s,p}(\mX)$, $1<p<\infty$, $s>d/p$. Throughout this section, $s$ is an integer, $f\in C^s(\mbb O;\mR^d)$, and $f|_{\overline\mX}\in\rg C^s(\overline\mX)^d$, so that, by \cref{thm:bounded,thm:c0}, $\{K_t\}_{t\ge0}$ is a $C_0$-semigroup of bounded operators on $\rg\cF$ with $\norm{K_t}\le c_0\mr e^{\omega t}$. We write
\[
\rg c_\infty:=\sup_{x\in\mX}\norm{\delta_x}_{\rg\cF^*}\le c_\infty\sup_{x\in\mX}|x|_{p'}
\]
(by \cref{prop:ep_basic}\ref{it:ep_sect}), so that $\norm u_{L^\infty(\mX)}\le\rg c_\infty\norm u_{\rg\cF}$, and $c_{\rg\cF}$ for a constant with $\norm u_{W^{s,p}(\mX)}\le c_{\rg\cF}\norm u_{\rg\cF}$, which exists by \cref{prop:ep_sobolev}.

In discrete time, the data are snapshot pairs $(x_i,\tilde y_i)$, $i=1,\dots,n$, where $x_i\in\mX$ are distinct and nonzero (a sample at the origin carries no information, since every element of $\rg\cF$ vanishes there), and $\tilde y_i$ is a measurement of $y_i:=\phi_{\Delta t}(x_i)$ for a fixed sampling time $\Delta t>0$. We write $K:=K_{\Delta t}$, $\mX_n:=\{x_1,\dots,x_n\}$ with fill distance $\eta_n$, $S_n^X$ and $S_n^{\tilde Y}$ for the sampling operators at the points $x_i$ and $\tilde y_i$, and
\[
\varepsilon_y:=\max_{1\le i\le n}\norm{\delta_{\tilde y_i}-\delta_{y_i}}_{\rg\cF^*}
\]
for the measurement error of the endpoints, measured in the dual norm. In the RKHS case, $\varepsilon_y=\max_i\big(\rg\kappa(\tilde y_i,\tilde y_i)-2\rg\kappa(\tilde y_i,y_i)+\rg\kappa(y_i,y_i)\big)^{1/2}$ is the kernel distance between $\tilde y_i$ and $y_i$. The quality of a learned finite-rank operator $\hat K$ is measured by its \emph{prediction error} $\norm{Kh-\hat Kh}_{L^\infty(\mX)}$ on observables $h\in\rg\cF$. We do not seek convergence in the operator norm of $\rg\cF$, which fails in general since $K$ is not compact. The spectrum of $K$ and of its estimators is the subject of \Cref{sec:spectrum}.

All prediction bounds below rest on the bound \cref{eq:rkbs_rate} of \cref{thm:rkbs_bound}, which applies to any reflexive, strictly convex RKBS $\cB\subseteq W^{s,p}(\mX)$ with $\norm\cdot_{W^{s,p}(\mX)}\le c_{\cB}\norm\cdot_{\cB}$, and to an RKHS with $p=2$.

\subsection{Discrete-time learning on an equilibrium-preserving RKHS}\label{sec:learn_rkhs}
The formulation is based on the action of the adjoint $K^*$ on the kernel sections. For every $h\in\rg\cH$ and $x\in\mX$, $\langle h,K^*\rg\kappa_x\rangle=(Kh)(x)=h(\phi_{\Delta t}(x))=\langle h,\rg\kappa_{\phi_{\Delta t}(x)}\rangle$, so
\begin{equation}\label{eq:adjoint_features}
K^*\rg\kappa_{x_i}=\rg\kappa_{y_i},\qquad i=1,\dots,n.
\end{equation}
The snapshot data thus prescribe the action of $K^*$ on the $n$ elements $\rg\kappa_{x_i}$, up to the measurement error in $\tilde y_i$. Let $\mathcal L_2(\rg\cH)$ be the Hilbert space of Hilbert--Schmidt operators on $\rg\cH$, with $\norm A_{\mathcal L_2}^2=\sum_j\norm{A\vartheta_j}_{\rg\cH}^2$ for any orthonormal basis $\{\vartheta_j\}$ of $\rg\cH$. Following the operator regression approach of \cite{kostic2022}, we fit \cref{eq:adjoint_features} in the least-squares sense with a squared Hilbert--Schmidt regularization:
\begin{equation}\label{eq:koop_hs}
\hat K:=\operatorname*{arg\,min}_{A\in\mathcal L_2(\rg\cH)}\ \frac1n\sum_{i=1}^n\norm{A^*\rg\kappa_{x_i}-\rg\kappa_{\tilde y_i}}_{\rg\cH}^2+\gamma\norm A_{\mathcal L_2}^2 .
\end{equation}
The Koopman operator itself is not Hilbert--Schmidt in general, since it is not even compact; the regularization makes \cref{eq:koop_hs} well posed, and the price is paid in the prediction error analyzed below. We write $\rg G:=[\rg\kappa(x_i,x_j)]_{i,j=1}^n$, $R_\gamma:\mR^n\to\rg\cH$, $R_\gamma z:=\sum_j[(\rg G+n\gamma I)^{-1}z]_j\rg\kappa_{x_j}$, for the kernel ridge regression map of \cref{eq:krr_solution}, and $u\otimes v$ for the rank-one operator $h\mapsto\langle h,v\rangle u$.

\begin{proposition}\label{prop:koop_hs}
Problem \cref{eq:koop_hs} has the unique solution
\begin{equation}\label{eq:kedmd}
\hat K=\sum_{i,j=1}^n\big[(\rg G+n\gamma I)^{-1}\big]_{ji}\,\rg\kappa_{x_j}\otimes\rg\kappa_{\tilde y_i},
\qquad\text{i.e.,}\qquad
\hat Kh=\sum_{j=1}^n\big[(\rg G+n\gamma I)^{-1}S_n^{\tilde Y}h\big]_j\,\rg\kappa_{x_j}.
\end{equation}
In particular, for every observable $h$, $\hat Kh$ is the kernel ridge regressor \cref{eq:krr} on $\rg\cH$ with data $z_i=h(\tilde y_i)$.
\end{proposition}
\begin{proof}
Since $\rg\kappa$ is continuous on the separable set $\mX$, $\rg\cH$ is separable; let $\{\vartheta_j\}_{j\ge1}$ be an orthonormal basis. By Parseval's identity and the reproducing property,
\[
\norm{A^*\rg\kappa_{x_i}-\rg\kappa_{\tilde y_i}}^2=\sum_j\big|\langle\vartheta_j,A^*\rg\kappa_{x_i}-\rg\kappa_{\tilde y_i}\rangle\big|^2=\sum_j\big|(A\vartheta_j)(x_i)-\vartheta_j(\tilde y_i)\big|^2 .
\]
Hence the objective of \cref{eq:koop_hs} equals $\sum_j\mathrm{J}_j(A\vartheta_j)$ with $\mathrm{J}_j(u):=\frac1n|S_n^Xu-S_n^{\tilde Y}\vartheta_j|^2+\gamma\norm u^2$. Each $\mathrm{J}_j$ is the objective of \cref{eq:krr} with data $S_n^{\tilde Y}\vartheta_j$, whose unique minimizer is $R_\gamma S_n^{\tilde Y}\vartheta_j$ by \cref{eq:krr_solution}; here $\rg G\succ0$ by \cref{rem:gram_pd} below. The operator $\hat K:=R_\gamma S_n^{\tilde Y}$ has finite rank, hence lies in $\mathcal L_2(\rg\cH)$, and it minimizes every term simultaneously; its objective is finite because $\sum_j\mathrm{J}_j(\hat K\vartheta_j)\le\sum_j\mathrm{J}_j(0)=\frac1n\sum_i\norm{\rg\kappa_{\tilde y_i}}^2$. Any other minimizer must agree with $\hat K$ on every $\vartheta_j$, hence everywhere. Writing out $R_\gamma S_n^{\tilde Y}h$ gives \cref{eq:kedmd}.
\end{proof}

\begin{remark}\label{rem:gram_pd}
If $\kappa$ is strictly positive definite (e.g., a Sobolev kernel, for which $\hat\kappa_0>0$) and the $x_i$ are distinct and nonzero, then $\rg G\succ0$. Indeed, $\rg G=(XX^\top)\circ G$ with $G=[\kappa(x_i,x_j)]\succ0$ and $XX^\top=[x_i^\top x_j]\succeq0$, and the Schur product theorem gives $(G-\lambda_{\min}(G)I)\circ(XX^\top)\succeq0$, i.e., $\rg G\succeq\lambda_{\min}(G)\operatorname{diag}(|x_1|^2,\dots,|x_n|^2)\succ0$ \cite{horn1991}.
\end{remark}

\Cref{prop:koop_hs} shows that the Hilbert--Schmidt regularization decouples the operator regression into independent kernel ridge regressions, one for each basis element, and that the resulting operator is the kernel EDMD estimator \cite{williams2015kernel} with the kernel $\rg\kappa$, as in \cite{tang2025l4dc}. Because the kernel ridge regressor is linear in the data, the action of $\hat K$ on \emph{any} observable $h$ is the regressor of $Kh$ from the values $h(\tilde y_i)$, and \cref{eq:rkbs_rate} yields a prediction guarantee that is uniform over the unit ball of $\rg\cH$.

\begin{theorem}[Prediction on $\rg\cH$]\label{thm:pred_rkhs}
Let $s>d/2$ be an integer, let $\kappa$ be a Sobolev kernel of order $\tau=s$, let $f\in C^s(\mbb O;\mR^d)$ with $f|_{\overline\mX}\in\rg C^s(\overline\mX)^d$, and let $\hat K$ be given by \cref{eq:kedmd} with $n\gamma=\eta_n^{2s-d}$. If $\eta_n\le\eta_0$, then for every $h\in\rg\cH$,
\[
\norm{Kh-\hat Kh}_{L^\infty(\mX)}\le c\Big[(2c_{\rg\cH}+1)\norm K_{\rg\cH}\,\eta_n^{\,s-d/2}+\big(1+(c_{\rg\cH}+1)\sqrt n\big)\,\varepsilon_y\Big]\norm h_{\rg\cH}.
\]
\end{theorem}
\begin{proof}
By \cref{thm:bounded}\ref{it:bdd_ring} and the equivalence of norms, $Kh\in\rg\cH$ with $\norm{Kh}\le\norm K\norm h$. By \cref{prop:koop_hs}, $\hat Kh$ is the kernel ridge regressor of the unknown function $u=Kh$ from the data $z_i=h(\tilde y_i)$, and $|z_i-u(x_i)|=|h(\tilde y_i)-h(y_i)|=|\langle\delta_{\tilde y_i}-\delta_{y_i},h\rangle|\le\varepsilon_y\norm h$. \Cref{eq:rkbs_rate} with $\cB=\rg\cH$, $p=2$, and $\delta=\varepsilon_y\norm h$ gives the claim.
\end{proof}

In the noise-free case $\varepsilon_y=0$, \cref{thm:pred_rkhs} gives $\norm{K-\hat K}_{\rg\cH\to L^\infty(\mX)}\lesssim\norm K\,\eta_n^{s-d/2}$, which by \cref{rem:random} is of order $(\log n/n)^{(s-d/2)/d}$ with high probability for random samples. The factor $\sqrt n$ multiplying the endpoint error comes from \cref{eq:rkbs_apriori}; see the discussion after \cref{thm:rkbs_bound}.

\begin{remark}[Sobolev versus Gaussian kernels]\label{rem:gauss}
\Cref{thm:pred_rkhs} requires a Sobolev kernel whose order does not exceed the smoothness available in the system, so that $K$ is bounded on $\rg\cH$ by \cref{thm:bounded}. The squared-exponential (Gaussian) kernel $\kappa(x,x')=\exp(-|x-x'|^2/(2\ell^2))$, popular in kernel EDMD, does not fit into this framework. Its RKHS consists of real-analytic functions and is not a Sobolev space, and on this RKHS only affine maps induce bounded composition operators \cite{ikeda2022}. Hence, for nonlinear dynamics, $Kh$ need not belong to the RKHS even if $h$ does, and no rate in the fill distance follows. Moreover, its Gram matrices are exponentially ill-conditioned, so that the regularization, or the round-off error, sets a floor for the attainable accuracy. \Cref{sec:learn_numerics} shows that the prediction error of Gaussian kernel EDMD stagnates as the data are refined, whereas the Sobolev kernel of matching order converges at the rate of \cref{thm:pred_rkhs}.
\end{remark}

\subsection{Discrete-time learning on an equilibrium-preserving RKBS}\label{sec:learn_rkbs}
Let $\rg\cB:=\rg W^{s,p}(\mX)$ with $1<p<\infty$ and $s>d/p$, and let $R_{\rg\cB}:\mR^n\to\rg\cB$ denote the solution map of the regression \cref{eq:rkbs_reg} on $\rg\cB$ with $\cV=\rg\cB$ and $r=2$. Two features of the Hilbert case must be separated in the Banach setting. The first is the representer theorem for the prediction of a \emph{single} observable, which carries over without change: for every $h$, the regressor $R_{\rg\cB}(S_n^{\tilde Y}h)$ of $Kh$ satisfies $\Gamma(R_{\rg\cB}(S_n^{\tilde Y}h))\in\operatorname{span}\{\delta_{x_i}\}$ by \cref{thm:rep_rkbs}. The second is the linearity of $h\mapsto R_{\rg\cB}(S_n^{\tilde Y}h)$, which fails for $p\neq2$: $R_{\rg\cB}$ is positively homogeneous, since replacing $(u,z)$ by $(tu,tz)$ scales the objective by $t^2$, but it is not additive, because the set $\Gamma^{-1}(\operatorname{span}\{\delta_{x_i}\})$ that contains its range is a cone and, in general, not a linear subspace. Consequently, a \emph{linear} operator cannot reproduce the observable-wise regressor on all observables, and a regularizer of the form $\sum_j\norm{A\vartheta_j}^2$ does not decouple into observable-wise problems as in \cref{prop:koop_hs}. We first record the observable-wise predictor and then construct a linear estimator from the dual relation $K'\delta_x=\delta_{\phi_{\Delta t}(x)}$. For the observable-wise predictor, the quotient norm of $\rg\cB$ is eliminated by optimizing over representations.

\begin{proposition}\label{prop:lifted}
Let $\cG:=W^{s,p}(\mX)^d_p$, and for $z\in\mR^n$ consider
\begin{equation}\label{eq:koop_rkbs}
\hat g:=\operatorname*{arg\,min}_{g\in\cG}\ \frac1n\sum_{i=1}^n\big(x_i^\top g(x_i)-z_i\big)^2+\gamma\norm g_{\cG}^2 .
\end{equation}
Then $\Pi\hat g=R_{\rg\cB}(z)$, and $\norm{\hat g}_{\cG}=\norm{R_{\rg\cB}(z)}_{\rg\cB}$.
\end{proposition}
\begin{proof}
Write $\ell(u):=\frac1n\sum_i(u(x_i)-z_i)^2$, so that the loss in \cref{eq:koop_rkbs} is $\ell(\Pi g)$. For each $u\in\rg\cB$, the infimum in \cref{eq:quotient_norm} is attained, because $\cG$ is reflexive and strictly convex and $\Pi^{-1}(u)$ is a closed affine subspace. Hence $\min_g\{\ell(\Pi g)+\gamma\norm g^2\}=\min_u\{\ell(u)+\gamma\min_{\Pi g=u}\norm g^2\}=\min_u\{\ell(u)+\gamma\norm u_{\rg\cB}^2\}$, and the minimizers correspond under $u=\Pi g$ with $\norm g=\norm u_{\rg\cB}$.
\end{proof}

With the Bessel potential norm \cref{eq:bessel_norm}, the argument of \cref{prop:bessel_kernel} makes \cref{eq:koop_rkbs} explicit: with $m_{a,k}:=\sum_ia_i[x_i]_kb_s(x_i-\cdot)$ and $\norm{m_a}:=(\sum_k\norm{m_{a,k}}_{L^{p'}}^{p'})^{1/p'}$,
\begin{equation}\label{eq:koop_bessel}
R_{\rg\cB}(z)=\norm{m_a}^{2-p'}\sum_{k=1}^d[x]_k\Big(b_s*\big(|m_{a,k}|^{p'-2}m_{a,k}\big)\Big)\Big|_{\mX},
\qquad
a=\operatorname*{arg\,max}_{a\in\mR^n}\Big\{2a^\top z-n\gamma|a|^2-\norm{m_a}^2\Big\}.
\end{equation}
By \cref{eq:rkbs_rate}, applied as in the proof of \cref{thm:pred_rkhs}, this nonlinear predictor satisfies the bound of \cref{thm:pred_rkhs} with $\rg\cH$ and $\eta_n^{s-d/2}$ replaced by $\rg\cB$ and $\eta_n^{s-d/p}$.

We now turn to a linear estimator. It is obtained from the dual relation $K'\delta_x=\delta_{\phi_{\Delta t}(x)}$, the Banach-space form of \cref{eq:adjoint_features}: for every $x\in\mX$ and $h\in\rg\cB$,
\[
(Kh)(x)=\langle\delta_x,Kh\rangle=\langle K'\delta_x,h\rangle .
\]
If $\delta_x$ is approximated in $\rg\cB^*$ by a combination $\sum_iw_i(x)\delta_{x_i}$ of the evaluations at the sample points, then $K'\delta_x\approx\sum_iw_i(x)\,K'\delta_{x_i}=\sum_iw_i(x)\,\delta_{y_i}$, so that $(Kh)(x)\approx\sum_iw_i(x)\,h(y_i)$. The error of this approximation is controlled by the dual norm of $\delta_x-\sum_iw_i(x)\delta_{x_i}$, which suggests choosing the weights by \emph{optimal recovery}. Fix a constant $c_w\ge2$ and define, for each $x\in\overline\mX$,
\begin{equation}\label{eq:opt_weights}
\begin{aligned}
w(x)&:=\operatorname*{arg\,min}_{w\in\mR^n,\ |w|_1\le c_w}\ \Big\|\delta_x-\sum_{i=1}^nw_i\,\delta_{x_i}\Big\|_{\rg\cB^*},\\
\hat K_*&:=\sum_{i=1}^nw_i(\cdot)\otimes\delta_{\tilde y_i},\quad\text{i.e.,}\quad(\hat K_*h)(x)=\sum_{i=1}^nw_i(x)\,h(\tilde y_i).
\end{aligned}
\end{equation}
The minimizer exists and is unique, since $\rg\cB^*$ is strictly convex (\cref{prop:ep_basic}\ref{it:ep_convex}) and the point evaluations at distinct points are linearly independent, so that \cref{eq:opt_weights} is a best approximation problem from a compact convex set in a strictly convex space; by uniqueness, $x\mapsto w(x)$ is continuous, because $x\mapsto\delta_x$ is norm-continuous into $\rg\cB^*$ by the equicontinuity of the unit ball of $W^{s,p}(\mX)$. Hence $\hat K_*$ is a finite-rank linear operator from $\rg\cB$ into $C(\overline\mX)$, of the outer-product form \cref{eq:kedmd} with right factors $\delta_{\tilde y_i}$ and left factors $w_i(\cdot)$. With the Bessel potential norm, the dual norm is explicit by \cref{prop:bessel_kernel} and its lifted version,
\begin{equation}\label{eq:opt_weights_bessel}
\Big\|\delta_x-\sum_iw_i\delta_{x_i}\Big\|_{\rg\cB^*}=\Big\|m_x-\sum_iw_i\,m_{x_i}\Big\|_{L^{p'}(\mR^d)^d_{p'}},\qquad m_x:=\big([x]_kb_s(x-\cdot)\big)_{k=1}^d,
\end{equation}
so that each $w(x)$ is the solution of an $\ell^1$-constrained best approximation problem in $L^{p'}$ with $n$ variables.

\begin{remark}[Relation to kernel EDMD]\label{rem:opt_rkhs}
If $\rg\cB$ is replaced by $\rg\cH$, the unconstrained minimizer of $\norm{\rg\kappa_x-\sum_iw_i\rg\kappa_{x_i}}_{\rg\cH}^2$ solves $\rg Gw=(\rg\kappa(x_i,x))_i$, and $\sum_iw_i(x)h(\tilde y_i)$ is the kernel interpolant of the data $h(\tilde y_i)$; adding the penalty $n\gamma|w|^2$ gives $(\rg G+n\gamma I)w=(\rg\kappa(x_i,x))_i$ and exactly the estimator \cref{eq:kedmd}. Thus \cref{eq:opt_weights} generalizes kernel EDMD by replacing the Hilbert norm of the residual functional with the dual norm of the RKBS, and the ridge penalty with an $\ell^1$ constraint. The constraint bounds the Lebesgue constant $\sup_x|w(x)|_1$ by $c_w$, which controls the propagation of noise. In the Banach case, the weights $w(x)$ are \emph{not} the values $R_{\rg\cB}(e_i)(x)$ of the regularized cardinal functions, i.e., of the solutions of \cref{eq:rkbs_reg} with data $e_i$: the former solve a dual problem for each $x$, the latter a primal problem for each data vector $e_i$. The two coincide only in the Hilbert case, which is why the construction of the left factors through the primal problems does not carry over to $p\neq2$.
\end{remark}

The guarantee for \cref{eq:opt_weights} rests on the local polynomial reproduction available on Lipschitz domains \cite[Ch.~3--4]{wendland2005scattered}: there are constants $c,\eta_0>0$, depending only on $\mX$ and $s$, such that for every finite $\mX_n\subseteq\overline\mX$ with $\eta_n\le\eta_0$ and every $x\in\overline\mX$, there are weights $\tilde w(x)\in\mR^n$ with $\tilde w_i(x)=0$ whenever $|x-x_i|>c\eta_n$, with $|\tilde w(x)|_1\le2$, and with $\sum_i\tilde w_i(x)q(x_i)=q(x)$ for all polynomials $q$ of degree less than $s$.

\begin{theorem}[Prediction on $\rg\cB$]\label{thm:pred_rkbs}
Let $1<p<\infty$, let $s>d/p$ be an integer, let $f\in C^s(\mbb O;\mR^d)$ with $f|_{\overline\mX}\in\rg C^s(\overline\mX)^d$, and assume $\tilde y_i\in\overline\mX$. There are constants $c,\eta_0>0$, depending only on $\mX,s,p$, such that, if $\eta_n\le\eta_0$, the estimator \cref{eq:opt_weights} satisfies, for every $h\in\rg\cB$,
\[
\norm{Kh-\hat K_*h}_{L^\infty(\mX)}\le\Big(c\,c_{\rg\cB}\,\norm K_{\rg\cB}\,\eta_n^{\,s-d/p}+c_w\,\varepsilon_y\Big)\norm h_{\rg\cB}.
\]
\end{theorem}
\begin{proof}
Let $P(x):=\norm{\delta_x-\sum_iw_i(x)\delta_{x_i}}_{\rg\cB^*}$. Since $(Kh)(y)=\langle\delta_y,Kh\rangle$ and $(Kh)(x_i)=h(y_i)$,
\[
(Kh)(x)-(\hat K_*h)(x)=\Big\langle\delta_x-\sum_iw_i(x)\delta_{x_i},Kh\Big\rangle+\sum_iw_i(x)\big(h(y_i)-h(\tilde y_i)\big),
\]
so that $|(Kh)(x)-(\hat K_*h)(x)|\le P(x)\norm K\norm h+c_w\varepsilon_y\norm h$. The weights $\tilde w(x)$ are feasible in \cref{eq:opt_weights}, since $c_w\ge2$, so $P(x)\le\sup\{|u(x)-\sum_i\tilde w_i(x)u(x_i)|:\norm u_{\rg\cB}\le1\}$. For such $u$ and any polynomial $q$ of degree less than $s$, polynomial reproduction gives $u(x)-\sum_i\tilde w_i(x)u(x_i)=(u-q)(x)-\sum_i\tilde w_i(x)(u-q)(x_i)$, which is at most $3\norm{u-q}_{L^\infty(\mX\cap\mbb B_{c\eta_n}(x))}$. Choosing $q$ as an averaged Taylor polynomial of $u$ on $\mX\cap\mbb B_{c\eta_n}(x)$, the Bramble--Hilbert lemma and the scaled Sobolev embedding give $\norm{u-q}_{L^\infty(\mX\cap\mbb B_{c\eta_n}(x))}\le c\,\eta_n^{\,s-d/p}|u|_{W^{s,p}(\mX)}\le c\,c_{\rg\cB}\eta_n^{\,s-d/p}$, with constants uniform in $x$ by the cone condition of the Lipschitz domain $\mX$.
\end{proof}

\Cref{thm:pred_rkbs} is the Banach-space analogue of \cref{thm:pred_rkhs}, with the same rate $\eta_n^{s-d/p}$ for all $h\in\rg\cB$, and with noise amplified by the constant $c_w$ instead of $\sqrt n$. The quantity $P(x)$ in the proof is the \emph{power function} of the recovery scheme: it is explicit by \cref{eq:opt_weights_bessel}, and its optimal value without constraint, $\min_w\norm{\delta_x-\sum_iw_i\delta_{x_i}}_{\rg\cB^*}$, equals $\sup\{u(x):\norm u_{\rg\cB}\le1,\ u(x_1)=\dots=u(x_n)=0\}$ by duality, which is bounded by $c\,c_{\rg\cB}\eta_n^{s-d/p}$ by \cref{lem:sampling}. The constraint $|w|_1\le c_w$ costs only a constant factor in this bound, by the comparison with $\tilde w(x)$. By Smolyak's theorem, linear recovery rules are optimal among all rules for linear functionals on balls of normed spaces \cite{novak1988}, so restricting to a linear estimator incurs no loss in the worst case.

\begin{example}[A system that requires $p>2$]\label{ex:needs_p}
Let $d=2$, $\mX=(-1,1)^2$, and
\[
f(x)=-\big(1-\tfrac12|x_2|^{5/4}\big)\,x .
\]
Then $f=F(x)x$ with $F(x)=-(1-\frac12|x_2|^{5/4})I$, so that $F\in C^1(\overline\mX)$, but $F\notin C^2(\overline\mX)$. The domain is forward invariant, since $1-\frac12|x_2|^{5/4}\ge\frac12$ on $\mX$. By \cref{thm:bounded}\ref{it:bdd_ring} with $s=1$, $K_t$ is bounded on $\rg W^{1,p}(\mX)$ for every $p\in(1,\infty)$, and this space is an RKBS if and only if $s=1>d/p$, i.e., $p>2$. The Hilbert case is excluded for every integer order:
\begin{itemize}
\item $\rg H^1(\mX)$ is not an RKHS, because $s=d/2$;
\item for integer $s\ge2$, $K_t$ does not map $\rg H^s(\mX)$ into itself. Indeed, $x_2$ evolves independently, $\dot x_2=-(1-\frac12|x_2|^{5/4})x_2$, and $\phi_t(x)=\psi_t(x_2)\,x$ with the scalar factor $\psi_t(x_2)=[\phi_t(x)]_2/x_2$. For $u(x)=x_1\in\rg H^s(\mX)$, we have $K_tu=x_1\psi_t(x_2)$, and a computation as in \cref{ex:sqrt} gives $\psi_t''(x_2)=c_t|x_2|^{-3/4}(1+o(1))$ as $x_2\to0$, with $c_t>0$ for $t>0$. Hence $\partial_{x_2}^2(K_tu)=x_1\psi_t''\notin L^2(\mX)$, and $K_tu\notin H^2(\mX)\supseteq\rg H^s(\mX)$.
\end{itemize}
Thus, among the spaces covered by \cref{thm:bounded}, a uniform prediction guarantee is available only on $\rg W^{1,p}(\mX)$ with $p>2$, where \cref{thm:pred_rkbs} gives the rate $\eta_n^{1-2/p}$. Fractional orders $s\in(1,7/4)$ are not excluded by this argument, but they are not covered by \cref{thm:bounded} either. \Cref{sec:learn_numerics} compares the two estimators numerically.
\end{example}

\subsection{Continuous-time learning via finite-time Yosida approximation}\label{sec:learn_ct}
In continuous time, the object of interest is the generator $\rg A$ of the Koopman semigroup on $\rg\cF$ (\cref{thm:c0}), which is unbounded. We follow the resolvent-type approach of \cite{meng2024resolvent}, which approximates $\rg A$ by bounded operators built from the semigroup over a finite horizon; see also \cite{tang2026observer} for its use with the kernel $\rg\kappa$. For $\lambda>\max\{0,\omega\}$, the resolvent and the Yosida approximation are
\[
R_\lambda:=(\lambda I-\rg A)^{-1}=\int_0^\infty\mr e^{-\lambda t}K_t\,\mr dt,\qquad
\rg A_\lambda:=\lambda^2R_\lambda-\lambda I,
\]
where the integral converges strongly and $\norm{R_\lambda}\le c_0/(\lambda-\omega)$ \cite{engel2000}. Truncating the Laplace integral at a horizon $\tau>0$ gives the \emph{finite-time Yosida approximation}
\begin{equation}\label{eq:yosida_ft}
\rg A_{\lambda,\tau}:=\lambda^2\int_0^\tau\mr e^{-\lambda t}K_t\,\mr dt-\lambda I,
\end{equation}
which is a bounded operator on $\rg\cF$ and involves the flow only on $[0,\tau]$.

\begin{lemma}\label{lem:yosida}
Let $\lambda>\max\{0,\omega\}$ and $\tau>0$. For every $h\in\mathcal D(\rg A^2)$,
\[
\norm{\rg A_{\lambda,\tau}h-\rg Ah}_{\rg\cF}\le\varepsilon_{\lambda,\tau}(h):=\frac{c_0}{\lambda-\omega}\Big(\norm{\rg A^2h}_{\rg\cF}+\lambda^2\mr e^{-(\lambda-\omega)\tau}\norm h_{\rg\cF}\Big).
\]
For $h\in\mathcal D(\rg A)$, $\rg A_{\lambda,\tau}h\to\rg Ah$ as $\lambda\to\infty$ and $\lambda\tau-\log\lambda\to\infty$.
\end{lemma}
\begin{proof}
On $\mathcal D(\rg A)$, $\lambda R_\lambda-I=R_\lambda(\lambda I-(\lambda I-\rg A))=R_\lambda\rg A$, so $\rg A_\lambda h-\rg Ah=(\lambda R_\lambda-I)\rg Ah=R_\lambda\rg A^2h$ for $h\in\mathcal D(\rg A^2)$, and $\norm{R_\lambda\rg A^2h}\le c_0\norm{\rg A^2h}/(\lambda-\omega)$. Moreover, $\rg A_\lambda-\rg A_{\lambda,\tau}=\lambda^2\int_\tau^\infty\mr e^{-\lambda t}K_t\,\mr dt$ has norm at most $\lambda^2c_0\int_\tau^\infty\mr e^{-(\lambda-\omega)t}\mr dt=c_0\lambda^2\mr e^{-(\lambda-\omega)\tau}/(\lambda-\omega)$. For $h\in\mathcal D(\rg A)$, $(\lambda R_\lambda-I)\rg Ah\to0$ because $\lambda R_\lambda\to I$ strongly \cite{engel2000}, and the truncation term vanishes under the stated condition.
\end{proof}

If, in addition, $f\in C^{s+1}(\mbb O;\mR^d)$, then $\{u\in C^{s+2}(\overline\mX):u(0)=0\}\subseteq\mathcal D(\rg A^2)$ for $\rg\cF=\rg W^{s,p}(\mX)$, by applying \cref{thm:c0}\ref{it:c0_ring} to $u$ and to $\rg Au=f\cdot\nabla u$, which lies in $C^{s+1}(\overline\mX)$ and vanishes at $0$.

The data now consist of trajectory samples $\tilde x_i(t_l)\approx\phi_{t_l}(x_i)$ at times $0=t_0<t_1<\dots<t_q=\tau$, with quadrature weights $w_0,\dots,w_q$ for $\int_0^\tau$. For an observable $h$, the values of $\rg A_{\lambda,\tau}h$ at the samples are approximated by
\begin{equation}\label{eq:yosida_data}
z_i^{\lambda,\tau}(h):=\lambda^2\sum_{l=0}^qw_l\,\mr e^{-\lambda t_l}\,h(\tilde x_i(t_l))-\lambda h(x_i)\ \approx\ (\rg A_{\lambda,\tau}h)(x_i),
\end{equation}
and we write $\varepsilon_q(h):=\max_i|z_i^{\lambda,\tau}(h)-(\rg A_{\lambda,\tau}h)(x_i)|$ for the combined quadrature and measurement error. In the RKHS, the identity $\rg A_{\lambda,\tau}^*\rg\kappa_x=\lambda^2\int_0^\tau\mr e^{-\lambda t}\rg\kappa_{\phi_t(x)}\,\mr dt-\lambda\rg\kappa_x$, analogous to \cref{eq:adjoint_features}, leads to the Hilbert--Schmidt-regularized problem
\begin{equation}\label{eq:gen_hs}
\hat A_{\lambda,\tau}:=\operatorname*{arg\,min}_{A\in\mathcal L_2(\rg\cH)}\ \frac1n\sum_{i=1}^n\norm{A^*\rg\kappa_{x_i}-\xi_i}_{\rg\cH}^2+\gamma\norm A_{\mathcal L_2}^2,
\end{equation}
where $\xi_i:=\lambda^2\sum_{l=0}^qw_l\,\mr e^{-\lambda t_l}\rg\kappa_{\tilde x_i(t_l)}-\lambda\rg\kappa_{x_i}$ is the quadrature approximation of $\rg A_{\lambda,\tau}^*\rg\kappa_{x_i}$.
Since $\langle\vartheta_j,\xi_i\rangle=z_i^{\lambda,\tau}(\vartheta_j)$, the proof of \cref{prop:koop_hs} applies verbatim and gives
\begin{equation}\label{eq:gen_solution}
\hat A_{\lambda,\tau}h=\sum_{j=1}^n\big[(\rg G+n\gamma I)^{-1}z^{\lambda,\tau}(h)\big]_j\,\rg\kappa_{x_j}
=\lambda^2\sum_{l=0}^qw_l\,\mr e^{-\lambda t_l}\hat K^{(t_l)}h-\lambda R_\gamma S_n^Xh,
\end{equation}
where $\hat K^{(t)}$ denotes the estimator \cref{eq:kedmd} built from the pairs $(x_i,\tilde x_i(t))$. Thus, $\hat A_{\lambda,\tau}$ is a quadrature of the discrete-time estimators of \Cref{sec:learn_rkhs} over the lags $t_l$, which is the RKHS form of the resolvent-type EDMD of \cite{meng2024resolvent}.

\begin{theorem}[Generator prediction on $\rg\cH$]\label{thm:pred_gen}
Under the hypotheses of \cref{thm:pred_rkhs}, let $\lambda>\max\{0,\omega\}$, $\tau>0$, and let $\hat A_{\lambda,\tau}$ be given by \cref{eq:gen_solution} with $n\gamma=\eta_n^{2s-d}$. If $\eta_n\le\eta_0$, then for every $h\in\mathcal D(\rg A^2)$,
\[
\norm{\rg Ah-\hat A_{\lambda,\tau}h}_{L^\infty(\mX)}\le\rg c_\infty\varepsilon_{\lambda,\tau}(h)+c\Big[(2c_{\rg\cH}+1)\,\eta_n^{\,s-d/2}\big(\norm{\rg Ah}_{\rg\cH}+\varepsilon_{\lambda,\tau}(h)\big)+\big(1+(c_{\rg\cH}+1)\sqrt n\big)\,\varepsilon_q(h)\Big].
\]
\end{theorem}
\begin{proof}
Split $\rg Ah-\hat A_{\lambda,\tau}h=(\rg Ah-\rg A_{\lambda,\tau}h)+(\rg A_{\lambda,\tau}h-\hat A_{\lambda,\tau}h)$. The first term is bounded in $L^\infty$ by $\rg c_\infty\varepsilon_{\lambda,\tau}(h)$, by \cref{lem:yosida}. For the second, $u:=\rg A_{\lambda,\tau}h\in\rg\cH$ with $\norm u\le\norm{\rg Ah}+\varepsilon_{\lambda,\tau}(h)$, and $\hat A_{\lambda,\tau}h$ is its kernel ridge regressor from the data $z_i^{\lambda,\tau}(h)$, whose errors are at most $\varepsilon_q(h)$. \Cref{eq:rkbs_rate} completes the proof.
\end{proof}

\Cref{thm:pred_gen} exhibits the trade-offs of the method. A large $\lambda$ reduces the Yosida bias $\varepsilon_{\lambda,\tau}(h)$, provided the horizon satisfies $\lambda\tau\gtrsim2\log\lambda$, but it amplifies the quadrature error $\varepsilon_q(h)$, which carries the factor $\lambda^2$ in \cref{eq:yosida_data}; the regression error is governed, as in discrete time, by $\eta_n^{s-d/2}$.

The RKBS version uses the optimal-recovery weights \cref{eq:opt_weights}: $\hat A_{\lambda,\tau,*}h(x):=\sum_iw_i(x)\,z_i^{\lambda,\tau}(h)$, an outer-product operator whose right factors are the functionals $h\mapsto z_i^{\lambda,\tau}(h)$, which approximate $\rg A_{\lambda,\tau}'\delta_{x_i}$. For $h\in\mathcal D(\rg A^2)$, writing $(\rg A_{\lambda,\tau}h)(x)-\hat A_{\lambda,\tau,*}h(x)=\langle\delta_x-\sum_iw_i(x)\delta_{x_i},\rg A_{\lambda,\tau}h\rangle+\sum_iw_i(x)\big((\rg A_{\lambda,\tau}h)(x_i)-z_i^{\lambda,\tau}(h)\big)$ and arguing as in the proofs of \cref{thm:pred_gen,thm:pred_rkbs} gives
\[
\norm{\rg Ah-\hat A_{\lambda,\tau,*}h}_{L^\infty(\mX)}\le\rg c_\infty\varepsilon_{\lambda,\tau}(h)+c\,c_{\rg\cB}\,\eta_n^{\,s-d/p}\big(\norm{\rg Ah}_{\rg\cB}+\varepsilon_{\lambda,\tau}(h)\big)+c_w\,\varepsilon_q(h).
\]

\subsection{Numerical illustration}\label{sec:learn_numerics}
We illustrate \cref{thm:pred_rkhs,thm:pred_rkbs,thm:pred_gen}. The code is provided as a Jupyter notebook in the supplementary materials. Since the bounds of \cref{thm:pred_rkhs,thm:pred_rkbs} are uniform over the unit ball of observables, we report the \emph{worst-case prediction error} $\sup_{x}\sup_{\norm h\le1}|(Kh)(x)-(\hat Kh)(x)|$, which is computable from the data. For kernel EDMD, $(\hat Kh)(x)=\sum_ic_i(x)h(\tilde y_i)$ with $c(x)=(\rg G+n\gamma I)^{-1}(\rg\kappa(x_i,x))_i$ by \cref{eq:kedmd}, so that the reproducing property gives
\[
\sup_{\norm h_{\rg\cH}\le1}|(Kh)(x)-(\hat Kh)(x)|=\Big\|\rg\kappa_{\phi(x)}-\sum_ic_i(x)\rg\kappa_{\tilde y_i}\Big\|_{\rg\cH}.
\]
For the optimal-recovery estimator, the corresponding quantity is $\norm{\delta_{\phi(x)}-\sum_iw_i(x)\delta_{\tilde y_i}}_{\rg\cB^*}$, which is explicit by \cref{eq:opt_weights_bessel}. The supremum over $x$ is taken over a fine set of test points that includes the boundary of $\mX$, where the fill distance is attained. The sampling time is $\Delta t=0.5$ throughout.

\begin{figure}[tbhp]
\centering
\includegraphics[width=\textwidth]{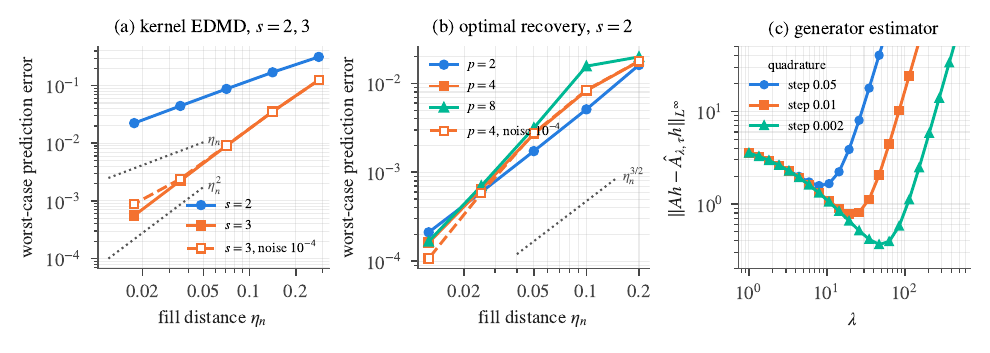}
\caption{(a) Worst-case prediction error of kernel EDMD on $\rg H^s(\mX)$ against the fill distance; dotted lines indicate the rates $\eta_n^{s-d/2}$ of \cref{thm:pred_rkhs}. (b) Worst-case prediction error of the optimal-recovery estimator \cref{eq:opt_weights} on $\rg W^{2,p}(\mX)$; the dotted line indicates $\eta_n^{3/2}$, the rate of \cref{thm:pred_rkbs} for $p=2$. Dashed lines with open markers include endpoint noise of magnitude $10^{-4}$. (c) Error of the finite-time Yosida estimator of the generator against $\lambda$ for three quadrature steps.}\label{fig:learning}
\end{figure}

\emph{Kernel EDMD on $\rg H^s$.} We use the system of \cref{ex:S1}, $\dot x_1=-x_1$, $\dot x_2=-3x_2+x_1^2$ on $\mX=(-1,1)^2$, whose flow is explicit. The samples lie on cell-centered grids, so that $\eta_n=h/\sqrt2$ for spacing $h$. Mat\'ern kernels with $\nu=s-1$ have native spaces $H^s(\mR^2)$, and we take $s=2,3$, length scale $0.5$, and $n\gamma=\eta_n^{2s-d}$ as in \cref{thm:pred_rkhs}. \Cref{fig:learning}a shows that the worst-case error decays exactly at the predicted rate $\eta_n^{s-d/2}$: the observed slopes are $0.99$ for $s=2$ and $2.01$ for $s=3$ over the last three resolutions ($n$ up to $6400$). With endpoint noise of magnitude $\varepsilon=10^{-4}$, the error for $s=3$ departs from the noise-free curve at the finest resolutions. This reflects the term $\sqrt n\,\varepsilon_y$ in \cref{thm:pred_rkhs}.

\emph{Optimal recovery on $\rg W^{2,p}$.} We use the scalar system $\dot x=-x(1+|x-0.3|^{5/2})$ on $\mX=(-1,1)$. It satisfies \cref{eq:f_factor} with $F\in C^2$ but $F\notin C^3$, so \cref{thm:pred_rkbs} applies with $s=2$. Its flow is computed by high-accuracy integration. The space $\rg W^{2,p}(\mX)$ carries the Bessel potential norm, $c_w=2$, and each weight vector $w(x)$ in \cref{eq:opt_weights} is computed from all samples by solving \cref{eq:opt_weights_bessel} as a second-order cone program with an interior-point method. Here $b_2(z)=\frac12\mr e^{-|z|}$, and the $L^{p'}(\mR)$ norm is discretized by a trapezoidal rule on a grid of spacing $0.002$ on $[-1.6,1.6]$ and $0.04$ on the rest of $[-22,22]$, outside of which $b_2<10^{-9}$. \Cref{fig:learning}b shows the worst-case error for $p=2,4,8$. For $p=2$, where the estimator reduces to kernel interpolation whenever the $\ell^1$ constraint is inactive (\cref{rem:opt_rkhs}), the observed slope $1.52$ matches the predicted rate $\eta_n^{s-d/p}=\eta_n^{3/2}$. For $p=4$ and $p=8$, the bound $\eta_n^{2-1/p}$ predicts faster rates, and the observed decay is faster still in this range of $\eta_n$, with slopes $2.03$ and $2.12$. The errors for different $p$ are measured in different norms and are not directly comparable, but their slopes are. With endpoint noise of magnitude $10^{-4}$ ($p=4$), the error deviates from the noise-free curve by at most about $10^{-4}$ at all resolutions, in agreement with the noise term $c_w\varepsilon_y$ of \cref{thm:pred_rkbs}, which does not grow with $n$.

\emph{Generator.} For the system of \cref{ex:S1} and $h(x)=x_1+x_2$, so that $\rg Ah=-x_1-3x_2+x_1^2$, we evaluate the estimator \cref{eq:gen_solution} with horizon $\tau=3$, trapezoidal quadrature with steps $0.05$, $0.01$, and $0.002$, $n=625$ grid samples, and $s=3$. \Cref{fig:learning}c shows the error as a function of $\lambda$. It first decreases, following the Yosida bias $\norm{\rg A^2h}/(\lambda-\omega)$ of \cref{lem:yosida}, and then increases, because the quadrature error is amplified by $\lambda^2$ in \cref{eq:yosida_data}. Refining the quadrature lowers the error and moves the optimal $\lambda$ to larger values, which is the trade-off described after \cref{thm:pred_gen}.

\begin{figure}[tbhp]
\centering
\includegraphics[width=\textwidth]{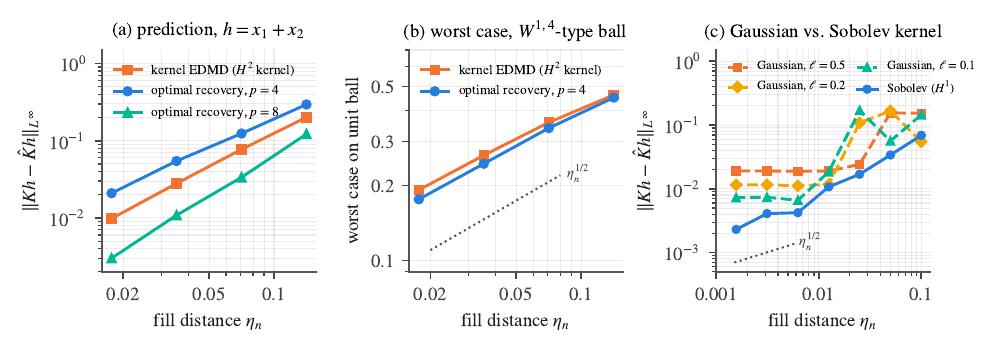}
\caption{(a) Prediction error for $h(x)=x_1+x_2$ for the system of \cref{ex:needs_p}: kernel EDMD on $\rg H^2(\mX)$ and optimal recovery on $\rg W^{1,p}(\mX)$, $p=4,8$. (b) Worst-case error over the unit ball of $\rg W^{1,4}(\mX)$ for the same system; the dotted line indicates the rate $\eta_n^{1/2}$ of \cref{thm:pred_rkbs}. (c) Prediction error for the scalar system of \cref{fig:learning}b and $h(x)=x|x-0.4|^{3/4}$: Gaussian kernels (dashed) and the matched Sobolev kernel of order $s=1$.}\label{fig:examples}
\end{figure}

\emph{A system that requires $p>2$.} For the system of \cref{ex:needs_p}, we compare kernel EDMD on $\rg H^2(\mX)$ (Mat\'ern kernel with $\nu=1$, length scale $0.5$, $n\gamma=\eta_n^2$), for which no guarantee is available, with the optimal-recovery estimator on $\rg W^{1,p}(\mX)$, $p=4,8$, for which \cref{thm:pred_rkbs} applies. The latter uses the Bessel potential norm and $c_w=2$. By \cref{eq:opt_weights_bessel} with $s=1$ and $d=2$, the objective of \cref{eq:opt_weights} is the norm in $L^{p'}(\mR^2)^2_{p'}$ of the residual $r_w:=m_x-\sum_iw_im_{x_i}$, where $m_x=([x]_kb_1(x-\cdot))_{k=1,2}$ and $b_1(z)=\mr e^{-|z|}/(2\pi|z|)$. Each weight vector $w(x)$ is computed in three steps.
\begin{enumerate}[label=(\arabic*)]
\item \emph{Localization.} Only the $12$ samples nearest to $x$ receive nonzero weights. With grid samples, these lie within a distance of about $3\eta_n$ from $x$. This preserves the bound of \cref{thm:pred_rkbs}, whose proof only uses weights supported in a ball of radius $c\eta_n$ around $x$, and it reduces each problem to $12$ variables.
\item \emph{Discretization of the dual norm.} The integral defining $\norm{r_w}^{p'}$ is approximated by the midpoint rule on a two-level grid centered at $x$: a fine grid of spacing $\eta_n/12$ on the square $x+[-6\eta_n,6\eta_n]^2$, which contains the local samples and resolves the singularities of $b_1$ at them, and a coarse grid of spacing $0.08$ on the rest of $x+[-5,5]^2$, outside of which $b_1$ is negligible. The integrable singularity of $b_1$ at the origin is regularized by evaluating $b_1$ at a distance of at least half a cell width.
\item \emph{Optimization.} The discretized objective $\mathrm J(w):=\sum_j\omega_j|r_w(\zeta_j)|^{p'}$, with nodes $\zeta_j$ and quadrature weights $\omega_j$, is convex and continuously differentiable in $w$ since $p'>1$. It is minimized without the $\ell^1$ constraint by the limited-memory BFGS quasi-Newton method, started from the weight vector that puts all mass on the nearest sample. If the minimizer satisfies $|w|_1\le c_w$, it solves the localized version of \cref{eq:opt_weights}. Otherwise, the constrained problem is solved as a second-order cone program by an interior-point method.
\end{enumerate}
The samples lie on grids with $n$ up to $6400$. \Cref{fig:examples}a shows the prediction error for $h(x)=x_1+x_2$. All three estimators converge faster than the worst-case rate, since this observable is smoother than the worst case: the observed slopes are $1.49$ (kernel EDMD), $1.29$ ($p=4$), and $1.74$ ($p=8$), and the estimator with $p=8$ is the most accurate. \Cref{fig:examples}b shows the worst-case error over the unit ball of $\rg W^{1,4}(\mX)$, $\sup_x\norm{\delta_{\phi(x)}-\sum_iw_i(x)\delta_{y_i}}_{\rg W^{1,4}(\mX)^*}$, for both estimators; for kernel EDMD, $w(x)=c(x)$. The supremum is taken over a grid of spacing $0.25$, the boundary of $\mX$, and points on the line $x_2=0.02$, near which $F$ is least smooth. The optimal-recovery estimator decays like $\eta_n^{0.47}$, close to the rate $\eta_n^{1/2}$ of \cref{thm:pred_rkbs}. Kernel EDMD decays similarly, like $\eta_n^{0.45}$, with slightly larger errors. In this example, the Hilbert estimator therefore performs comparably in practice, but only the Banach theory accounts for its accuracy on this class of observables.

\emph{Sobolev versus Gaussian kernels.} To illustrate \cref{rem:gauss}, we return to the scalar system of panel~(b) of \cref{fig:learning} and the observable $h(x)=x|x-0.4|^{3/4}$. It belongs to $\rg H^1(\mX)$ (and to $\rg W^{1,p}(\mX)$ for $p<4$), but not to $\rg H^s(\mX)$ for $s\ge5/4$. The matched Sobolev kernel is the exponential (Mat\'ern-$1/2$) kernel $\exp(-|x-x'|/\ell)$, whose native space is $H^1(\mR)$. For it, \cref{thm:pred_rkhs} applies with $s=1$ and $n\gamma=\eta_n$, and gives the rate $\eta_n^{1/2}$. We compare it with Gaussian kernels with $\ell=0.5,0.2,0.1$ and $\gamma=10^{-12}$; larger values of $\gamma$ were less accurate. \Cref{fig:examples}c shows that the Gaussian errors stagnate at $1.9\cdot10^{-2}$, $1.2\cdot10^{-2}$, and $7.3\cdot10^{-3}$, respectively, once $\eta_n\lesssim0.01$. A smaller length scale lowers the plateau but does not remove it. The Sobolev kernel converges, reaching $2.3\cdot10^{-3}$ at $n=640$, with an average slope of about $0.7$ over the last five resolutions, which is consistent with, and faster than, $\eta_n^{1/2}$. For smooth observables, such as $h(x)=x$, Gaussian kernel EDMD is very accurate on coarse data, but it also saturates (at $10^{-5}$ to $10^{-6}$ in our tests) because of ill-conditioning.

\section{Koopman spectrum and stability}\label{sec:spectrum}
This section relates the spectrum of the Koopman operator on the equilibrium-preserving space $\rg W^{s,p}(\mX)$ to the stability of the equilibrium. Throughout, $1<p<\infty$, $s>d/p$ is an integer, $f\in C^s(\mbb O;\mR^d)$ with $f|_{\overline\mX}\in\rg C^s(\overline\mX)^d$, and $K_t$ is the Koopman operator on $\rg W^{s,p}(\mX)$, which is bounded by \cref{thm:bounded}; the case $p=2$ covers $\rg H^s(\mX)$. Since $\rg W^{s,p}(\mX)$ is a real space, spectra are those of the complexification. We write $\lambda_1,\dots,\lambda_d$ for the eigenvalues of $J=\mD f(0)$, counted with algebraic multiplicity, $\mu_i:=-\operatorname{Re}\lambda_i$, and $\mu_{\min}:=\min_i\mu_i$, so that $\tr J=-\sum_i\mu_i$.

Two quantities are bounded separately. The essential spectral radius $\ress(T)$ of a bounded operator $T$ is the supremum of $|\lambda|$ over the essential spectrum (in Browder's sense), i.e., over the spectrum minus the isolated eigenvalues of finite algebraic multiplicity. In the annulus $\ress(T)<|\lambda|\le r(T)$, the spectrum consists of at most countably many such eigenvalues, which can accumulate only on the circle $|\lambda|=\ress(T)$, so that
\begin{equation}\label{eq:r_split}
r(T)\le\max\big\{\ress(T),\ \sup\{|\lambda|:\lambda\text{ an eigenvalue of }T\}\big\}.
\end{equation}
\Cref{sec:eigen} bounds the eigenvalues, \Cref{sec:ess} the essential spectral radius, and \Cref{sec:generator} transfers the results to the generator. Which of these eigenvalues can be recovered from data is the subject of \Cref{sec:spec_approx}.

\subsection{Eigenvalue bounds}\label{sec:eigen}
The equilibrium-preserving property of \cref{prop:ep_basic}\ref{it:ep_sect} confines the eigenvalues of $K_t$ by the decay of trajectories, while the linearization at the origin always contributes to the spectrum.

\begin{assumption}\label{ass:expstab}
$J$ is Hurwitz, and every trajectory starting in $\overline\mX$ converges to the origin.
\end{assumption}

\begin{figure}[tbhp]
\centering
\begin{tikzpicture}[scale=1.3]
\draw[thick,fill=gray!7] plot[smooth cycle,tension=0.8] coordinates {\blob};
\node at (1.25,1.02) {$\overline{\mX}$};
\draw[traj] plot[smooth,tension=0.7] coordinates {(1.55,0.45) (0.95,0.55) (0.5,0.33) (0.2,0.12) (0,0)};
\draw[traj] plot[smooth,tension=0.7] coordinates {(1.45,-0.6) (0.9,-0.5) (0.45,-0.25) (0.18,-0.08) (0,0)};
\draw[traj] plot[smooth,tension=0.7] coordinates {(-1.5,0.4) (-0.9,0.5) (-0.45,0.3) (-0.17,0.1) (0,0)};
\draw[traj] plot[smooth,tension=0.7] coordinates {(-1.15,-0.72) (-0.75,-0.45) (-0.38,-0.22) (-0.15,-0.07) (0,0)};
\draw[traj] plot[smooth,tension=0.7] coordinates {(0.2,1.05) (0.17,0.6) (0.1,0.25) (0.03,0.06) (0,0)};
\draw[traj] plot[smooth,tension=0.7] coordinates {(-0.35,-0.97) (-0.25,-0.55) (-0.12,-0.22) (-0.03,-0.05) (0,0)};
\draw[gray,dashed] (0,0) ellipse (0.42 and 0.2);
\fill (0,0) circle (1.4pt);
\draw[-{Stealth[length=4pt]},thick,figB] (0,0) -- (0.62,0);
\draw[-{Stealth[length=4pt]},thick,figB] (0,0) -- (-0.08,0.42);
\node[figB,font=\footnotesize,fill=gray!7,inner sep=1pt] at (0.78,-0.13) {slow};
\node[figB,font=\footnotesize,fill=gray!7,inner sep=1pt] at (-0.38,0.45) {fast};
\node[align=left,font=\footnotesize,anchor=west] at (2.0,0.45) {$J=\mD f(0)$ Hurwitz:\\ $\mu_i=-\operatorname{Re}\lambda_i>0$,\\ slowest rate $\mu_{\min}$};
\node[align=left,font=\footnotesize,anchor=west] at (2.0,-0.5) {$\phi_t(x)\to0$ as $t\to\infty$\\ for every $x\in\overline{\mX}$};
\end{tikzpicture}
\caption{Illustration of \cref{ass:expstab}. Every trajectory from $\overline\mX$ converges to the origin, and near the origin the decay is governed by the linearization, with the slowest rate $\mu_{\min}$ (dashed region).}\label{fig:expstab}
\end{figure}
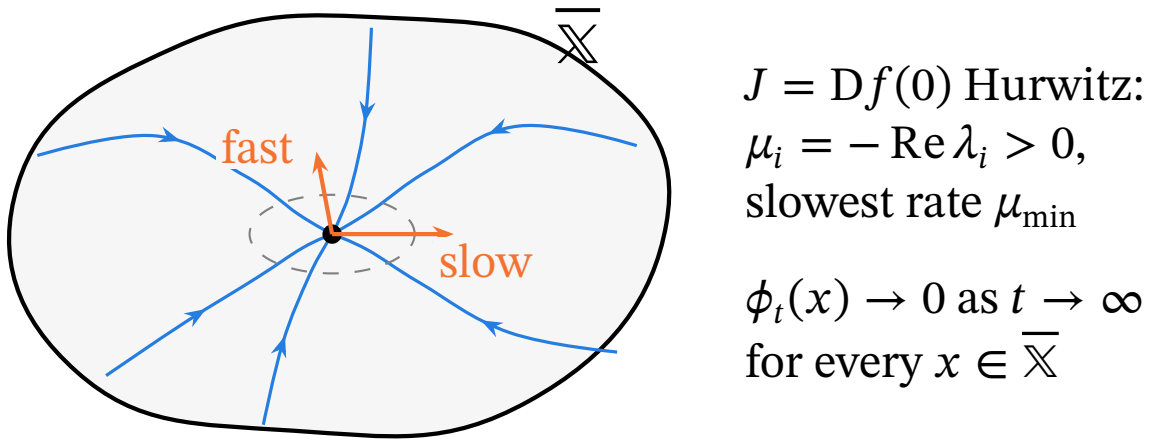

\Cref{fig:expstab} illustrates the assumption. Attractivity is required on all of $\overline\mX$, which yields rates that are uniform in $x$ (\cref{lem:exp_rates}).

\begin{lemma}\label{lem:exp_rates}
Under \cref{ass:expstab}, for every $\varepsilon>0$ there is $c_\varepsilon\ge1$ such that, for all $x\in\overline\mX$ and $t\ge0$,
\[
\begin{gathered}
|\phi_t(x)|\le c_\varepsilon\mr e^{-(\mu_{\min}-\varepsilon)t}|x|,\qquad
\norm{\mD\phi_t(x)}+\norm{\Phi_t(x)}\le c_\varepsilon\mr e^{-(\mu_{\min}-\varepsilon)t},\\
\big|\log\det\mD\phi_t(x)-t\tr J\big|\le c_\varepsilon,
\end{gathered}
\]
where $\Phi_t$ is the factor of \cref{lem:flow_factor} for a fixed choice of $F$ in \cref{eq:f_factor}.
\end{lemma}
\begin{proof}
Since $F\in C^1$, $\norm{F(y)-J}+\norm{\mD f(y)-J}\le c|y|$ near $0$, because $\mD f(y)=F(y)+\mD F(y)[y]$ and $F(0)=\mD f(0)=J$. Fix $\varepsilon>0$ and let $P_\varepsilon\succ0$ solve $(J+(\mu_{\min}-\varepsilon/2)I)^\top P_\varepsilon+P_\varepsilon(J+(\mu_{\min}-\varepsilon/2)I)=-I$. Along trajectories, $|y|_\varepsilon:=(y^\top P_\varepsilon y)^{1/2}$ satisfies $\frac{\mr d}{\mr dt}|y|_\varepsilon\le-(\mu_{\min}-\varepsilon)|y|_\varepsilon$ on a ball $\mbb B_\delta(0)$. By attractivity, continuity of the flow, and compactness of $\overline\mX$, there is a uniform time $\bar t$ after which every trajectory from $\overline\mX$ stays in the sublevel set of $|\cdot|_\varepsilon$ contained in $\mbb B_\delta(0)$. For $t\le\bar t$, Grönwall's inequality applied to $\dot y=F(y)y$ gives $|\phi_t(x)|\le\mr e^{t\max\norm F}|x|$. Combining the two regimes proves the first bound. The matrices $Y(t)=\mD\phi_t(x)$ and $Y(t)=\Phi_t(x)$ solve $\dot Y=(J+B(t))Y$, $Y(0)=I$, with $B(t)=\mD f(\phi_t(x))-J$ or $F(\phi_t(x))-J$, so $\norm{B(t)}\le c\,\mr e^{-(\mu_{\min}-\varepsilon)t}$ by the first bound. The variation-of-constants formula, $\norm{\mr e^{Jt}}\le c_\varepsilon\mr e^{-(\mu_{\min}-\varepsilon)t}$, and Grönwall's inequality applied to $\mr e^{(\mu_{\min}-\varepsilon)t}\norm{Y(t)}$ give the second bound, with a constant depending on $\int_0^\infty\norm{B}$. Finally, $\log\det\mD\phi_t(x)=\int_0^t\operatorname{div}f(\phi_\tau(x))\,\mr d\tau$ and $|\operatorname{div}f(y)-\tr J|\le c|y|$, which is integrable along trajectories.
\end{proof}

\begin{theorem}[Eigenvalue bounds]\label{thm:eigen}
Let $t>0$.
\begin{enumerate}[label=(\alph*)]
\item\label{it:eig_lower} For every $v\in\mR^d$, the functional $\ell_v(u):=v^\top g(0)$, where $u=\Pi g$, is well defined and continuous on $\rg W^{s,p}(\mX)$, and $K_t'\ell_v=\ell_{\mr e^{Jt}v}$. Consequently, $\mr e^{t\lambda_i}$ is an eigenvalue of $K_t'$ and lies in $\sigma(K_t)$ for $i=1,\dots,d$, and $r(K_t)\ge\mr e^{-\mu_{\min}t}$. This holds without \cref{ass:expstab}.
\item\label{it:eig_upper} Under \cref{ass:expstab}, every eigenvalue $\lambda$ of $K_t$ on $\rg W^{s,p}(\mX)$ satisfies $|\lambda|\le\mr e^{-\mu_{\min}t}$.
\end{enumerate}
\end{theorem}
\begin{proof}
\ref{it:eig_lower} If $\Pi g=\Pi g'$, then $x^\top(g-g')(x)=0$; taking $x=\tau e_j$, with $e_j$ the $j$-th unit vector of $\mR^d$ and $\tau\neq0$ small and letting $\tau\to0$ gives $(g-g')(0)=0$ by continuity, so $\ell_v$ is well defined. Since $|v^\top g(0)|\le c_\infty|v|_{p'}\norm g_{W^{s,p}(\mX)^d_p}$, taking the infimum over $g$ shows continuity. Note that $u=\Pi g$ is differentiable at $0$ with $\mD u(0)=g(0)^\top$, so $\ell_v(u)=\mD u(0)v$. By \cref{eq:lift}, $K_tu=\Pi(\Phi_t^\top(g\circ\phi_t))$, and $\Phi_t(0)=\mr e^{Jt}$ because $\partial_t\Phi_t(0)=F(0)\Phi_t(0)=J\Phi_t(0)$. Hence $\ell_v(K_tu)=v^\top\mr e^{J^\top t}g(0)=\ell_{\mr e^{Jt}v}(u)$. The functionals $\ell_{e_1},\dots,\ell_{e_d}$ are linearly independent (test them on $u(x)=[x]_k\chi(x)$ with a cutoff $\chi$ equal to $1$ near $0$), so $K_t'$ leaves their span invariant and acts on it as $\mr e^{Jt}$ in this basis. Eigenvalues of $K_t'$ belong to $\sigma(K_t')=\sigma(K_t)$.

\ref{it:eig_upper} Let $K_t\varphi=\lambda\varphi$ with $0\neq\varphi\in\rg W^{s,p}(\mX)$. By \cref{prop:ep_basic}\ref{it:ep_sect}, $|\varphi(y)|\le c_\varphi|y|$ for $y\in\mX$. Choose $x$ with $\varphi(x)\neq0$. For every $n$ and $\varepsilon>0$, \cref{lem:exp_rates} gives $|\lambda|^n|\varphi(x)|=|\varphi(\phi_{nt}(x))|\le c_\varphi c_\varepsilon\mr e^{-(\mu_{\min}-\varepsilon)nt}|x|$. Taking $n$-th roots and letting $n\to\infty$, then $\varepsilon\to0$, gives the claim.
\end{proof}

Part \ref{it:eig_lower} shows that instability is always visible in the spectrum: if $J$ has an eigenvalue with nonnegative real part, then $r(K_t)\ge1$. Part \ref{it:eig_upper} shows that, for an exponentially stable equilibrium, no eigenvalue exceeds the rate of the linearization. By \cref{eq:r_split}, the spectral radius is then determined by the essential spectral radius, to which we now turn.

\subsection{Essential spectral radius}\label{sec:ess}
We use the measure of noncompactness and Hennion's theorem. For a bounded operator $T$ on a Banach space, let $\alpha(T)$ be the infimum of the $\delta>0$ such that the image of the unit ball is covered by finitely many balls of radius $\delta$. Then $\alpha(ST)\le\alpha(S)\alpha(T)$, $\alpha(T)=0$ if and only if $T$ is compact, and Nussbaum's formula $\ress(T)=\lim_{n\to\infty}\alpha(T^n)^{1/n}$ holds \cite{nussbaum1970}. If $|\cdot|$ is a weaker norm in which the unit ball is relatively compact, and $\norm{Th}\le\theta\norm h+\beta|h|$ for all $h$ (a Lasota--Yorke inequality \cite{lasota1973}), then $\alpha(T)\le2\theta$ \cite{hennion1993}: cover the unit ball by finitely many $|\cdot|$-balls of radius $\delta$ and let $\delta\to0$.

For the Lasota--Yorke inequality, we use the Frobenius norm of tensors. For a tensor $T\in(\mR^d)^{\otimes k}$ with entries $T_{i_1\cdots i_k}$, $1\le i_1,\dots,i_k\le d$, it is
\[
|T|_F:=\Big(\sum_{i_1,\dots,i_k=1}^d|T_{i_1\cdots i_k}|^2\Big)^{1/2},
\]
i.e., the Euclidean norm of $T$ regarded as a vector in $\mR^{d^k}$; for $k=2$, it is the Frobenius norm of a matrix. In particular, $|\mD^ku(x)|_F^2=\sum_{i_1,\dots,i_k}|\partial_{i_1}\cdots\partial_{i_k}u(x)|^2$. We norm $W^{s,p}(\mX)$ by $\norm u_{s,p}:=(\sum_{k=0}^s|u|_{k,p}^p)^{1/p}$ with $|u|_{k,p}:=(\int_{\mX}|\mD^ku(x)|_F^p\,\mr dx)^{1/p}$, and $\cG=W^{s,p}(\mX)^d_p$ analogously, with the vector index of $g$ as an additional tensor index. These norms are equivalent to \cref{eq:Wsp_norm}, and the induced quotient norm on $\rg W^{s,p}(\mX)$ is equivalent to \cref{eq:quotient_norm}. Equivalent norms leave spectra and essential spectra unchanged. For a matrix $A$, let $(A^\top)^{\otimes k}$ act on $T$ by applying $A^\top$ to each of the $k$ indices, $[(A^\top)^{\otimes k}T]_{i_1\cdots i_k}=\sum_{j_1,\dots,j_k}A_{j_1i_1}\cdots A_{j_ki_k}T_{j_1\cdots j_k}$; this is how $\mD\phi^\top$ enters $\mD^k(u\circ\phi)$ by the chain rule. Then $|(A^\top)^{\otimes k}T|_F\le\norm A^k|T|_F$, because $(A^\top)^{\otimes k}$ is the product of $k$ operators, each acting as $A^\top$ on one index, and each such operator acts on the columns of a matrix unfolding of $T$, which does not increase the Frobenius norm by more than the factor $\norm{A}$.

\begin{theorem}[Essential spectral radius]\label{thm:ess}
Let $t>0$ and put
\[
\theta_t:=\sup_{x\in\mX}\frac{\norm{\mD\phi_t(x)}^s}{(\det\mD\phi_t(x))^{1/p}},\qquad
\rg\theta_t:=\sup_{x\in\mX}\frac{\norm{\Phi_t(x)}\,\norm{\mD\phi_t(x)}^s}{(\det\mD\phi_t(x))^{1/p}}.
\]
Then $\ress(K_t|_{W^{s,p}(\mX)})\le\liminf_n\theta_{nt}^{1/n}$ and $\ress(K_t|_{\rg W^{s,p}(\mX)})\le\liminf_n\rg\theta_{nt}^{1/n}$. Under \cref{ass:expstab},
\[
\ress(K_t|_{\rg W^{s,p}(\mX)})\le\exp\Big[\Big(\frac1p\sum_{i=1}^d\mu_i-(s+1)\mu_{\min}\Big)t\Big],
\]
and the same holds on $W^{s,p}(\mX)$ with $s+1$ replaced by $s$.
\end{theorem}
\begin{proof}
\emph{Lasota--Yorke inequality for the lift.} Let $g\in C^\infty(\overline\mX)^d$. By the Leibniz rule and Fa\`a di Bruno's formula, the top-order derivative of $L_tg=\Phi_t^\top(g\circ\phi_t)$ is
\[
\mD^s(L_tg)(x)=\Phi_t(x)^\top\big[(\mD\phi_t(x)^\top)^{\otimes s}\,\mD^sg(\phi_t(x))\big]+\sum_{k<s}\varpi_{t,k}(x)\big[\mD^kg(\phi_t(x))\big],
\]
where the coefficients $\varpi_{t,k}$ are bounded on $\overline\mX$; they involve derivatives of $\Phi_t$ and $\phi_t$ of order at most $s$, which exist by \cref{lem:flow_factor}. The substitution $y=\phi_t(x)$ in the $L^p$ norm, as in the proof of \cref{thm:bounded}, gives
\[
|L_tg|_{s,p}\le\rg\theta_t\,|g|_{s,p}+\beta_t\norm g_{s-1,p},\qquad
\norm{L_tg}_{s-1,p}\le\beta_t\norm g_{s-1,p},
\]
for some $\beta_t$, and hence $\norm{L_tg}_{s,p}\le\rg\theta_t\norm g_{s,p}+2\beta_t\norm g_{s-1,p}$. By density, this holds on $\cG$. The embedding $W^{s,p}(\mX)\hookrightarrow W^{s-1,p}(\mX)$ is compact (Rellich--Kondrachov), so $\alpha(L_t)\le2\rg\theta_t$ by Hennion's argument.

\emph{Passage to the quotient.} Let $\epsilon>0$. Every $u$ in the unit ball of $\rg W^{s,p}(\mX)$ is $\Pi g$ with $\norm g\le1+\epsilon$, and $K_t\Pi=\Pi L_t$ with $\norm\Pi\le1$. Hence a finite $\delta$-cover of $L_t((1+\epsilon)\text{ unit ball})$ is mapped to a finite $\delta$-cover of $K_t(\text{unit ball})$, and $\alpha(K_t)\le(1+\epsilon)\alpha(L_t)\le2(1+\epsilon)\rg\theta_t$. Since $K_t^n=K_{nt}$, the same bound holds for $K_t^n$ with $\rg\theta_{nt}$, and Nussbaum's formula gives $\ress(K_t)\le\liminf_n\rg\theta_{nt}^{1/n}$. The argument for $W^{s,p}(\mX)$ is the same without the factor $\Phi_t$ and without the quotient.

\emph{Asymptotics.} Under \cref{ass:expstab}, \cref{lem:exp_rates} gives $\rg\theta_{nt}\le c_\varepsilon^{s+1+1/p}\exp[(-(s+1)(\mu_{\min}-\varepsilon)+\frac1p\sum_i\mu_i)nt]$. Taking $n$-th roots and letting $\varepsilon\to0$ completes the proof.
\end{proof}

The three factors in $\rg\theta_t$ have a transparent meaning: one contraction from the linear factor in $\Pi$, $s$ contractions from $s$ derivatives (each at the slowest rate in the long run), and the volume compression $(\det\mD\phi_t)^{-1/p}$, which inflates $L^p$ norms and involves \emph{all} rates. For a linear system, $\rg\theta_t=\norm{\mr e^{Jt}}^{s+1}\mr e^{-t\tr J/p}$, and \cref{thm:ess} recovers the corresponding result for $\dot x=Jx$. The bound is sharp: for $d=1$, $J=-\mu$, and $\mX=(-1,1)$, the function $|x|^a=x\cdot\operatorname{sgn}(x)|x|^{a-1}$ with $a\in\mC\setminus\mathbb Z$ lies in $\rg W^{s,p}(\mX)$ if and only if $\operatorname{Re}a>s+1-1/p$, and it is an eigenfunction of $K_t$ with eigenvalue $\mr e^{-a\mu t}$. These eigenvalues fill the punctured disk of radius $\mr e^{-(s+1-1/p)\mu t}$, which therefore belongs to the essential spectrum, so equality holds in \cref{thm:ess}.

The bound of \cref{thm:ess} on $W^{s,p}(\mX)$ is attained by a limit that can be computed from $J$ alone. This rate serves as the certification threshold in \Cref{sec:spec_approx}.

\begin{lemma}\label{lem:rstar}
Under \cref{ass:expstab}, the limit $r_*(t):=\lim_{n\to\infty}\theta_{nt}^{1/n}$ exists, and
\[
r_*(t)=\exp\Big[\Big(\frac1p\sum_{i=1}^d\mu_i-s\mu_{\min}\Big)t\Big].
\]
\end{lemma}
\begin{proof}
By the chain rule, $\mD\phi_{(n+m)t}(x)=\mD\phi_{nt}(\phi_{mt}(x))\,\mD\phi_{mt}(x)$ with $\phi_{mt}(x)\in\mX$, and the determinant is multiplicative. Hence $\theta_{(n+m)t}\le\theta_{nt}\theta_{mt}$, and Fekete's lemma gives $\lim_n\theta_{nt}^{1/n}=\inf_n\theta_{nt}^{1/n}$. The upper bound is the last step of the proof of \cref{thm:ess}. For the lower bound, take $x=0$: then $\theta_{nt}\ge\norm{\mr e^{Jnt}}^s\mr e^{-nt\tr J/p}$, and $\norm{\mr e^{Jnt}}^{1/n}\to\mr e^{-\mu_{\min}t}$ by Gelfand's formula, while $-\tr J=\sum_i\mu_i$.
\end{proof}

Combining \cref{thm:eigen,thm:ess} with \cref{eq:r_split} gives the spectrum--stability relation, which corrects the corresponding statement in \cite{tang2025l4dc}.

\begin{corollary}[Spectrum and stability]\label{cor:spec_stab}
Under \cref{ass:expstab}, for every $t>0$,
\[
\mr e^{-\mu_{\min}t}\le r(K_t|_{\rg W^{s,p}(\mX)})\le\max\Big\{\mr e^{-\mu_{\min}t},\ \exp\Big[\Big(\frac1p\sum_{i=1}^d\mu_i-(s+1)\mu_{\min}\Big)t\Big]\Big\}.
\]
In particular, $r(K_t)=\mr e^{-\mu_{\min}t}$ if $\sum_i\mu_i\le ps\,\mu_{\min}$, and $r(K_t)<1$ if $\sum_i\mu_i<p(s+1)\mu_{\min}$. Conversely, if $J$ has an eigenvalue with nonnegative real part, then $r(K_t)\ge1$.
\end{corollary}

The condition $\sum_i\mu_i\le ps\,\mu_{\min}$ is an \emph{anisotropy condition}: it holds automatically when all rates are equal, since then it reads $d/p\le s$, and it fails for stiff systems unless $ps$ is large. This is where the Banach setting pays off. In the Hilbert case $p=2$, it requires $s\ge\sum_i\mu_i/(2\mu_{\min})$, i.e., smoothness growing with the stiffness ratio, which in turn requires a smoother vector field by \cref{thm:bounded}. With $p\ge\max\{d+1,\sum_i\mu_i/\mu_{\min}\}$, the condition holds with $s=1$, so that the spectral radius on $\rg W^{1,p}(\mX)$ equals the decay rate of the linearization for \emph{every} exponentially stable equilibrium, under the mild smoothness assumption $f|_{\overline\mX}\in\rg C^1(\overline\mX)^d$.

\begin{figure}[tbhp]
\centering
\includegraphics[width=\textwidth]{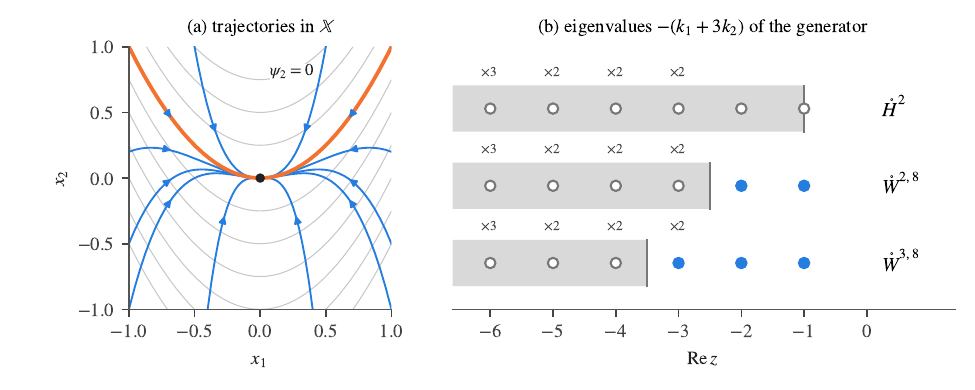}
\caption{The system of \cref{ex:S1}. (a) Trajectories (blue) and the level sets of the eigenfunction $\psi_2=x_2-x_1^2$ (gray); trajectories approach the origin along the slow manifold $\psi_2=0$ (orange). (b) Generator eigenvalues $-(k_1+3k_2)$ with their multiplicities. The shaded half-lines $\operatorname{Re}z\le4/p-s-1$ contain the essential spectrum; eigenvalues to the right of them (filled) are isolated.}\label{fig:S1}
\end{figure}

\begin{example}[A nonlinear system with explicit eigenfunctions]\label{ex:S1}
Consider $\dot x_1=-x_1$, $\dot x_2=-3x_2+x_1^2$ on $\mX=(-1,1)^2$. The domain is forward invariant, since $|x_2(t)|\le\mr e^{-3t}+\mr e^{-2t}-\mr e^{-3t}<1$, and $f=F(x)x$ with $F=\big[\begin{smallmatrix}-1&0\\x_1&-3\end{smallmatrix}\big]$, so \cref{thm:bounded,thm:c0} apply for every $s$ and $p$ with $s>2/p$. The flow is
\[
\phi_t(x)=\big(\mr e^{-t}x_1,\ \mr e^{-3t}x_2+(\mr e^{-2t}-\mr e^{-3t})x_1^2\big).
\]
The functions $\psi_1(x)=x_1$ and $\psi_2(x)=x_2-x_1^2$ satisfy $\psi_i\circ\phi_t=\mr e^{\lambda_it}\psi_i$ with $\lambda_1=-1$ and $\lambda_2=-3$, the eigenvalues of $J$. Hence $\psi^k:=\psi_1^{k_1}\psi_2^{k_2}$, $k\in\mathbb N_0^2\setminus\{0\}$, are eigenfunctions with eigenvalues $\mr e^{-(k_1+3k_2)t}$. They are polynomials vanishing at the origin, so they lie in $\rg W^{s,p}(\mX)$ by \cref{rem:Cring}. In agreement with \cref{thm:eigen}, these eigenvalues are bounded by $\mr e^{-\mu_{\min}t}=\mr e^{-t}$, and they include $\mr e^{\lambda_it}$.

Here $\mu=(1,3)$ and $\sum_i\mu_i=4$, so \cref{thm:ess} gives $\ress(K_t)\le\exp[(4/p-s-1)t]$. The lattice points $\mr e^{-(k_1+3k_2)t}$ with $k_1+3k_2<s+1-4/p$ are therefore isolated eigenvalues of finite multiplicity. The number of such eigenvalues grows with $s$ and with $p$:
\begin{itemize}
\item on $\rg H^2(\mX)$ ($s=p=2$), the essential bound equals $\mr e^{-t}$;
\item on $\rg W^{2,8}(\mX)$, the eigenvalues $\mr e^{-t}$ and $\mr e^{-2t}$ are isolated;
\item on $\rg W^{3,8}(\mX)$, in addition, $\mr e^{-3t}$ is isolated, with the two eigenfunctions $\psi_1^3$ and $\psi_2$.
\end{itemize}
The anisotropy condition of \cref{cor:spec_stab} reads $4\le ps$. It holds on $\rg H^2(\mX)$, and on $\rg W^{1,p}(\mX)$ for every $p\ge4$. In these cases $r(K_t)=\mr e^{-t}$, and by \cref{thm:generator}, $\norm{K_t}\le c\,\mr e^{-(1-\varepsilon)t}$. For the generator, $\sigma_p(\rg A)\supseteq\{-(k_1+3k_2)\}$, and by \Cref{sec:generator}, the Yosida approximation $\rg A_\lambda$ has the eigenvalues $-\lambda(k_1+3k_2)/(\lambda+k_1+3k_2)$. \Cref{fig:S1} shows the trajectories and the slow manifold $\psi_2=0$, along which they approach the origin, together with the generator eigenvalues and the essential growth bound $4/p-s-1$ on the three spaces above. The numerical illustrations in \Cref{sec:learn_numerics} use this system.
\end{example}

\begin{example}[A repelling equilibrium]\label{ex:repel}
Let $d=1$, $\mX=(-1,1)$, and $f(x)=xF(x)$ with $F(x)=\exp(1-1/(1-x^2))$ for $|x|<1$ and $F(x)=0$ otherwise. Then $F\in C^\infty(\mR)$ is even and decreasing in $|x|$, with $0<F\le1$ on $\mX$ and $F(0)=1$. Hence $J=1$, and the origin is repelling, whereas $\pm1$ are equilibria at which $f$ vanishes together with all its derivatives. Every trajectory starting in $\mX\setminus\{0\}$ converges to $\pm1$ as $t\to\infty$ and to $0$ as $t\to-\infty$. Since $\mX$ is invariant under the flow in both time directions, \cref{thm:bounded} applies to $f$ and to $-f$, so that $K_t$ is bounded and invertible on $\rg W^{s,p}(\mX)$ for all $t\in\mR$, with $K_t^{-1}=K_{-t}$. \Cref{ass:expstab} fails. Fix $t>0$, $1<p<\infty$, and an integer $s\ge1$. We show that, on $\rg W^{s,p}(\mX)$,
\begin{enumerate}[label=(\roman*)]
\item\label{it:rep_nopoint} $K_t$ has no eigenvalues;
\item\label{it:rep_radius} $r(K_t)=\ress(K_t)=\mr e^{(s+1-1/p)t}$, which exceeds the growth rate $\mr e^{t}$ of the linearization;
\item\label{it:rep_annulus} $\sigma(K_t)\subseteq\{\lambda\in\mC:1\le|\lambda|\le\mr e^{(s+1-1/p)t}\}$, and $1\in\sigma(K_t)$;
\item\label{it:rep_dual} $\mr e^{kt}$, $k=1,\dots,s$, are eigenvalues of $K_t'$ and hence lie in $\sigma(K_t)$.
\end{enumerate}
Thus the instability is visible in the spectrum, as \cref{thm:eigen}\ref{it:eig_lower} predicts, but not through eigenvalues. The linear rates $\mr e^{kt}$ belong to the residual spectrum, the spectral radius is essential, and the inner circle $|\lambda|=1$ is produced by the flat equilibria $\pm1$, near which the flow is arbitrarily slow.

The proofs use two facts. For $d=1$, $\Pi g=xg$ is injective, so that $\norm{u}_{\rg W^{s,p}}=\norm{u/x}_{W^{s,p}}$. For $x\neq0$, $\Phi_t(x)=\phi_t(x)/x$ and $\mD\phi_t(x)=f(\phi_t(x))/f(x)=\Phi_t(x)F(\phi_t(x))/F(x)$. Since $\frac{\mr d}{\mr dt}\log|\phi_t(x)|=F(\phi_t(x))\in(0,1]$, we have $|\phi_t(x)|\ge|x|$, hence $F(\phi_t(x))\le F(x)$ and $0<\mD\phi_t(x)\le\Phi_t(x)\le\mr e^t$.

\ref{it:rep_nopoint} Let $K_t\varphi=\lambda\varphi$ with $\varphi(x)\neq0$ for some $x\in\mX\setminus\{0\}$. Since $\varphi$ is bounded, $|\lambda|^n|\varphi(x)|=|\varphi(\phi_{nt}(x))|$ gives $|\lambda|\le1$. Backward in time, $|\phi_{-\tau}(x)|$ decreases and
\[
\frac{\mr d}{\mr d\tau}|\phi_{-\tau}(x)|=-F(\phi_{-\tau}(x))\,|\phi_{-\tau}(x)|\le-F(x)\,|\phi_{-\tau}(x)|,
\]
so that, by \cref{prop:ep_basic}\ref{it:ep_sect},
\[
|\phi_{-nt}(x)|\le\mr e^{-F(x)nt}|x|,\qquad
|\lambda|^{-n}|\varphi(x)|=|\varphi(\phi_{-nt}(x))|\le c\,\mr e^{-F(x)nt}.
\]
Hence $|\lambda|\ge\mr e^{F(x)t}>1$, a contradiction.

\ref{it:rep_radius} The first part of \cref{thm:ess} does not use \cref{ass:expstab}. Here
\[
\rg\theta_t=\sup_{x\in\mX}\Phi_t(x)\,\mD\phi_t(x)^{s-1/p}\le\mr e^{(s+1-1/p)t},
\]
so $\ress(K_t)\le\mr e^{(s+1-1/p)t}$, and $r(K_t)\le\ress(K_t)$ by \ref{it:rep_nopoint} and \cref{eq:r_split}. For the reverse inequality, let $0\neq g\in C_c^\infty((1,2))$, $u_\delta(x):=xg(x/\delta)$, and $n\ge1$. Since $F(x)=1+O(x^2)$, the rescaled maps $y\mapsto\phi_{nt}(\delta y)/\delta$ and $y\mapsto\Phi_{nt}(\delta y)$ converge to $y\mapsto\mr e^{nt}y$ and to $\mr e^{nt}$ in $C^s$ on compact sets as $\delta\to0$. Since $K_{nt}u_\delta(x)=x\Phi_{nt}(x)g(\phi_{nt}(x)/\delta)$ and $\norm{g(\cdot/\delta)}_{W^{s,p}}=\delta^{1/p-s}(|g|_{W^{s,p}}+o(1))$,
\[
\lim_{\delta\to0}\frac{\norm{K_{nt}u_\delta}_{\rg W^{s,p}}}{\norm{u_\delta}_{\rg W^{s,p}}}=\mr e^{nt}\,\frac{|g(\mr e^{nt}\cdot)|_{W^{s,p}}}{|g|_{W^{s,p}}}=\mr e^{(s+1-1/p)nt}.
\]
Hence $\norm{K_t^n}\ge\mr e^{(s+1-1/p)nt}$ and $r(K_t)\ge\mr e^{(s+1-1/p)t}$.

\ref{it:rep_annulus} The operator $K_{-t}$ is the Koopman operator of $-f$. It has no eigenvalues by \ref{it:rep_nopoint}, and $\rg\theta_{-\tau}=\sup_x\Phi_{-\tau}(x)\mD\phi_{-\tau}(x)^{s-1/p}$, with $\Phi_{-\tau}\le1$ and $\mD\phi_{-\tau}(x)=f(\phi_{-\tau}(x))/f(x)$. A trajectory needs a time of order $\eta/f$ to cross an interval of length $\eta$ near $\pm1$ on which $f$ varies by a bounded factor. An elementary estimate of $\int\mr d\xi/f(\xi)$ therefore gives $\sup_x\mD\phi_{-\tau}(x)\le c(1+\tau)^2$. Thus $\rg\theta_{-nt}^{1/n}\to1$, $\ress(K_{-t})\le1$, and $r(K_{-t})\le1$, i.e., $\sigma(K_t)\cap\{|\lambda|<1\}=\emptyset$. To show $1\in\sigma(K_t)$, let $u_\delta(x):=g((1-x)/\delta)$ with $g$ as above. Then $\norm{u_\delta}_{\rg W^{s,p}}\ge c\,\delta^{1/p-s}$. Since $f$ is flat at $1$, $\norm{\phi_t-\mathrm{id}}_{C^s([1-2\delta,1])}\le c_N\delta^N$ for every $N$, so $\norm{K_tu_\delta-u_\delta}_{\rg W^{s,p}}\le c_N\delta^{N-s-1+1/p}$, and $1$ is an approximate eigenvalue.

\ref{it:rep_dual} For $u=xg$, the functional $\ell_k(u):=u^{(k)}(0)/k!=g^{(k-1)}(0)/(k-1)!$ is continuous for $k\le s$, since $W^{s,p}(\mX)\hookrightarrow C^{s-1}(\overline\mX)$. By the chain rule and $\phi_t(0)=0$, $\ell_k(K_tu)=\sum_{j\le k}c_{kj}\ell_j(u)$ with $c_{kk}=\phi_t'(0)^k=\mr e^{kt}$. Hence $\operatorname{span}\{\ell_1,\dots,\ell_s\}$ is invariant under $K_t'$, which acts on it by a triangular matrix with diagonal entries $\mr e^{t},\dots,\mr e^{st}$.

Since \cref{ass:margin} fails, \cref{thm:data} does not apply. \Cref{sec:spec_numerics} shows that both estimators of \Cref{sec:spec_approx} return eigenvalues in the closed unit disk, outside the spectrum of $K_t$, whereas the prediction bounds of \Cref{sec:learning}, which do not require stability, remain valid; see \cref{fig:repel}.
\end{example}

\subsection{Discrete-time Koopman operators and the generator}\label{sec:generator}
By \cref{thm:c0}, $\{K_t\}_{t\ge0}$ is a $C_0$-semigroup on $\rg W^{s,p}(\mX)$; let $\rg A$ be its generator, $\omega_0$ its growth bound, $s(\rg A):=\sup\operatorname{Re}\sigma(\rg A)$ its spectral bound, and $\omega_{\mr{ess}}:=\lim_{t\to\infty}t^{-1}\log\ress(K_t)$ its essential growth bound, so that $\ress(K_t)=\mr e^{t\omega_{\mr{ess}}}$ \cite[Ch.~IV]{engel2000}. The following general facts hold for $C_0$-semigroups \cite[Ch.~IV]{engel2000}: the spectral inclusion $\mr e^{t\sigma(\rg A)}\subseteq\sigma(K_t)$; the spectral mapping theorem for the point spectrum, $\sigma_p(K_t)\setminus\{0\}=\mr e^{t\sigma_p(\rg A)}$; $\omega_0=\max\{\omega_{\mr{ess}},s(\rg A)\}$; and, for every $\omega>\omega_{\mr{ess}}$, $\sigma(\rg A)\cap\{\operatorname{Re}z\ge\omega\}$ consists of finitely many eigenvalues of finite algebraic multiplicity.

\begin{theorem}[Generator]\label{thm:generator}
\begin{enumerate}[label=(\alph*)]
\item\label{it:gen_J} $\sigma(J)\subseteq\sigma(\rg A)$; indeed, $\rg A'\ell_v=\ell_{Jv}$ for the functionals of \cref{thm:eigen}\ref{it:eig_lower}.
\item\label{it:gen_ess} Under \cref{ass:expstab}, $\omega_{\mr{ess}}\le\frac1p\sum_i\mu_i-(s+1)\mu_{\min}$, and every eigenvalue $z$ of $\rg A$ satisfies $\operatorname{Re}z\le-\mu_{\min}$.
\item\label{it:gen_decay} Under \cref{ass:expstab} and $\sum_i\mu_i\le ps\,\mu_{\min}$, $\omega_0=-\mu_{\min}$: for every $\varepsilon>0$ there is $c$ with $\norm{K_t}_{\rg W^{s,p}}\le c\,\mr e^{-(\mu_{\min}-\varepsilon)t}$ for all $t\ge0$. Under the weaker condition $\sum_i\mu_i<p(s+1)\mu_{\min}$, $\omega_0<0$.
\end{enumerate}
\end{theorem}
\begin{proof}
\ref{it:gen_J} Differentiating $\ell_v(K_tu)=\ell_{\mr e^{Jt}v}(u)$ at $t=0$ for $u\in\mathcal D(\rg A)$ gives $\ell_v(\rg Au)=\ell_{Jv}(u)$. Hence $\operatorname{span}\{\ell_{e_k}\}$ is invariant under $\rg A'$, which acts on it as $J$, and eigenvalues of $\rg A'$ lie in $\sigma(\rg A')=\sigma(\rg A)$.
\ref{it:gen_ess} The first claim is \cref{thm:ess}. If $\rg A\varphi=z\varphi$, then $K_t\varphi=\mr e^{tz}\varphi$, and \cref{thm:eigen}\ref{it:eig_upper} gives $\mr e^{t\operatorname{Re}z}\le\mr e^{-\mu_{\min}t}$.
\ref{it:gen_decay} By \ref{it:gen_ess}, $\omega_{\mr{ess}}\le-\mu_{\min}$, and the spectrum of $\rg A$ in $\{\operatorname{Re}z>\omega_{\mr{ess}}\}$ consists of eigenvalues, with real parts at most $-\mu_{\min}$; hence $s(\rg A)\le-\mu_{\min}$ or the spectrum there is empty, and $\omega_0\le-\mu_{\min}$. The reverse inequality follows from \ref{it:gen_J}. Under the weaker condition, $\omega_{\mr{ess}}<0$ and $s(\rg A)\le\max\{\omega_{\mr{ess}},-\mu_{\min}\}<0$.
\end{proof}

\Cref{thm:generator}\ref{it:gen_decay} characterizes exponential stability by the Koopman semigroup: under the anisotropy condition, $K_t$ decays on $\rg W^{s,p}(\mX)$ exactly at the rate of the linearization. The conditions in \cref{cor:spec_stab,thm:generator} do not depend on $t$, so the spectral picture of the discrete-time operator $K_{\Delta t}$ is the same for every sampling time. Outside the disk of radius $\mr e^{\omega_{\mr{ess}}\Delta t}$, the spectrum of $K_{\Delta t}$ consists of the isolated eigenvalues $\mr e^{\Delta t z}$, $z\in\sigma_p(\rg A)$, by the spectral mapping theorem for the point spectrum. The generator eigenvalues are recovered from them up to the aliasing $z\mapsto z+2\pi\mr ik/\Delta t$, which a small sampling time resolves. For the Yosida approximation of \Cref{sec:learn_ct}, the spectral mapping theorem for the resolvent gives $\sigma(R_\lambda)\setminus\{0\}=(\lambda-\sigma(\rg A))^{-1}$, hence $\sigma(\rg A_\lambda)=\{\lambda z/(\lambda-z):z\in\sigma(\rg A)\}$, which converges to $\sigma(\rg A)$ pointwise as $\lambda\to\infty$. In particular, the eigenvalues $\lambda_i$ of $J$ appear in $\sigma(\rg A_\lambda)$ as $\lambda\lambda_i/(\lambda-\lambda_i)$.

\section{Spectral approximation by data-driven estimators}\label{sec:spec_approx}
The estimators of \Cref{sec:learning} have finite rank, so their nonzero spectra are eigenvalues of matrices.

\begin{proposition}\label{prop:kedmd_matrix}
Under the assumptions of \cref{rem:gram_pd}, $\lambda\neq0$ is an eigenvalue of $\hat K$ in \cref{eq:kedmd} if and only if it is an eigenvalue of $\hat M:=(\rg G+n\gamma I)^{-1}\rg G_{\tilde YX}\in\mR^{n\times n}$, where $\rg G_{\tilde YX}:=[\rg\kappa(\tilde y_i,x_j)]_{i,j=1}^n$, and the corresponding eigenfunctions are $\sum_jv_j\rg\kappa_{x_j}$ with $\hat Mv=\lambda v$. Similarly, the nonzero eigenvalues of the estimator $\hat K_*$ in \cref{eq:opt_weights}, as an operator on $C(\overline\mX)$, are those of $[w_j(\tilde y_i)]_{i,j=1}^n$.
\end{proposition}
\begin{proof}
Each estimator is a product $UB$ with $B=S_n^{\tilde Y}$ and a linear map $U$ from $\mR^n$ into $\rg\cH$ or $C(\overline\mX)$, and the nonzero eigenvalues of $UB$ coincide, with multiplicities, with those of $B\,U$. For \cref{eq:kedmd}, $Uz=\sum_j[(\rg G+n\gamma I)^{-1}z]_j\rg\kappa_{x_j}$ and $S_n^{\tilde Y}U=\rg G_{\tilde YX}(\rg G+n\gamma I)^{-1}$, which is similar to $\hat M$; for $\hat K_*$, $Uv=\sum_iv_iw_i(\cdot)$ and $S_n^{\tilde Y}U=[w_j(\tilde y_i)]$.
\end{proof}

Whether these eigenvalues approximate those of $K=K_{\Delta t}$ is a separate question from the prediction guarantees of \Cref{sec:learning}. Those guarantees give convergence only from $\rg\cF$ to $L^\infty(\mX)$, not in the operator norm of $\rg\cF$, and finite-rank approximations of a non-compact operator generally produce spurious eigenvalues \cite{colbrook2024}. By \cref{thm:eigen,thm:ess}, only the eigenvalues of $K$ outside the disk of radius $\ress(K)$ are isolated, and the example after \cref{thm:ess} shows that the disk itself is filled with spectrum. The natural tool for eigenvalues outside such a disk is the perturbation theory of Keller and Liverani \cite{keller1999}. It requires a Lasota--Yorke inequality that holds \emph{uniformly} for the approximating operators. In the noise-free case, both estimators above have the form $\hat K=I_nK$, with a reconstruction operator $(I_nu)(x)=\sum_i\omega_i(x)u(x_i)$, because $(Kh)(x_i)=h(y_i)$. A uniform Lasota--Yorke inequality for $I_nK$ would require $I_n$ to be contractive in the top-order seminorm, up to a weak-norm term. Interpolation and regression operators do not have this property; already their Lebesgue constants $\norm{I_n}_{L^\infty\to L^\infty}$ exceed $1$. The spectra of kernel EDMD and of $\hat K_*$ therefore come without guarantees.

This section shows that the obstruction disappears if $K$ is first \emph{compactified} by a Markov smoothing operator. This is in the spirit of the compactification of Koopman generators on $L^2(\mu)$ by Giannakis and Valva \cite{giannakis2024}, and of the noisy perturbations of transfer operators by Blank, Keller, and Liverani \cite{blank2002}.
\begin{itemize}
\item \Cref{sec:compact} shows that the compactified operator is the Koopman operator of a randomly perturbed system, and that its Markov property gives a uniform Lasota--Yorke inequality.
\item \Cref{sec:spec_conv} uses the Keller--Liverani theory to prove spectral convergence as the smoothing scale vanishes, and it discretizes the compactified operator by quadrature to obtain a consistent data-driven estimator.
\item \Cref{sec:spec_numerics} compares this estimator with kernel EDMD.
\end{itemize}
The random perturbation moves the equilibrium. We therefore work in
\[
\bW^{s,p}(\mX):=\{u\in W^{s,p}(\mX):u(0)=0\},
\]
and transfer the results to $\rg W^{s,p}(\mX)$ at the end (\cref{cor:ring}). The case $p=2$ covers $\rg H^s(\mX)$.

\subsection{Compactification}\label{sec:compact}
Throughout this section, $1<p<\infty$, $s\ge1$ is an integer with $s>d/p$, $\Delta t>0$ is the sampling time, $\phi:=\phi_{\Delta t}$, and $K:=K_{\Delta t}$.

\begin{assumption}\label{ass:margin}
\Cref{ass:sys,ass:star,ass:expstab} hold, $f\in C^s(\mbb O;\mR^d)$, and $f|_{\overline\mX}\in\rg C^s(\overline\mX)^d$. Moreover, $\mX$ is forward invariant \emph{with a margin}: there is $\zeta_0>0$ such that the set $\mX_+:=\mX+\zeta_0\mbb B$ satisfies $\overline{\mX_+}\subseteq\mbb O$, $\phi$ is defined and $C^s$ on $\overline{\mX_+}$, and
\[
\phi(\mX_+)+\zeta_0\mbb B\subseteq\mX .
\]
\end{assumption}

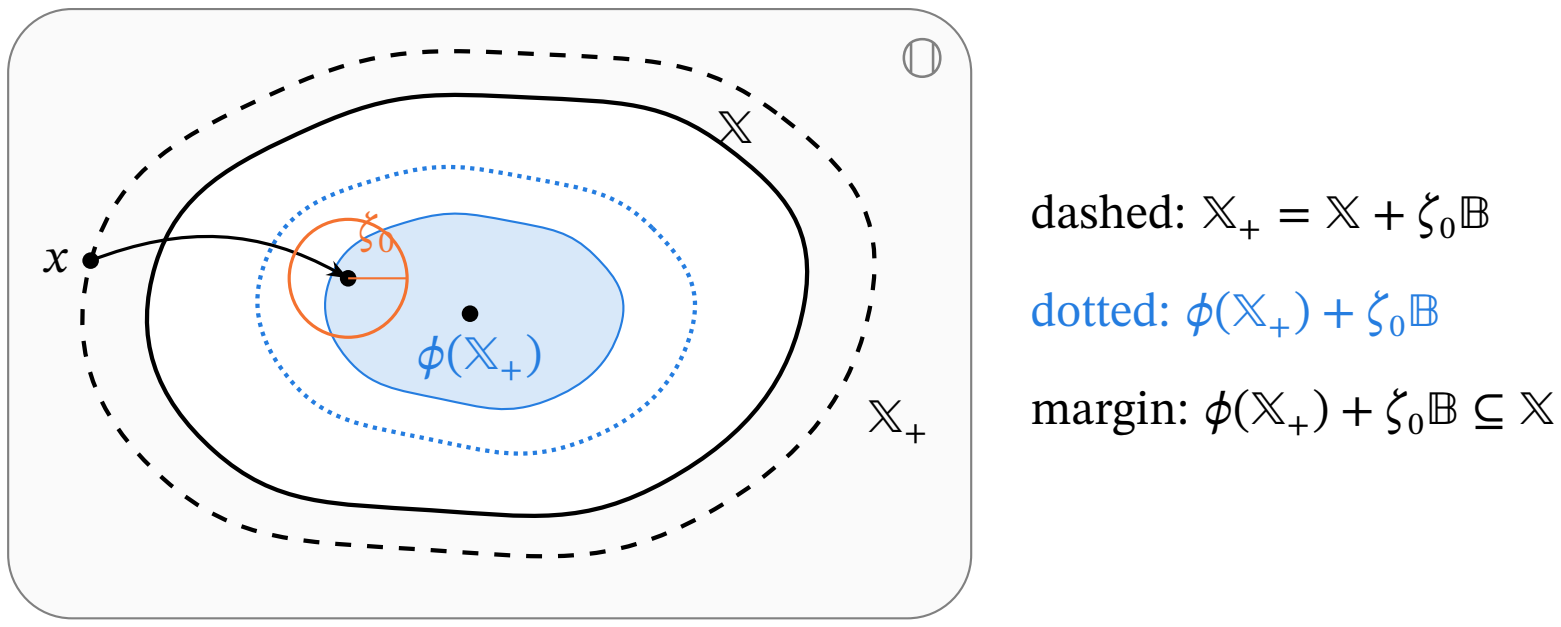
\begin{figure}[tbhp]
\centering
\begin{tikzpicture}[scale=1.3]
\draw[rounded corners=12pt,fill=gray!4,draw=gray] (-2.35,-1.55) rectangle (2.55,1.55);
\node[gray] at (2.3,1.3) {$\mbb O$};
\begin{scope}[scale=1.2]\draw[dashed,thick] plot[smooth cycle,tension=0.8] coordinates {\blob};\end{scope}
\draw[thick,fill=white] plot[smooth cycle,tension=0.8] coordinates {\blob};
\begin{scope}[scale=0.66,rotate=-8]\draw[densely dotted,thick,figA] plot[smooth cycle,tension=0.8] coordinates {\blob};\end{scope}
\begin{scope}[scale=0.45,rotate=-8]\draw[figA,fill=figA!18] plot[smooth cycle,tension=0.8] coordinates {\blob};\end{scope}
\fill (0,0) circle (1.2pt);
\node[font=\footnotesize] at (1.35,0.95) {$\mX$};
\node[font=\footnotesize] at (2.18,-0.55) {$\mX_+$};
\node[font=\footnotesize,figA] at (0.05,-0.22) {$\phi(\mX_+)$};
\coordinate (x) at (-1.93,0.27);
\coordinate (y) at (-0.62,0.18);
\fill (x) circle (1.2pt) node[left,font=\footnotesize] {$x$};
\draw[-{Stealth[length=4pt]},semithick] (x) to[bend left=25] (y);
\draw[figB,semithick] (y) circle (0.3);
\fill (y) circle (1.2pt);
\draw[figB] (y) -- ++(0.3,0);
\node[figB,font=\scriptsize] at (-0.47,0.42) {$\zeta_0$};
\node[align=left,font=\footnotesize,anchor=west] at (2.75,0.5) {dashed: $\mX_+=\mX+\zeta_0\mbb B$};
\node[align=left,font=\footnotesize,anchor=west,figA] at (2.75,0) {dotted: $\phi(\mX_+)+\zeta_0\mbb B$};
\node[align=left,font=\footnotesize,anchor=west] at (2.75,-0.5) {margin: $\phi(\mX_+)+\zeta_0\mbb B\subseteq\mX$};
\end{tikzpicture}
\caption{Illustration of the margin condition in \cref{ass:margin}. A point $x$ of the enlarged set $\mX_+$ is mapped by $\phi$ into $\phi(\mX_+)$, and the ball of radius $\zeta_0$ around its image (orange) stays inside $\mX$. Hence a random perturbation of size at most $\zeta\le\zeta_1$ before and after $\phi$ never leaves $\mX$.}\label{fig:margin}
\end{figure}

\Cref{fig:margin} illustrates the margin condition. For instance, a sublevel set $\mX=\{x:x^\top Px<1\}$ of a strict quadratic Lyapunov function satisfies $\phi(\overline\mX)\subseteq\mX$, and then the margin condition holds for small $\zeta_0$ by compactness. We write $l_\phi$ for a Lipschitz constant of $\phi$ on $\overline{\mX_+}$, $c_\phi:=\max_{\overline{\mX_+}}\norm{\mD\phi}$, and $j_\phi:=\min_{\overline{\mX_+}}\det\mD\phi>0$.

We use two norms on $W^{s,p}(\mX)$. The \emph{strong} norm is
\[
\norm u_{\mr s}:=|u|_{s,p}+\norm u_{C(\overline\mX)},
\]
with the seminorm $|\cdot|_{s,p}$ of the proof of \cref{thm:ess}. It is equivalent to $\norm\cdot_{s,p}$ by Ehrling's lemma and the embedding $W^{s,p}(\mX)\hookrightarrow C(\overline\mX)$. The \emph{weak} norm is $\norm u_{\mr w}:=\norm u_{C(\overline\mX)}$. Since $s>d/p$, the unit ball of $W^{s,p}(\mX)$ is relatively compact in $C(\overline\mX)$. For an operator $T$ we write
\[
\tn T:=\sup\{\norm{Tu}_{\mr w}:\norm u_{\mr s}\le1\}.
\]
The sets $\mX_+$, $\mX+\zeta\mbb B$, and $\mX$ are nested, and the operators below act between functions on these sets.

\begin{definition}\label{def:compact}
Let $\rho\in C_c^\infty(\mbb B_1(0))$ be even and nonnegative with $\int\rho=1$. For $\zeta>0$, let $\rho_\zeta:=\zeta^{-d}\rho(\cdot/\zeta)$ and $Z_\zeta v:=\rho_\zeta*v$. For $0<\zeta\le\zeta_1:=\zeta_0/(l_\phi+2)$, the \emph{compactified Koopman operator} is
\begin{equation}\label{eq:Pzeta}
(P_\zeta u)(x):=\mE\,u\big(\phi(x+\zeta\upsilon)+\zeta\upsilon'\big)
=\int\!\!\int\rho_\zeta(x-y)\,\rho_\zeta(\phi(y)-z)\,u(z)\,\mr dz\,\mr dy,
\end{equation}
i.e., $P_\zeta=Z_\zeta KZ_\zeta$. Here $\upsilon,\upsilon'$ are independent random vectors with density $\rho$. With the projection $Qu:=u-u(0)\mathbf 1$ of $W^{s,p}(\mX)$ onto $\bW^{s,p}(\mX)$ along the constants, the \emph{deflated} operators on $\bW^{s,p}(\mX)$ are
\[
T_\zeta:=QP_\zeta|_{\bW^{s,p}(\mX)}\quad(0<\zeta\le\zeta_1),\qquad T_0:=K|_{\bW^{s,p}(\mX)} .
\]
\end{definition}

\Cref{ass:margin} ensures that the random map $\tilde\phi(x):=\phi(x+\zeta\upsilon)+\zeta\upsilon'$ maps $\overline\mX$ into $\mX$. Thus $P_\zeta$ is the Koopman operator of the randomly perturbed system $x\mapsto\tilde\phi(x)$; it needs no extension of $u$ beyond $\mX$, and it is a Markov operator, $P_\zeta\mathbf 1=\mathbf 1$. The map $\tilde\phi$ is injective for each realization, being a translation followed by $\phi$ and another translation. Its derivatives up to order $s$ are bounded uniformly in $\zeta$ and in the realization. The $\bar n$-th power is $P_\zeta^{\bar n}u(x)=\mE\,u(\tilde\phi^{\bar n}(x))$, where $\tilde\phi^{\bar n}$ is the composition of $\bar n$ independent copies of $\tilde\phi$.

The space $\bW^{s,p}(\mX)$ is $K$-invariant since $\phi(0)=0$, and $QK=K$ on it. Moreover, $|Qu|_{s,p}=|u|_{s,p}$ and $\norm{Qu}_{\mr w}\le2\norm u_{\mr w}$. Since $P_\zeta\mathbf 1=\mathbf 1$ and $Q\mathbf 1=0$,
\begin{equation}\label{eq:Tpower}
T_\zeta^n=QP_\zeta^n|_{\bW^{s,p}(\mX)},\qquad n\ge1 .
\end{equation}

\begin{lemma}\label{lem:compact}
Let \cref{ass:margin} hold.
\begin{enumerate}[label=(\alph*)]
\item\label{it:cpt_cpt} For $0<\zeta\le\zeta_1$ and every $m$, $P_\zeta$ is bounded from $L^1(\mX)$ into $C^m(\overline\mX)$. In particular, $P_\zeta$ is compact on $W^{s,p}(\mX)$, and $T_\zeta$ is compact on $\bW^{s,p}(\mX)$.
\item\label{it:cpt_weak} $\norm{P_\zeta^nu}_{\mr w}\le\norm u_{\mr w}$ and $\norm{T_\zeta^nu}_{\mr w}\le2\norm u_{\mr w}$ for all $n$.
\item\label{it:cpt_close} Let $\varsigma:=\min\{1,s-d/p\}$ if $s-d/p\neq1$, and let $\varsigma<1$ be arbitrary otherwise. Then $\tn{P_\zeta-K}\le c\,\zeta^\varsigma$ and $\tn{T_\zeta-T_0}\le2c\,\zeta^\varsigma$.
\end{enumerate}
\end{lemma}
\begin{proof}
\ref{it:cpt_cpt} In $(P_\zeta u)(x)=\int\rho_\zeta(x-y)(Z_\zeta u)(\phi(y))\,\mr dy$, all derivatives with respect to $x$ fall on $\rho_\zeta(x-\cdot)$. Hence
\[
|\partial^\beta P_\zeta u(x)|\le|\mbb B_\zeta|\,\norm{\partial^\beta\rho_\zeta}_\infty\norm{\rho_\zeta}_\infty\norm u_{L^1(\mX)} .
\]
Compactness follows from $C^{s+1}(\overline\mX)\hookrightarrow W^{s,p}(\mX)$ compactly and $W^{s,p}(\mX)\hookrightarrow L^1(\mX)$.

\ref{it:cpt_weak} This follows from the Markov property and \cref{eq:Tpower}.

\ref{it:cpt_close} On the Lipschitz domain $\mX$, Morrey's embedding gives $|u(a)-u(b)|\le c|a-b|^\varsigma\norm u_{W^{s,p}(\mX)}$ for $a,b\in\overline\mX$. Since $|\tilde\phi(x)-\phi(x)|\le(l_\phi+1)\zeta$,
\[
|P_\zeta u(x)-Ku(x)|\le\mE\,|u(\tilde\phi(x))-u(\phi(x))|\le c\,(l_\phi+1)^\varsigma\zeta^\varsigma\norm u_{W^{s,p}(\mX)} .
\]
For $u\in \bW^{s,p}(\mX)$ we have $(Ku)(0)=0$, hence $T_\zeta u-T_0u=Q(P_\zeta u-Ku)$, and the weak norm at most doubles.
\end{proof}

The key property of the compactification is a Lasota--Yorke inequality that is uniform in the smoothing scale.

\begin{lemma}[Uniform Lasota--Yorke inequality]\label{lem:LY}
Let \cref{ass:margin} hold, let $r_*:=r_*(\Delta t)$ be given by \cref{lem:rstar}, and let $\bar\theta\in(r_*,1)$. There are $\zeta_2\in(0,\zeta_1]$ and $c\ge1$ such that, for all $n\ge0$ and $0\le\zeta\le\zeta_2$, with $P_0:=K$,
\[
|P_\zeta^nu|_{s,p}\le c\,\bar\theta^n|u|_{s,p}+c\norm u_{\mr w},\qquad
\norm{T_\zeta^nu}_{\mr s}\le c\,\bar\theta^n\norm u_{\mr s}+c\norm u_{\mr w}.
\]
\end{lemma}
\begin{proof}
We first fix a block length $\bar n$ and a smooth $u$; the general case follows by density.

\emph{Step 1: one block.} Let $\tilde\phi^{\bar n}$ be a realization of the composition in \cref{def:compact}. By Fa\`a di Bruno's formula,
\[
\mD^s(u\circ\tilde\phi^{\bar n})(x)=\big(\mD\tilde\phi^{\bar n}(x)^\top\big)^{\otimes s}\,\mD^su(\tilde\phi^{\bar n}(x))+\sum_{k<s}\varpi_k(x)\big[\mD^ku(\tilde\phi^{\bar n}(x))\big],
\]
where $|\varpi_k|\le c_{\bar n}$ uniformly in $\zeta$ and in the realization. Differentiating $P_\zeta^{\bar n}u=\mE\,u\circ\tilde\phi^{\bar n}$ under the expectation and using $|(A^\top)^{\otimes s}T|_F\le\norm A^s|T|_F$ gives
\[
|\mD^s(P_\zeta^{\bar n}u)(x)|_F\le\mE\Big[\norm{\mD\tilde\phi^{\bar n}(x)}^s\,|\mD^su(\tilde\phi^{\bar n}(x))|_F\Big]+c_{\bar n}\sum_{k<s}\mE\,|\mD^ku(\tilde\phi^{\bar n}(x))|_F .
\]
Since the expectation is an average with respect to a probability measure, Minkowski's integral inequality gives $\norm{\mE g}_{L^p(\mX)}\le\mE\norm g_{L^p(\mX)}$. For each realization, $\tilde\phi^{\bar n}$ is injective and maps $\mX$ into $\mX$, so the substitution $y=\tilde\phi^{\bar n}(x)$, as in the proof of \cref{thm:bounded}, yields
\[
|P_\zeta^{\bar n}u|_{s,p}\le\theta_{\bar n}(\zeta)\,|u|_{s,p}+c_{\bar n}\norm u_{s-1,p},\qquad
\theta_{\bar n}(\zeta):=\sup\frac{\norm{\mD\tilde\phi^{\bar n}(x)}^s}{(\det\mD\tilde\phi^{\bar n}(x))^{1/p}} ,
\]
where the supremum is over $x\in\mX$ and all realizations. For $\zeta=0$, $\theta_{\bar n}(0)=\theta_{\bar n\Delta t}$ in the notation of \cref{thm:ess}.

\emph{Step 2: continuity at $\zeta=0$.} Let $x_0=x$ and $x_{k+1}=\phi(x_k+\zeta\upsilon_k)+\zeta\upsilon_k'$. Then
\[
|x_{k+1}-\phi^{k+1}(x)|\le l_\phi\big(|x_k-\phi^k(x)|+\zeta\big)+\zeta,
\]
so $|x_k+\zeta\upsilon_k-\phi^k(x)|\le c_{\bar n}\zeta$ for $k<\bar n$. Since $\mD\tilde\phi^{\bar n}(x)=\prod_k\mD\phi(x_k+\zeta\upsilon_k)$ and $\mD\phi^{\bar n}(x)=\prod_k\mD\phi(\phi^k(x))$, the uniform continuity of $\mD\phi$ on $\overline{\mX_+}$, with modulus $\varpi_{\mD\phi}$, gives
\[
\norm{\mD\tilde\phi^{\bar n}(x)-\mD\phi^{\bar n}(x)}\le\bar n\,c_\phi^{\bar n-1}\varpi_{\mD\phi}(c_{\bar n}\zeta) .
\]
The determinants satisfy an analogous bound and are bounded below by $j_\phi^{\bar n}>0$ at $\zeta=0$. Hence $\theta_{\bar n}(\zeta)\le\theta_{\bar n\Delta t}+\epsilon_{\bar n}(\zeta)$ with $\epsilon_{\bar n}(\zeta)\to0$ as $\zeta\to0$.

\emph{Step 3: lower-order terms.} Ehrling's lemma for the compact embedding $W^{s,p}\hookrightarrow W^{s-1,p}$ and the continuous embedding $W^{s-1,p}\hookrightarrow L^p$, together with $\norm u_{L^p}\le|\mX|^{1/p}\norm u_{\mr w}$, gives, for every $\epsilon>0$,
\[
\norm u_{s-1,p}\le\epsilon\,|u|_{s,p}+c_\epsilon\norm u_{\mr w} .
\]

\emph{Step 4: from blocks to all $n$.} By \cref{lem:rstar}, $\theta_{\bar n\Delta t}^{1/\bar n}\to r_*<\bar\theta$, so we may fix $\bar n$ with $\theta_{\bar n\Delta t}<\bar\theta^{\bar n}$. Steps 1--3 then give $\zeta_2>0$ and $c'$ such that
\[
|P_\zeta^{\bar n}u|_{s,p}\le\bar\theta^{\bar n}|u|_{s,p}+c'\norm u_{\mr w}\qquad\text{for }0\le\zeta\le\zeta_2 .
\]
Iterating, and using $\norm{P_\zeta^ku}_{\mr w}\le\norm u_{\mr w}$, we obtain
\[
|P_\zeta^{m\bar n}u|_{s,p}\le\bar\theta^{m\bar n}|u|_{s,p}+c'(1-\bar\theta^{\bar n})^{-1}\norm u_{\mr w}.
\]
For $0\le i<\bar n$, Steps 1 and 3 with $\bar n$ replaced by $i$ give $|P_\zeta^iu|_{s,p}\le c_i(|u|_{s,p}+\norm u_{\mr w})$. Combining the two bounds proves the first inequality. The second follows from \cref{eq:Tpower}, $|Qv|_{s,p}=|v|_{s,p}$, and \cref{lem:compact}\ref{it:cpt_weak}.
\end{proof}

\begin{remark}\label{rem:markov}
The nonnegativity of $\rho$ enters the proof of \cref{lem:LY} only once. It makes the expectation in \cref{eq:Pzeta} an average with respect to a probability measure, so that Minkowski's inequality does not increase the top-order seminorm. For a signed kernel, the Lasota--Yorke factor would be multiplied by $\norm\rho_{L^1}^{2\bar n}>1$ over $\bar n$ steps. This is the obstruction for the interpolation-based estimators discussed above. The Markov property thus plays the same role here as in \cite{giannakis2024}, although for a different reason: there it preserves skew-adjointness, here it preserves the Lasota--Yorke contraction.
\end{remark}

\subsection{Spectral convergence}\label{sec:spec_conv}
We use the Keller--Liverani theorem \cite[Thm.~1 and Cor.~1]{keller1999} in the following form.

\begin{theorem}[Keller--Liverani]\label{thm:KL}
Let $(\cB,\norm\cdot_{\mr s})$ be a Banach space with a second norm $\norm\cdot_{\mr w}\le\norm\cdot_{\mr s}$. Let $\{T_\epsilon\}_{\epsilon\in\mbb I}$ be bounded operators on $\cB$, where $0\in\mbb I$ is an accumulation point of $\mbb I$. Assume there are constants $c\ge1$, $\bar m\ge1$, and $\bar\theta<\bar m$ such that, for all $\epsilon\in\mbb I$ and $n\ge0$:
\begin{enumerate}[label=(KL\arabic*)]
\item\label{it:KL1} $\norm{T_\epsilon^nu}_{\mr w}\le c\,\bar m^n\norm u_{\mr w}$;
\item\label{it:KL2} $\norm{T_\epsilon^nu}_{\mr s}\le c\,\bar\theta^n\norm u_{\mr s}+c\,\bar m^n\norm u_{\mr w}$;
\item\label{it:KL3} $\tn{T_\epsilon-T_0}\le\varepsilon(\epsilon)$, with $\varepsilon(\epsilon)\to0$ as $\epsilon\to0$;
\item\label{it:KL4} every $z\in\sigma(T_\epsilon)$ with $|z|>\bar\theta$ lies outside the residual spectrum of $T_\epsilon$.
\end{enumerate}
Let $r\in(\bar\theta,\bar m)$, $\delta>0$, and $\mathbb V_{\delta,r}:=\{|z|\le r\}\cup\{z:\operatorname{dist}(z,\sigma(T_0))\le\delta\}$. Then there are $\epsilon_1>0$ and $c_1$ such that, for all $\epsilon\in\mbb I$ with $|\epsilon|\le\epsilon_1$ and all $z\notin\mathbb V_{\delta,r}$,
\[
\norm{(z-T_\epsilon)^{-1}}_{\mr s\to\mr s}\le c_1,\qquad
\tn{(z-T_\epsilon)^{-1}-(z-T_0)^{-1}}\le c_1\,\varepsilon(\epsilon)^{\varkappa},\qquad
\varkappa:=\frac{\log(r/\bar\theta)}{\log(\bar m/\bar\theta)} .
\]
Consequently, let $\lambda\in\sigma(T_0)$ with $|\lambda|>r$, let $\delta$ be small, and let $\Pi_\epsilon$ be the spectral projector of $T_\epsilon$ for $\sigma(T_\epsilon)\cap\mbb B_\delta(\lambda)$. Then $\operatorname{rank}\Pi_\epsilon=\operatorname{rank}\Pi_0$ and $\tn{\Pi_\epsilon-\Pi_0}\le c_1\varepsilon(\epsilon)^\varkappa$.
\end{theorem}

\begin{theorem}[Spectral stability under compactification]\label{thm:comp}
Let \cref{ass:margin} hold, and let $r_*<\bar\theta<r<1$. On $\bW^{s,p}(\mX)$, the family $\{T_\zeta\}_{0\le\zeta\le\zeta_2}$ satisfies \ref{it:KL1}--\ref{it:KL4} with $\bar m=1$ and $\varepsilon(\zeta)=2c\,\zeta^\varsigma$. Consequently, for every $\delta>0$ and all sufficiently small $\zeta>0$:
\begin{itemize}
\item $T_\zeta$ has no eigenvalues in $\{|z|>r\}\setminus\mathbb V_{\delta,r}$;
\item for every eigenvalue $\lambda$ of $K|_{\bW^{s,p}(\mX)}$ with $|\lambda|>r$, the eigenvalues of $T_\zeta$ in $\mbb B_\delta(\lambda)$ have total algebraic multiplicity equal to that of $\lambda$;
\item the spectral projectors satisfy $\tn{\Pi_\zeta-\Pi_0}\le c_1\zeta^{\varsigma\varkappa}$, with $\varkappa=\log(r/\bar\theta)/\log(1/\bar\theta)$.
\end{itemize}
\end{theorem}
\begin{proof}
Conditions \ref{it:KL1}--\ref{it:KL3} are \cref{lem:compact}\ref{it:cpt_weak}, \cref{lem:LY}, and \cref{lem:compact}\ref{it:cpt_close}. For \ref{it:KL4}, note that \ref{it:KL2} and the compactness of the embedding give $\ress(T_\zeta)\le\bar\theta$ by Hennion's argument in the proof of \cref{thm:ess}. Hence the spectrum of $T_\zeta$ in $\{|z|>\bar\theta\}$ consists of isolated eigenvalues of finite multiplicity.
\end{proof}

The theorem concerns $K$ on $\bW^{s,p}(\mX)$. Since $W^{s,p}(\mX)=\bW^{s,p}(\mX)\oplus\operatorname{span}\{\mathbf 1\}$ with both summands invariant and $K\mathbf 1=\mathbf 1$, we have $\sigma(K|_{W^{s,p}})=\sigma(K|_{\bW^{s,p}})\cup\{1\}$. Moreover, $1\notin\sigma(K|_{\bW^{s,p}})$. Indeed, since $1>r_*$, it suffices to rule out eigenvectors and generalized eigenvectors: if $Ku=u$ with $u(0)=0$, then $u(x)=u(\phi^k(x))\to0$ by \cref{ass:expstab}, and a generalized eigenvector would produce an eigenvector. The next lemma shows that, outside the disk of radius $r_*$, nothing is lost by passing from the equilibrium-preserving space to $\bW^{s,p}(\mX)$.

\begin{lemma}\label{lem:indep}
Let $\cB_1\hookrightarrow\cB_0$ be Banach spaces, continuously and densely embedded, and let $T$ be bounded on $\cB_0$ and on $\cB_1$, with $T\cB_1\subseteq\cB_1$. If $\ress(T|_{\cB_0})<r$ and $\ress(T|_{\cB_1})<r$, then $\sigma(T|_{\cB_0})\cap\{|z|>r\}=\sigma(T|_{\cB_1})\cap\{|z|>r\}$. Moreover, for each $\lambda$ in this set, the generalized eigenspaces in $\cB_0$ and $\cB_1$ coincide; in particular, they are contained in $\cB_1$.
\end{lemma}
\begin{proof}
Both spectra are discrete in $\{|z|>r\}$. Hence, for $|\lambda|>r$, there is a circle $\Gamma$ around $\lambda$ that lies in both resolvent sets and encloses no other point of either spectrum. For $z\in\Gamma$ and $y\in\cB_1$, let $w:=(z-T|_{\cB_1})^{-1}y\in\cB_1$. Then $(z-T)w=y$ in $\cB_0$, so $(z-T|_{\cB_0})^{-1}y=w$. Integrating over $\Gamma$ shows that the spectral projectors satisfy $\Pi^{\cB_0}_\lambda|_{\cB_1}=\Pi^{\cB_1}_\lambda$. Since $\Pi^{\cB_0}_\lambda$ is continuous and $\cB_1$ is dense, $\Pi^{\cB_0}_\lambda(\cB_1)$ is dense in the finite-dimensional space $\Pi^{\cB_0}_\lambda(\cB_0)$, hence equal to it. Thus $\Pi^{\cB_0}_\lambda(\cB_0)=\Pi^{\cB_1}_\lambda(\cB_1)\subseteq\cB_1$, and either both projectors vanish or neither does.
\end{proof}

\begin{corollary}\label{cor:ring}
Let \cref{ass:margin} hold, and let $r>r_*$. Then the eigenvalues of $K$ in $\{|z|>r\}$, with their generalized eigenspaces, are the same on $\bW^{s,p}(\mX)$ and on $\rg W^{s,p}(\mX)$. These eigenvalues satisfy $|\lambda|\le\mr e^{-\mu_{\min}\Delta t}$, and they include every $\mr e^{\lambda_i\Delta t}$ with $|\mr e^{\lambda_i\Delta t}|>r$.
\end{corollary}
\begin{proof}
We apply \cref{lem:indep} with $\cB_0=\bW^{s,p}(\mX)$ and $\cB_1=\rg W^{s,p}(\mX)$.
\begin{itemize}
\item \emph{Continuous embedding.} For $u=\Pi g$, $\norm{x^\top g}_{W^{s,p}}\le c\norm g$; take the infimum over $g$.
\item \emph{Density.} $C^\infty(\overline\mX)$ is dense in $W^{s,p}(\mX)$. If smooth $u_k\to u\in \bW^{s,p}(\mX)$, then $u_k-u_k(0)\to u$. Smooth functions vanishing at $0$ belong to $\rg C^s(\overline\mX)\subseteq\rg W^{s,p}(\mX)$ by \cref{rem:Cring}.
\item \emph{Invariance.} This is \cref{thm:bounded}.
\item \emph{Essential spectral radii.} By \cref{thm:ess,lem:rstar}, $\ress(K)\le r_*$ on $W^{s,p}(\mX)$, hence on the invariant complemented subspace $\bW^{s,p}(\mX)$, and $\ress(K)\le r_*\mr e^{-\mu_{\min}\Delta t}<r$ on $\rg W^{s,p}(\mX)$.
\end{itemize}
The bound $|\lambda|\le\mr e^{-\mu_{\min}\Delta t}$ is \cref{thm:eigen}\ref{it:eig_upper}. By \cref{thm:eigen}\ref{it:eig_lower}, $\mr e^{\lambda_i\Delta t}\in\sigma(K|_{\rg W^{s,p}})$, and every spectral point outside $\ress$ is an eigenvalue.
\end{proof}

\begin{remark}[Certified eigenvalues]\label{rem:certified}
Consider a non-resonant equilibrium with diagonalizable $J$ and real eigenvalues. An eigenvalue of the form $\mr e^{-(k\cdot\mu)\Delta t}$, $k\in\mathbb N_0^d$, lies outside the disk of radius $r_*$ if and only if
\[
k\cdot\mu<s\mu_{\min}-\frac1p\sum_{i=1}^d\mu_i .
\]
The right-hand side increases with $p$ toward $s\mu_{\min}$. In particular, all principal eigenvalues $\mr e^{\lambda_i\Delta t}$ are certified if $\max_i\mu_i+\frac1p\sum_i\mu_i<s\mu_{\min}$, a strengthened form of the anisotropy condition after \cref{cor:spec_stab}. As there, it can be met with large $p$ at fixed $s$. The price of working on $\bW^{s,p}(\mX)$ instead of $\rg W^{s,p}(\mX)$ is one order of smoothness: eigenvalues of $K|_{\rg W^{s,p}}$ in the annulus $r_*\mr e^{-\mu_{\min}\Delta t}<|z|\le r_*$ are not certified.
\end{remark}

\paragraph{The data-driven estimator}
We now discretize $P_\zeta$ by quadrature. Let $x_1,\dots,x_n\in\overline{\mX_+}$ have fill distance $\eta_n$ in $\mX_+$, and let $\tilde y_j=y_j:=\phi(x_j)$; noise is discussed in \cref{rem:noise}. Note that the samples must cover the enlarged set $\mX_+$. Fix an integer $r'\in[1,s]$. By local polynomial reproduction \cite[Thm.~3.8]{wendland2005scattered}, for $\eta_n\le h_0$ there are functions $u_j$ with the following properties: $\sum_ju_j(y)\pi(x_j)=\pi(y)$ for all polynomials $\pi$ of degree less than $r'$, $\sum_j|u_j(y)|\le2$, and $u_j(y)=0$ if $|y-x_j|>c\,\eta_n$. Taylor's theorem then shows that the weights $q_j:=\int_{\mX_+}u_j$ define a quadrature rule with
\begin{equation}\label{eq:quad}
\Big|\int_{\mX_+}g-\sum_{j=1}^nq_j\,g(x_j)\Big|\le c_Q\,\eta_n^{r'}\norm g_{C^{r'}(\overline{\mX_+})} .
\end{equation}
On a uniform grid with spacing $h$, the weights $q_j=h^d$ also satisfy \cref{eq:quad} for functions supported in $\mX_+$. Replacing the outer integral in \cref{eq:Pzeta} by \cref{eq:quad} gives
\begin{equation}\label{eq:Phat}
(\hat P_\zeta u)(x):=\sum_{j=1}^nq_j\,\rho_\zeta(x-x_j)\,(Z_\zeta u)(y_j),\qquad \hat T_\zeta:=Q\hat P_\zeta|_{\bW^{s,p}(\mX)} .
\end{equation}

\begin{proposition}\label{prop:cmatrix}
Let
\[
\hat N_\zeta:=\big[q_j\,(\rho_\zeta*\rho_\zeta)(y_i-x_j)\big]_{i,j=1}^n,\qquad \bar q:=\big(q_j\rho_\zeta(x_j)\big)_{j=1}^n,\qquad \rg N_\zeta:=\hat N_\zeta-\mathbf 1\bar q^\top .
\]
The nonzero eigenvalues of $\hat T_\zeta$, with algebraic multiplicities, are those of $\rg N_\zeta$. If $\rg N_\zeta v=\lambda v$ with $\lambda\neq0$, then $\hat T_\zeta\hat u=\lambda\hat u$ for
\[
\hat u:=\sum_jv_j\big(q_j\rho_\zeta(\cdot-x_j)-\bar q_j\big)\in \bW^{s,p}(\mX).
\]
Moreover, the row sums of $\hat N_\zeta$ equal $1+O(\eta_n^{r'}\zeta^{-d-r'})$.
\end{proposition}
\begin{proof}
Write $\hat P_\zeta=UB$ with $Bu:=((Z_\zeta u)(y_i))_i$ and $Uv:=\sum_jv_jq_j\rho_\zeta(\cdot-x_j)$. The nonzero spectrum of $(QU)B$ coincides with that of $B(QU)$, with multiplicities. Since $\rho$ is even, $QUe_j=q_j\rho_\zeta(\cdot-x_j)-\bar q_j\mathbf 1$. By \cref{ass:margin}, $y_i+\zeta\mbb B\subseteq\mX$, so $(Z_\zeta\mathbf 1)(y_i)=1$ and $(Z_\zeta\rho_\zeta(\cdot-x_j))(y_i)=(\rho_\zeta*\rho_\zeta)(y_i-x_j)$. Hence $B(QU)=\rg N_\zeta$. Since $Q\hat P_\zeta$ maps into $\bW^{s,p}(\mX)$, its nonzero spectra on $W^{s,p}(\mX)$ and on $\bW^{s,p}(\mX)$ coincide. The row sums are \cref{eq:quad} applied to $g=(\rho_\zeta*\rho_\zeta)(y_i-\cdot)$, whose integral is $1$.
\end{proof}

\begin{proposition}\label{prop:fixed}
Let $E_\zeta:=\hat P_\zeta-P_\zeta$. Then, for all $u\in L^1(\mX)$,
\[
\norm{E_\zeta u}_{W^{s,p}(\mX)}+\norm{E_\zeta u}_{C(\overline\mX)}\le\varepsilon_n(\zeta)\norm u_{L^1(\mX)},\qquad
\varepsilon_n(\zeta):=c\,\eta_n^{r'}\zeta^{-(2d+s+2r')} .
\]
\end{proposition}
\begin{proof}
Fix $x\in\mX$ and $|\beta|\le s$. Then $\partial^\beta(E_\zeta u)(x)$ is the quadrature error \cref{eq:quad} for the function $g(y):=(\partial^\beta\rho_\zeta)(x-y)(Z_\zeta u)(\phi(y))$, which is supported in $x+\zeta\mbb B\subseteq\mX_+$. By the Leibniz and chain rules, $\norm g_{C^{r'}}\le c\,\zeta^{-d-s-r'}\norm{Z_\zeta u}_{C^{r'}}$. Moreover, $\norm{Z_\zeta u}_{C^{r'}}\le c\,\zeta^{-d-r'}\norm u_{L^1}$. Take the supremum over $x$ and integrate over $\mX$.
\end{proof}

The perturbation $E_\zeta$ maps the weak space into the strong space with a small norm. Such perturbations preserve \ref{it:KL1}--\ref{it:KL2}, at the price of an arbitrarily small increase of $\bar m$.

\begin{lemma}\label{lem:pert}
Let $T$ satisfy \ref{it:KL1}--\ref{it:KL2} with constants $(c,\bar m,\bar\theta)=(c,1,\bar\theta)$, $\bar\theta<1$, and let $\norm{Eu}_{\mr s}+\norm{Eu}_{\mr w}\le\epsilon\norm u_{\mr w}$. For every $\vartheta>0$ there are $\epsilon_0>0$ and $c'$, depending only on $(c,\bar\theta,\vartheta)$, such that $T+E$ satisfies \ref{it:KL1}--\ref{it:KL2} with constants $(c',1+\vartheta,\bar\theta)$ whenever $\epsilon\le\epsilon_0$.
\end{lemma}
\begin{proof}
We use $(T+E)^m-T^m=\sum_{k=0}^{m-1}T^{m-1-k}E(T+E)^k$.

\emph{Weak norm.} Let $a_m:=\sup\{\norm{(T+E)^mu}_{\mr w}:\norm u_{\mr w}\le1\}$. By \ref{it:KL1}, $a_m\le c+c\,\epsilon\sum_{k<m}a_k$, so $a_m\le c(1+c\epsilon)^m$ by the discrete Gr\"onwall inequality.

\emph{Strong norm.} By \ref{it:KL2} with $\bar\theta<1$, for every $v$,
\[
\norm{T^iEv}_{\mr s}\le c\norm{Ev}_{\mr s}+c\norm{Ev}_{\mr w}\le c\,\epsilon\norm v_{\mr w}.
\]
Hence
\[
\norm{(T+E)^mu-T^mu}_{\mr s}\le c^2\epsilon\,m(1+c\epsilon)^m\norm u_{\mr w}\le c_\vartheta(1+\vartheta)^m\norm u_{\mr w}
\]
whenever $c\epsilon\le\vartheta/2$. Together with \ref{it:KL2} for $T$, this proves the claim.
\end{proof}

We can now state the main result of this section.

\begin{theorem}[Spectral convergence of the compactified estimator]\label{thm:data}
Let \cref{ass:margin} hold. Let $\eta_n\to0$ and choose $\zeta_n\to0$ with $\varepsilon_n(\zeta_n)\to0$; for instance, $\zeta_n=\eta_n^{\vartheta_0}$ with $0<\vartheta_0<r'/(2d+s+2r')$. Let $r_*<\bar\theta<r<1$, and let $\vartheta>0$. Then the sequence $\{\hat T_{\zeta_n}\}$, together with $T_0=K|_{\bW^{s,p}(\mX)}$, satisfies \ref{it:KL1}--\ref{it:KL4} on $\bW^{s,p}(\mX)$, with $\bar m=1+\vartheta$ and
\[
\varepsilon_n:=2c\,\zeta_n^\varsigma+3|\mX|\,\varepsilon_n(\zeta_n).
\]
Consequently, for every $\delta>0$ and all sufficiently large $n$:
\begin{enumerate}[label=(\alph*)]
\item\label{it:data_nospur} every eigenvalue of $\rg N_{\zeta_n}$ in $\{|z|>r\}$ lies within distance $\delta$ of an eigenvalue of $K$ on $\rg W^{s,p}(\mX)$;
\item\label{it:data_mult} for every eigenvalue $\lambda$ of $K$ on $\rg W^{s,p}(\mX)$ with $|\lambda|>r$, the eigenvalues of $\rg N_{\zeta_n}$ in $\mbb B_\delta(\lambda)$ have total algebraic multiplicity equal to that of $\lambda$;
\item\label{it:data_proj} the spectral projectors satisfy $\tn{\Pi_n-\Pi_0}\le c_1\varepsilon_n^{\varkappa}$, with $\varkappa=\log(r/\bar\theta)/\log((1+\vartheta)/\bar\theta)$. The range of $\Pi_0$ is the generalized eigenspace of $\lambda$ in $\rg W^{s,p}(\mX)$.
\end{enumerate}
\end{theorem}
\begin{proof}
Write $\hat T_{\zeta_n}=T_{\zeta_n}+QE_{\zeta_n}|_{\bW^{s,p}(\mX)}$. By \cref{prop:fixed} and $\norm u_{L^1}\le|\mX|\norm u_{\mr w}$, we have $\norm{QE_{\zeta_n}u}_{\mr s}+\norm{QE_{\zeta_n}u}_{\mr w}\le3|\mX|\varepsilon_n(\zeta_n)\norm u_{\mr w}$ (after adjusting $c$ in $\varepsilon_n(\cdot)$). \Cref{lem:pert}, applied with the constants of \cref{lem:LY}, which are uniform in $\zeta$, gives \ref{it:KL1}--\ref{it:KL2}. For \ref{it:KL3},
\[
\tn{\hat T_{\zeta_n}-T_0}\le\tn{T_{\zeta_n}-T_0}+\sup_{\norm u_{\mr s}\le1}\norm{QE_{\zeta_n}u}_{\mr w}\le\varepsilon_n ,
\]
by \cref{lem:compact}\ref{it:cpt_close}. Condition \ref{it:KL4} holds because $\hat T_{\zeta_n}$ has finite rank. Then \cref{thm:KL} applies. Its conclusions transfer to the matrix by \cref{prop:cmatrix} and to $\rg W^{s,p}(\mX)$ by \cref{cor:ring}.
\end{proof}

\begin{remark}[Prediction]\label{rem:cpt_pred}
The compactified estimator also predicts. For $h\in\rg W^{s,p}(\mX)\subseteq \bW^{s,p}(\mX)$, \cref{lem:compact}\ref{it:cpt_close} and \cref{prop:fixed} give
\[
\norm{\hat T_{\zeta_n}h-Kh}_{C(\overline\mX)}\le c\big(\zeta_n^\varsigma+\varepsilon_n(\zeta_n)\big)\norm h_{\rg W^{s,p}} .
\]
The rate is slower than the rate $\eta_n^{s-d/p}$ of \cref{thm:pred_rkbs}. The two constructions are complementary: the optimal-recovery estimator for prediction, and the compactified estimator for the spectrum. With an even $\rho$ and $s-d/p>2$, a second-order expansion of \cref{eq:Pzeta} improves $\varsigma$ to $2$.
\end{remark}

\begin{remark}[Noisy endpoints]\label{rem:noise}
If $\tilde y_j=y_j+e_j$ with $|e_j|\le\varepsilon_y$, replacing $y_j$ by $\tilde y_j$ in \cref{eq:Phat} adds to $E_\zeta$ a term bounded, as in \cref{prop:fixed}, by $c\,\varepsilon_y\zeta^{-(2d+s+1)}\norm u_{L^1}$. Hence \cref{thm:data} persists if $\varepsilon_y\zeta_n^{-(2d+s+1)}\to0$. Endpoint noise much smaller than the smoothing scale is thus harmless, since the estimator already averages at scale $\zeta_n$. Kernel EDMD has no such scale separation (\Cref{sec:spec_numerics}).
\end{remark}

\begin{remark}[Continuous time]\label{rem:cpt_ct}
With snapshots at a fixed sampling time $\Delta t$, \cref{thm:data} and $\sigma_p(K_{\Delta t})\setminus\{0\}=\mr e^{\Delta t\,\sigma_p(\rg A)}$ (\Cref{sec:generator}) certify the eigenvalues $z$ of the generator with $\operatorname{Re}z>(\frac1p\sum_i\mu_i-s\mu_{\min})$, up to the aliasing $z\mapsto z+2\pi\mr ik/\Delta t$. The certified half-plane does not depend on $\Delta t$. A compactification $Z_\zeta R_\lambda Z_\zeta$ of the resolvent, as in \cite{giannakis2024}, would remove the aliasing at the cost of trajectory data. This is not needed for the eigenvalue problem considered here.
\end{remark}

\begin{remark}[Relation to computability results]\label{rem:sci}
Colbrook, Mezi\'c, and Stepanenko \cite{colbrook2024limits} classify Koopman spectral problems on $L^2$ by the number of successive limits that any algorithm requires. Without measure preservation and a known modulus of continuity, a single limit is impossible, even with unlimited noise-free data, and their lower bounds rely on adversarial families whose spectra change abruptly while remaining consistent with the data. \Cref{thm:data} does not contradict these results: it concerns $\rg W^{s,p}(\mX)$ rather than $L^2$ and the class of systems with an attracting hyperbolic equilibrium defined by \cref{ass:margin}, for which it gives convergence in a single limit, with $\zeta_n$ tied to $\eta_n$, outside the disk of radius $r_*$, a threshold that depends on $J$ alone. It provides no a posteriori error control, since its constants depend on the system.
\end{remark}

\subsection{Numerical comparison with kernel EDMD}\label{sec:spec_numerics}
We compare the compactified estimator, i.e., the eigenvalues of $\rg N_\zeta$, with kernel EDMD (\cref{eq:kedmd}, \cref{prop:kedmd_matrix}). Kernel EDMD uses the equilibrium-preserving kernel $\rg\kappa(x,x')=x^\top x'\kappa(x,x')$ with a Mat\'ern kernel $\kappa$ and regularization $\gamma$. Two choices of $\gamma$ are used: the prediction-optimal value $n\gamma=\eta_n^{2s-d}$ of \cref{thm:pred_rkhs}, and a near-interpolating value $\gamma=10^{-10}$ or $10^{-12}$. Kernel EDMD uses grid samples in $\mX=(-1,1)^d$ with spacing $h$ (origin excluded). The compactified estimator uses a Gaussian $\rho$ (truncated at six standard deviations), grid samples with spacing $\zeta/2$ ($d=2$) or $\zeta/4$ ($d=1$) on $\mX+5\zeta\mbb B$, and weights $q_j$ equal to the cell volume. Eigenvalues of $\rg N_\zeta$ are computed with sparse Arnoldi iterations. Examples~1 and~2 are discrete-time maps $x\mapsto\phi(x)$ with an attracting fixed point at the origin, which plays the role of $\phi_{\Delta t}$. Example~3 has a repelling equilibrium and lies outside the theory.

\emph{Example 1 (analytic, $d=2$).} Let
\[
\phi(x)=\big(0.6x_1+0.2\sin^2x_2,\ 0.3x_2+0.2x_1x_2/(1+x_1^2)\big),
\]
so that $\mD\phi(0)=\diag(0.6,0.3)$. The Koopman eigenvalues are the lattice $0.6^{k_1}0.3^{k_2}$, $k\ne0$, with products of the principal eigenfunctions as eigenfunctions. Since $\phi$ is analytic, $s$ can be taken arbitrarily large, so $r_*$ can be made arbitrarily small, and \cref{thm:data} covers every lattice point. \Cref{tab:spec_ex1} lists the leading eigenvalues for $h=\zeta=0.05$ (kernel EDMD with Mat\'ern-$5/2$, length scale $0.5$, $n=1600$; compactified estimator with $n=10^4$). With exact data, kernel EDMD is more accurate: it converges spectrally fast for this analytic map, whereas the compactified estimator has a bias that decreases like $\zeta^2$ for this smooth map; cf.\ \cref{rem:cpt_pred}. Neither method produces spurious eigenvalues in $\{|z|>0.05\}$ at this resolution; at $h=0.2$, kernel EDMD shows a spurious complex pair near $0.17\pm0.02\mr i$.

\begin{figure}[tbhp]
\centering
\includegraphics[width=\textwidth]{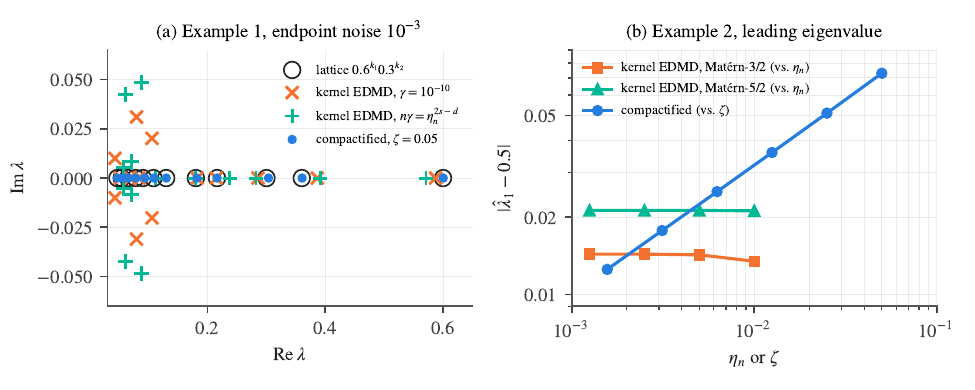}
\caption{(a) Eigenvalues with $|\lambda|>0.04$ for Example~1 with endpoint noise of standard deviation $10^{-3}$ ($h=\zeta=0.05$). (b) Error of the leading eigenvalue for Example~2, against the fill distance (kernel EDMD with $\gamma=10^{-12}$) or the smoothing scale (compactified estimator).}\label{fig:spectra}
\end{figure}

With endpoint noise of standard deviation $10^{-3}$, the picture reverses (\cref{tab:spec_ex1,fig:spectra}a). For both choices of $\gamma$, the kernel EDMD eigenvalues are displaced by up to $0.03$ (for instance, $0.39$ instead of $0.36$, and $0.24$ instead of $0.216$), and spurious complex pairs appear among the leading eigenvalues. The compactified eigenvalues change by less than $10^{-3}$, as predicted by \cref{rem:noise}, since the noise is well below $\zeta$.

\begin{table}[tbhp]
\footnotesize
\caption{Leading eigenvalues for Example~1, $h=\zeta=0.05$. Complex pairs are marked by $\pm$ and given by their real part.}\label{tab:spec_ex1}
\begin{center}
\begin{tabular}{lcccccccc}
\hline
lattice & 0.6000 & 0.3600 & 0.3000 & 0.2160 & 0.1800 & 0.1296 & 0.1080 & 0.0900\\
\hline
\multicolumn{9}{l}{\emph{exact data}}\\
kernel EDMD, $\gamma=10^{-10}$ & 0.6000 & 0.3600 & 0.3000 & 0.2160 & 0.1800 & 0.1295 & 0.1080 & 0.0900\\
compactified & 0.6003 & 0.3603 & 0.3031 & 0.2163 & 0.1814 & 0.1298 & 0.1086 & 0.0934\\
\multicolumn{9}{l}{\emph{endpoint noise, standard deviation $10^{-3}$}}\\
kernel EDMD, $\gamma=10^{-10}$ & 0.5874 & 0.3863 & 0.2856 & 0.2148 & 0.1821 & $0.1055^{\pm}$ & $0.1055^{\pm}$ & $0.0792^{\pm}$\\
kernel EDMD, $n\gamma=\eta_n^{2s-d}$ & 0.5710 & 0.3911 & 0.2822 & 0.2379 & 0.1796 & 0.1122 & $0.0876^{\pm}$ & $0.0876^{\pm}$\\
compactified & 0.6003 & 0.3606 & 0.3034 & 0.2161 & 0.1816 & 0.1297 & 0.1088 & 0.0931\\
\hline
\end{tabular}
\end{center}
\end{table}

\emph{Example 2 (finite smoothness, $d=1$).} Let $\phi(x)=0.5x+0.2\,\mathrm{sgn}(x)|x|^{3/2}$, which is $C^{1,1/2}$ but not $C^2$. The leading eigenvalue is $\phi'(0)=0.5$. \Cref{fig:spectra}b shows the error of the leading eigenvalue. Kernel EDMD with the Mat\'ern-$3/2$ and Mat\'ern-$5/2$ kernels, whose native spaces are $H^2$ and $H^3$, converges as $\eta_n\to0$ to the wrong values $0.5144$ and $0.5213$. This happens with $\gamma=10^{-12}$; with the prediction-optimal $\gamma$, the error decreases only slowly. Here $K$ does not map the equilibrium-preserving native spaces into themselves, because $\phi''\notin L^2$ near the origin, so neither \cref{thm:pred_rkhs} nor any spectral argument applies. The compactified estimator converges monotonically, with error of order $\zeta^{1/2}$, and at $\zeta\approx1.6\cdot10^{-3}$ its error falls below that of both kernel EDMD variants.

This example lies outside \cref{thm:data} with integer $s$: only $s=1$ is admissible, and then $r_*=0.5^{1-1/p}>0.5$. The observed convergence suggests that the theory extends to fractional $s<3/2$, for which $r_*$ approaches $0.5^{3/2}\approx0.35$ as $p\to\infty$. The second eigenvalue of $\rg N_\zeta$ also approaches $0.25=0.5^2$, although it lies inside the essential spectral disk. This illustrates the selection of a distinguished spectrum by vanishing noise (stochastic stability \cite{dyatlov2015}), which the present theory does not cover. For the smoother map $\phi(x)=0.5x+0.2\,\mathrm{sgn}(x)|x|^{5/2}$, for which \cref{thm:data} applies with $s=2$, both methods converge to the lattice $0.5^k$. Kernel EDMD is again more accurate, and the compactified estimator has error of order $\zeta^{3/2}$ (for example, $1.3\cdot10^{-3}$ at $\zeta=0.0125$).

\begin{figure}[tbhp]
\centering
\includegraphics[width=\textwidth]{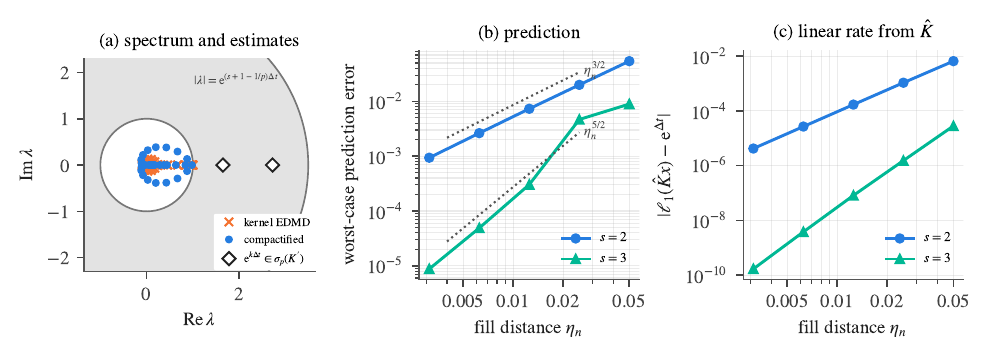}
\caption{Example 3, the repelling equilibrium of \cref{ex:repel}, $\Delta t=0.5$. (a) The annulus $1\le|\lambda|\le\mr e^{(s+1-1/p)\Delta t}$ ($s=p=2$, shaded) containing $\sigma(K)$; the eigenvalues $\mr e^{k\Delta t}$, $k=1,2$, of $K'$ (diamonds); eigenvalues of kernel EDMD ($s=2$, $n=160$) and of the compactified estimator ($\zeta=0.025$), all in the closed unit disk. (b) Worst-case prediction error of kernel EDMD on $\rg H^s(\mX)$; dotted lines indicate $\eta_n^{s-1/2}$. (c) Error of the estimate $\ell_1(\hat Kx)$ of $\mr e^{\Delta t}$.}\label{fig:repel}
\end{figure}

\emph{Example 3 (a repelling equilibrium).} For the system of \cref{ex:repel} with $\Delta t=0.5$, we apply kernel EDMD on $\rg H^s(\mX)$, $s=2,3$ (Mat\'ern-$3/2$ and Mat\'ern-$5/2$ kernels with length scale $0.5$, $n\gamma=\eta_n^{2s-1}$, and cell-centered grids with $n$ up to $320$), and the compactified estimator with $\zeta=0.1$, $0.05$, and $0.025$. By \cref{ex:repel}, $\sigma(K)$ lies in the annulus $1\le|\lambda|\le\mr e^{(s+1-1/p)\Delta t}$, with outer radius $\mr e^{1.25}\approx3.49$ for $s=p=2$, and $K$ has no eigenvalues. \Cref{fig:repel}a shows that both estimators nevertheless return eigenvalues in the closed unit disk. For kernel EDMD, the eigenvalues are real or nearly real, and those of largest modulus accumulate at $1$ as $n$ grows. The largest modulus is $1-10^{-7}$ for $s=2$ and $n=160$; the only eigenvalue of modulus larger than $1+10^{-3}$ among all runs is a spurious $1.24$ for $s=3$ at the coarsest resolution $n=20$. The leading eigenvalue of the compactified estimator is $0.966$, $0.972$, and $0.980$ for the three values of $\zeta$, again approaching the inner boundary of the spectrum. This is consistent with the Markov property: as in \cref{lem:compact}\ref{it:cpt_weak}, the powers of the deflated compactified operator are bounded by $2$ in the supremum norm, so its eigenvalues lie in the closed unit disk. Neither estimator reveals the instability through its eigenvalues, and a naive reading of these spectra would suggest a stable system.

The instability is recovered instead through the dual relation in \cref{ex:repel}\ref{it:rep_dual}. Since $K'\ell_1=\mr e^{\Delta t}\ell_1$ with $\ell_1(u)=u'(0)$, the quantity $\ell_1(\hat Kx)$ estimates $\mr e^{\Delta t}$, and it converges because the prediction error is controlled in $W^{1,\infty}(\mX)$ by \cref{eq:rkbs_error} with $m=1$. \Cref{fig:repel}c shows convergence with observed orders $2.7$ ($s=2$) and $4.5$ ($s=3$); at $n=320$, the error is $4\cdot10^{-6}$ and $2\cdot10^{-10}$, respectively. The prediction guarantee of \cref{thm:pred_rkhs} does not require stability either: the worst-case prediction error decays with observed orders $1.49$ and $2.48$ at the finest resolutions, matching the rate $\eta_n^{s-1/2}$ (\cref{fig:repel}b).

In summary, kernel EDMD is the more accurate method when the dynamics are smooth, the data are exact, and the kernel is adapted to the smoothness. The compactified estimator is slower but comes with \cref{thm:data}. It is robust to endpoint noise below the smoothing scale, and it remains consistent when the kernel space is mismatched with the smoothness of the dynamics, which is when kernel EDMD can converge to wrong eigenvalues. Without a stable equilibrium, neither method recovers the spectrum, while the prediction bounds and the dual relations of \cref{thm:eigen}\ref{it:eig_lower} remain available.

\section{Conclusions}\label{sec:conclusions}
This paper developed the theory of the Koopman operator, of its spectrum, and of its learning on equilibrium-preserving reproducing kernel spaces of Sobolev type, in both the Hilbert and the Banach setting. The quotient construction $\rg W^{s,p}(\mX)=\Pi(W^{s,p}(\mX)^d)$ yields uniformly convex reproducing kernel Banach spaces whose elements vanish linearly at the equilibrium. On these spaces, the Koopman operator is bounded and generates a strongly continuous semigroup under a factorized smoothness condition on the vector field, and regularized regression yields estimators with uniform prediction errors of order $\eta_n^{s-d/p}$. A Lasota--Yorke inequality separates the essential spectrum, whose radius is explicit, from the isolated eigenvalues, which are confined by the decay rate of the linearization. As a result, the spectral radius of the Koopman operator characterizes exponential stability under an anisotropy condition, which is weaker for larger $p$. A Markov compactification provides a data-driven estimator whose eigenvalues converge, outside the essential spectral disk, to the Koopman eigenvalues on the equilibrium-preserving space, without spurious eigenvalues there. Two extensions appear natural: a Lasota--Yorke inequality in the quotient norm itself, which would certify the eigenvalues in the full annulus outside the essential spectral disk of $\rg W^{s,p}(\mX)$, and the extension of the theory to controlled systems and to systems with attractors other than equilibria.

\bibliographystyle{siamplain}
\bibliography{references}
\end{document}